\documentclass[12pt]{amsart}

\usepackage{amsmath}
\usepackage{latexsym}
\usepackage{amssymb}

\usepackage{amsfonts}

\usepackage{graphics,color,floatrow}
\renewcommand{\proof}{\par\noindent{\it Proof.\ \ }}
\def\qed{\ifmmode\square\else\nolinebreak\hfill
$\Box$\fi\par\vskip12pt}

\def\ov{\overline} 
\def\l{\langle} \def\r{\rangle}

 \def\ZZ{{\mathbb Z}}
\def\SS{{\mathbb S}}

\def\calD{{\mathcal D}}

\def\calD{{\mathcal D}}

\def\ZZ{{\mathbb Z}}

\def\K{{\bf K}}

\def\Aut{{\rm Aut}}  
  \def\Ker{{\rm Ker}}

\def\Z{{\bf Z}}

 \def\s{\sigma}

\def\B{{\rm B}} \def\W{{\rm W}}

\newtheorem{theorem}{Theorem}[section]
\newtheorem{lemma}[theorem]{Lemma}%
\newtheorem{proposition}[theorem]{Proposition}%
\newtheorem{hypothesis}[theorem]{Hypothesis}%

\makeatletter
\renewcommand\subsection{\@startsection{subsection}{2}%
  \z@{.5\linespacing\@plus.7\linespacing}{.5em}%
  {\normalfont\bfseries}}
\renewcommand\subsubsection{\@startsection{subsubsection}{3}%
  \z@{.5\linespacing\@plus.7\linespacing}{.5em}%
  {\normalfont\itshape}}
\makeatother

\newcommand \be{\begin{equation}}
\newcommand \ee{\end{equation}}
\newcommand \bes{\begin{eqnarray}}
\newcommand \ees{\end{eqnarray}}
\newcommand \bess{\begin{eqnarray*}}
\newcommand \eess{\end{eqnarray*}}

\begin{document}

\title[Complete regular dessins and bicyclic $2$-groups]{Complete regular dessins and non-metacyclic bicyclic $2$-groups whose commutator subgroup contains a cyclic subgroup of index $2$}
\thanks{This work was partially supported  by NSFC: 12061092;
Yunnan Applied Basic Research Projects: {202501AT070016}}

\author{Wenwen Fan}
\address{School of Mathematics\\
Yunnan Normal University\\
Kunming, Yunnan 650500\\
P. R. China}
\email{fww0871@163.com}

\author{Yun Tian Wu}
\address{School of Mathematics\\
Yunnan Normal University\\
Kunming, Yunnan 650500\\
P. R. China}
\email{wyt2027@163.com}

\author{Mei Yang}
\address{School of Mathematics\\
Yunnan Normal University\\
Kunming, Yunnan 650500\\
P. R. China}

\date\today

\begin{abstract}

The problem posed by Gareth Jones in 2007 asks for the classification of all
regular dessins with underlying graph $\K_{m,n}$. By the dessin--group
correspondence, this is equivalent to determining the exact bicyclic groups
$G=\l b\r\l w\r$ of type $(m,n)$, their exact generating pairs, and the
corresponding $\Aut(G)$-orbits. Our aims are twofold: to develop the
group-theoretic classification of exact bicyclic groups and their
automorphisms, and to use the resulting orbit classification to solve Jones's
problem.

This paper treats regular dessins with underlying graph $\K_{2^e,2^f}$ whose
automorphism groups are non-metacyclic; this is one of the key basic classes
remaining in Jones's classification problem. Following the Berkovich--Janko
classification, we divide this case according to the structure of $G'$ into
three types: $G'$
cyclic; $G'$ containing a cyclic subgroup of index $2$; and $G'$ containing
a cyclic subgroup of index $2^r$ with $r>1$. The first paper in this series
treats the cyclic case. In this second paper, we consider the case in which
$G'$ is noncyclic and contains a cyclic subgroup of index $2$;
equivalently,
$G'\cong\ZZ_{2^a}\times\ZZ_2$. Our aim is not only to obtain an enumeration of
these dessins, but also to study the corresponding exact bicyclic $2$-groups
and their automorphisms. Using the parametrized presentations of Berkovich and
Janko, we classify the groups that occur up to isomorphism, determine their
exact generating pairs, give explicit parameter conditions for their
automorphisms, compute the orders of their automorphism groups, and classify the
resulting $\Aut(G)$-orbits. This yields a classification and enumeration of
the corresponding regular dessins. The subsequent third paper treats the
remaining case, in which $G'$ contains a cyclic subgroup of index $2^r$ with
$r>1$.

\end{abstract}

\maketitle

\section{Introduction}

A {\it dessin} $\mathcal D$ is a $2$-cell embedding of a connected bipartite
graph $\Gamma=(\B\cup\W,E)$, with the vertices in $\B$ and $\W$ coloured
black and white, respectively, into a closed orientable surface $\SS$. The
components of $\SS\setminus\mathcal D$ are called {\it faces}, and their set
is denoted by $F$. We call $\Gamma$ the {\it underlying graph} of
$\mathcal D$ and, if $\Gamma$ is the complete bipartite graph $\K_{m,n}$,
we call $\mathcal D$ a {\it complete dessin of type $(m,n)$}. An
automorphism of $\mathcal D$ is a permutation of
$\B\cup\W\cup E\cup F$ preserving the incidence relations, the vertex colours,
and the orientation of the embedding. All such permutations form the
automorphism group $\Aut\mathcal D$. Its natural action on $E$ is
semiregular, so $\mathcal D$ is {\it regular} precisely when this action is
also transitive.

Under Grothendieck's theory of {\it dessins d'enfants}, regular dessins provide
a combinatorial model for Bely\u{\i} coverings and for the faithful action of the
absolute Galois group $\operatorname{Gal}(\overline{\mathbb Q}/\mathbb{Q})$
on dessins; see~\cite{G-J,Grothendieck,Jones-Korea}. They are therefore
important in both algebraic and topological graph theory. The symmetric dessins
with underlying graph $\K_{n,n}$ have been completely classified in a series
of papers~\cite{D,DJKNS-1,DJKNS-2,Jones-2010,KK,NSZ}. Further background and a
detailed description of the classification program can be found in the first
paper of this series~\cite{Fan-1}.

Building on this framework, Gareth Jones posed in 2007 the more general problem
of determining all regular dessins on an arbitrary complete bipartite graph
$\K_{m,n}$. Through the dessin--group correspondence, this problem becomes
purely group-theoretic.
Indeed, for such a dessin $\calD$, the group $G=\Aut\calD$ admits an exact
bicyclic factorization $G=\l b\r\l w\r$ of type $(m,n)$. The problem
therefore has two intertwined objectives: to classify exact bicyclic groups of
general type $(m,n)$, together with their generating pairs and automorphisms,
and to use the resulting $\Aut(G)$-orbits to classify the corresponding
regular dessins.

The cases of coprime orders, odd-prime-power orders, and $2$-power orders form
the foundational families of this program. The first two families have been
studied in~\cite{Fan-Li-Qu-2018,Fan-2023,Hu K}, and the metacyclic part of the
$2$-power case in~\cite{Cai-Hu,Fan-2022}. The remaining non-metacyclic
$2$-power case is an unavoidable part of the program.

This case was investigated in three master's theses in our research
group~\cite{Shi-2026,Su-2025,Yang-2025}; two were completed in 2025, and the
remaining one in June 2026. Their results together give an essentially complete
classification of the corresponding regular dessins.
During the preparation of this manuscript for submission, Hu~\cite{Hu-2026}
also obtained a complete enumeration of this case by means of marked exact
triples. However, our objectives differ. We seek not merely the number of such
 dessins, but a structural understanding of the corresponding non-metacyclic
bicyclic $2$-groups through their isomorphism classes, exact generating
  pairs, and automorphisms. These data constitute an essential step toward the
  classification of exact bicyclic groups in general and hence toward a complete
  solution to Jones's problem. Once this structural information is obtained,
  the enumeration of the corresponding regular dessins follows naturally from
  the orbit correspondence.

We now return to the non-metacyclic exact bicyclic $2$-groups and review
their structural classification. Recall that a non-metacyclic $2$-group $G$ is
bicyclic if and only if it is generated by two elements and has exactly one
non-metacyclic maximal subgroup. Berkovich and Janko~\cite{B-J} classified all
non-metacyclic $2$-groups with exactly one non-metacyclic maximal subgroup.
Consequently, the non-metacyclic bicyclic $2$-groups considered here form a
subset of the two-generated part of this classification, but not every
two-generated group in that part admits an exact bicyclic factorization of the
required type.
Berkovich and Janko provided parametrized presentations for all groups in this
classification. However, they did not determine the isomorphism classes of
these groups (a problem raised by Janko in~\cite{janko2008finite}), nor did they
identify which of them occur as automorphism groups of regular dessins of the
prescribed type. We therefore need to determine the relevant isomorphism
classes, analyze the exact generating pairs and automorphisms of the groups that
occur, and thereby obtain the classification and enumeration of the
corresponding dessins. These results therefore provide a group-theoretic
classification of the relevant $2$-groups and, through the orbit
correspondence, a classification and enumeration of the corresponding regular
dessins. They are also of independent interest in finite $2$-group theory.

Following the Berkovich--Janko classification, we divide the non-metacyclic
bicyclic $2$-groups under consideration according to the form of their
commutator subgroup $G'$ into the following three structural types:
\begin{itemize}
\vspace*{-\topsep}
\setlength{\itemsep}{1pt}
\item[(I)] $G'$ is cyclic;
\item[(II)] $G'$ contains a cyclic subgroup of index $2$;
\item[(III)] $G'$ contains a cyclic subgroup of index $2^r$ with $r>1$.
\end{itemize}
These three cases are treated in the companion papers: the first
paper~\cite{Fan-1} treats Case (I); the present paper, the second in the
series, treats Case (II); and the third paper~\cite{Fan-3} treats Case (III).

Following the Berkovich--Janko classification, the groups in Case (II) fall
into the following four structural classes:
\[
G(2^{n+2};2,2),\quad
G(2^5;2,2),\quad
G_i(2^{n+4};2,2^n)\ (i=1,2),\quad
G(2^{n+m+2};2,2^n),
\]
as stated in Lemma~\ref{G' has a subgroup of index 2}. The first two classes
require no further isomorphism classification: the second consists of a single
group, while the first gives one group for each fixed $n$. The latter two
classes each split into two subfamilies, whose isomorphism relations depend on
the parameters. We determine these relations completely in
Theorems~\ref{iso-3}, \ref{iso-G2},
\ref{complete-classical-m+n+2-1}, and~\ref{complete-classical-m+n+2-2},
thereby addressing the problem raised by Janko in~\cite{janko2008finite}.

To make the parameter dependence explicit, we write
\[
G_i(\eta,\xi):=G_i(2^{n+4};2,2^n),\qquad i\in\{1,2\},
\]
for the corresponding groups in Lemma~\ref{G' has a subgroup of index 2}(3) that
are parametrized by $\eta,\xi\in\{0,1\}$. Here the index $i$ distinguishes
the two subfamilies from Lemma~\ref{G' has a subgroup of index 2}(3). Likewise, to
record the dependence on $\varepsilon,\eta,t,\delta$, we write
\[
H_{\varepsilon}(\eta,t+1,\delta)
:=G(2^{n+m+2};2,2^n)
\]
for $\varepsilon\in\{1,2\}$. Their full presentations and parameter
restrictions are given in Lemma~\ref{G' has a subgroup of index 2}(4).

Using this notation, the following result determines precisely which groups can
occur as automorphism groups of the required regular dessins.
\begin{theorem}\label{main-1}
Let $\mathcal{D}$ be a regular dessin whose underlying graph is the complete
bipartite graph $\K_{2^e,2^f}$, where $e\geq f\geq 2$. Assume that
$G=\Aut\mathcal{D}$ is non-metacyclic and that $G'$ contains a cyclic
subgroup of index $2$. Then $G$ is isomorphic to exactly one of the
groups in the following two families.
\begin{itemize}
\item[(1)] $G_1(\eta,\xi)$, where
\[
(\eta,\xi)\in
\begin{cases}
\{(0,0),(1,1),(0,1)\}, & n\ge3,\\
\{(0,0),(0,1)\}, & n=2,
\end{cases}
\]
and in this case $(e,f)=(n+1,3)$.

\item[(2)] $H_1(\eta,2^{\lambda},\delta)$, where $\lambda$ is the normalized
representative exponent of the $2$-part of $t+1$ (see
Section~\ref{sec:case4}), and
\[
(\eta,2^{\lambda},\delta)\in
\begin{cases}
\{(0,2^{\lambda},\delta)\mid
\max\{0,n-m-1\}\le\lambda\le n-2,\ \delta\in\{0,1\}\},
& n\ge m\ge3,\\[2mm]
\{(0,2^{n-2},0),(0,2^{n-2},1),(1,2^{n-2},0)\},
& n\ge2,\ m=2,
\end{cases}
\]
and in this case $(e,f)=(n+1,m+1)$.
\end{itemize}
For the displayed parameter ranges, distinct tuples give pairwise
non-isomorphic groups.
\end{theorem}

For each admissible group above, the exact generating pairs and the order of
its automorphism group are determined explicitly in Sections~5 and~6. Since
$\Aut(G)$ acts semiregularly on $\Omega$, the number of non-isomorphic
dessins associated with $G$ is $|\Omega|/|\Aut(G)|$. Summing these numbers
over all admissible isomorphism classes yields the following enumeration.
\begin{theorem}\label{main-2}
Let $n(\mathcal{K}_{2^e,2^f})$ denote the total number of isomorphism
classes of regular dessins with underlying graph $\K_{2^e,2^f}$, where
$e\geq f\geq2$, whose automorphism group is non-metacyclic and whose
commutator subgroup contains a cyclic subgroup of index $2$. Then the
following hold.
\begin{itemize}
\item[(1)] For the admissible family $G_1(\eta,\xi)$ in
Theorem~\ref{main-1}(1), the total number of non-isomorphic regular dessins is
\[
n(\mathcal{K}_{2^e,2^f})=4.
\]

\item[(2)] For the admissible family $H_1(\eta,2^{\lambda},\delta)$ in
Theorem~\ref{main-1}(2), the total number of non-isomorphic regular dessins is
\[
n(\mathcal{K}_{2^e,2^f})=
\begin{cases}
2^{2f-3}, & e\ge f\ge4,\\
2^{2f-4}, & e\ge f=3.
\end{cases}
\]
\end{itemize}
\end{theorem}

The paper is organized as follows. Section~2 recalls the group-theoretic
reduction and the structural classification of the relevant $2$-groups.
Sections~3--6 are devoted, respectively, to the four structural classes in
Lemma~\ref{G' has a subgroup of index 2}. For each class, we determine its
isomorphism classes and decide whether it contributes automorphism groups of
regular dessins of the required type. For those that do, we determine their
exact generating pairs, compute their automorphism groups and orbit data, and
enumerate the corresponding regular dessins.

\vskip0.2in
\section{Preliminaries}

In this section, we recall the group-theoretic reformulation of the
classification problem and establish the notation and basic tools used throughout the paper.

\vskip0.2in
\subsection{Methods and ideas}
\vskip0.15in

Let $\calD$ be a regular dessin with underlying graph $\K_{2^e,2^f}$, where
$e\ge f\ge2$,
and let $G=\Aut\calD$ be the automorphism group which preserves the orientation of the supporting surface and the colors of the vertices.
Our method uses the following result, which is described in detail in~\cite{CFLZ, Fan-2022}.

\begin{proposition}\label{fundamental}
For a finite group $G$, the following are equivalent:
\begin{itemize}
\item[(1)] $G \cong \Aut\mathcal{D}$ for some regular dessin $\mathcal{D}$ with underlying graph $\K_{2^e,2^f}$;
\item[(2)] $G$ admits cyclic subgroups $\langle b \rangle \cong \ZZ_{2^e}$ and $\langle w \rangle \cong \ZZ_{2^f}$ such that
$$G = \langle b \rangle \langle w \rangle ~\mbox{and}~\langle b \rangle \cap \langle w \rangle = 1.$$
\end{itemize}
\end{proposition}

Proposition~\ref{fundamental} shows that $G$ is the automorphism group of a
regular dessin with underlying graph $\K_{2^e,2^f}$ precisely when it is a
product of two cyclic subgroups of orders $2^e$ and $2^f$ with trivial
intersection.
We call such a group an {\it exact bicyclic group}, call $(b,w)$ an {\it exact
generating pair}, and call $(|b|,|w|)$ its {\it type.} For brevity, an element
occurring as a component of an exact generating pair will also be called a
generator of \(G\). This usage does not mean that the element generates
\(G\) by itself.

Conversely, every triple $(G,b,w)$ of type $(2^e,2^f)$ determines a regular
dessin, which we denote by $\mathcal{D}(G,b,w)$, with underlying graph
$\K_{2^e,2^f}$ on which $G$ acts edge-regularly.

The following criterion, proved in~\cite[Lemma 2.8]{CFLZ}, characterizes when
two such triples determine isomorphic dessins.

\begin{lemma}\label{iso-criterion}
For two triples $(G,b,w)$ and $(G,b',w')$ of type $(2^e,2^f)$, we have
\[\mathcal{D}(G,b,w) \cong \mathcal{D}(G,b',w')\]
if and only if there exists an isomorphism $\s\in \Aut(G)$ such that $(b,w)^\s=(b',w')$.
\end{lemma}

We call two triples {\it equivalent} if their associated dessins are isomorphic.
To apply this classification to a fixed group $G$, let
\[
\Omega=\{(b,w)\in G\times G\mid
\l b\r\l w\r=G,\ |b|=2^e,\ |w|=2^f,\
\l b\r\cap\l w\r=1\}.
\]
By Proposition~\ref{fundamental}, every pair in $\Omega$ determines a regular
dessin with underlying graph $\K_{2^e,2^f}$ and automorphism group $G$. By
Lemma~\ref{iso-criterion}, two such generating pairs define isomorphic dessins
exactly when they lie in the same orbit under $\Aut(G)$. Thus, the
non-isomorphic regular dessins of $\K_{2^e,2^f}$ with automorphism group $G$
correspond to the orbits of $\Aut(G)$ acting on $\Omega$.

\begin{lemma}\label{semi-regular}
$\Aut(G)$ acts semiregularly on $\Omega$.
\end{lemma}

\proof
If $\sigma\in\Aut(G)$ fixes a pair $(b,w)\in\Omega$, then it fixes both
generators $b$ and $w$. Since these generate $G$, it follows that
$\sigma=\mathrm{id}_G$. Hence the action is semiregular.
\qed

Therefore, every orbit has size exactly $|\Aut(G)|$, and the number of
non-isomorphic regular dessins of type $(2^e,2^f)$ with automorphism group $G$ is \[\frac{|\Omega|}{|\Aut(G)|}.\]
This formula will be applied in the later sections to enumerate the dessins
associated with each admissible group $G$.

\vskip0.2in
\subsection{Non-metacyclic exact bicyclic $2$-groups}
\vskip0.15in
The present paper, together with the companion
papers~\cite{Fan-1,Fan-3}, is concerned with the classification of regular
dessins with underlying graph $\K_{2^e,2^f}$ whose automorphism group is
non-metacyclic. Let $\mathcal D$ be such a dessin, and let
$G=\Aut\mathcal D$. By Proposition~\ref{fundamental}, $G$ is a
non-metacyclic exact bicyclic $2$-group of type $(2^e,2^f)$, as described in
the following hypothesis.

\begin{hypothesis}\label{hypo}
$G=\l b\r\l w\r$ is non-metacyclic, where $o(b)=2^e$ and $o(w)=2^f$,  with $e\geq f\geq 2$,
such that $\l b\r\cap\l w\r=1$.
\end{hypothesis}

The {\it exponent} of such groups is determined in~\cite[Lemma~2.7]{Fan-2022}.

\begin{lemma}\label{exponent}
The exponent of the group $G$ which satisfies Hypothesis~$\ref{hypo}$ is $2^e$.
\end{lemma}

For a group $G$, we denote by $d(G)$ the minimum number of generators of
$G$, and by $G'$ and $\Phi(G)$ its commutator subgroup and Frattini
subgroup, respectively. For $x,y\in G$, let $x^y=y^{-1}xy$.

\begin{proposition}\label{bicyclic-criterion}
Let $G$ be a non-metacyclic $2$-group. Then $G$ is bicyclic if and only
if $d(G)=2$ and $G$ has exactly one non-metacyclic maximal subgroup.
\end{proposition}

By~\cite{B-J}, such groups have been classified in terms of structural
presentations (but not up to isomorphism). According to this classification,
the commutator subgroup $G'$ of a non-metacyclic group is nontrivial and
abelian, and its structure falls into the following three cases:
\begin{itemize}
\item[(I)] $G'$ is cyclic;
\item[(II)] $G'$ contains a cyclic subgroup of index $2$;
\item[(III)] $G'$ contains a cyclic subgroup of index $2^r$ with $r>1$.
\end{itemize}
This paper focuses on Case (II), in which
\[
G'\cong\ZZ_{2^a}\times\ZZ_2
\]
for some $a\geq1$. Berkovich and Janko classified these groups by means of
parametric presentations, which we now use to list the corresponding
non-metacyclic bicyclic $2$-groups, as given
in~\cite[Theorems~87.10, 87.14, 87.15, 87.16]{B-J}.

For convenience, we use $G(2^m;2^s,2^t)$ to indicate that $G$ is a
non-metacyclic $2$-group with $|G|=2^m$ and
$G'\cong\ZZ_{2^s}\times\ZZ_{2^t}$. This symbol records only the order of
$G$ and the abelian invariants of $G'$; it does not specify an isomorphism
class. Thus, groups carrying the same such symbol need not be isomorphic.

\begin{lemma}\label{G' has a subgroup of index 2}
Let $G$ be a $2$-group with exactly one non-metacyclic maximal subgroup and $d(G)=2$. If $G'$ has a cyclic subgroup of index $2$,  then one of the following holds.
\begin{itemize}
\item[(1)] If $G'\cong \ZZ_2^2$ and $G$ has a normal elementary abelian subgroup $E$ of order $8$,  then $$G\cong G(2^{n+2};2,2):=EX,$$ where $E=\l u,v,z\r,~X=\l x\r\cong \ZZ_{2^n},~n\geq 3,$ and
$$E\cap X=\l z\r\cong \ZZ_2,~z=x^{2^{n-1}}, u^x=uz,~v^x=vu.$$ We have $G=\l xv\r\l x\r,$ $G'=\l u,z \r\cong \ZZ_2^2,$ and $\Z(G)=\l x^4\r\cong \ZZ_{2^{n-2}}.$

\item[(2)]If $G'\cong \ZZ_2^2$ and $G$ has no normal elementary abelian subgroup of order $8$, then \[G\cong G(2^5;2,2):=\l a,x~|~a^8=x^4=1, a^4=x^2=z, [a,x]=v, v^2=1, [v,a]=z\r,\]
where $\Z(G)=\l z\r\cong \ZZ_2,~G'=\l z,v\r\cong \ZZ_2^2$ and $G=\l ax\r\l a\r$.
\item[(3)]If $G'\cong \ZZ_2\times \ZZ_{2^n}, n\geq 2$ and $G/\Phi(G')$ has no normal elementary abelian subgroup of order $8$, then $G/G'\cong \ZZ_4\times \ZZ_2,$
$\Phi(G)$ is abelian, and we have one of the following possibilities $($depending on whether $\Z(G)$ is cyclic or not$)$:

\begin{itemize}
\item[(i)] $G\cong G_1(2^{n+4};2,2^n)$, where
  \[\begin{array}{lll}
      G_1(2^{n+4};2,2^n)=\l a,x~|&a^8=x^4=1,~x^2=u, a^4=uz^\eta,~\eta=0,1,\\
                                   &[a,x]=v,~ v^{2^n}=1, n\geq 2, [u,a]=1, \\
                                   &v^{2^{n-1}}=z, v^x=v^{-1},~[v,a]=uv^{-2}z^\xi,~\xi=0,1\r,
                \end{array}\]
where $\Z(G)=\l u,z\r\cong \ZZ_2^2$, $G'=\l u,v\r\cong \ZZ_2\times \ZZ_{2^n}$ and $G=\l ax\r\l a\r$.
\item[(ii)]$ G\cong G_2(2^{n+4};2,2^n),$ where
\[\begin{array}{lll}
     G_2(2^{n+4};2,2^n)=\l a,x~|&a^{16}=x^4=1,~x^2=u,~a^4=uv^{2^{n-2}}z^\eta,~\eta=0,1,\\
               &[a,x]=v, v^{2^n}=1,~n\geq 4,~u^a=uz,~v^{2^{n-1}}=z,\\
               &v^x=v^{-1}z,~[u,v]=1,[v,a]=uv^{-2+2^{n-2}}z^\xi,~\xi=0,1\r,
               \end{array}\]
where $\Z(G)=\l z\r\cong \ZZ_2$,~$G'=\l u,v\r\cong \ZZ_2\times \ZZ_{2^n}$ and $G=\l ax\r\l a\r$.
\end{itemize}

\item[(4)]If $G'\cong \ZZ_2\times \ZZ_{2^n}, n\geq 2$, and $G/\Phi(G')$ has a normal elementary abelian subgroup of order $8$, then $G\cong G(2^{n+m+2};2,2^n)$ with
\[\begin{array}{lll}
  G(2^{n+m+2};2,2^n)=\l a,x~|&[a,x]=v,~v^{2^n}=1, n\geq 2,~v^{2^{n-1}}=z,~x^2\in \l z\r,\\
          &[v,a]=uv^{2+4t}~(t~\mbox{integer}),~u^2=[v,u]=1,~u^x=u,\\
          &v^x=v^{-1}, a^{2^m}=uz^\eta~\mbox{or}~a^{2^m}=uv^{2^{n-2}}z^\eta,~(\eta=0,1)~\r
\end{array}\]
where $m\geq 2$;  in the second case, $n\geq 4$, $t+1\not\equiv 0~(\mbox{mod}~2^{n-3})$ and $n\geq m+2$.
Here $G'=\l u\r\times \l v\r\cong \ZZ_2\times \ZZ_{2^n}$ and $G=\l ax\r\l a\r$. In the case $o(a)=2^{m+1}$, we have $\l u,z\r\leq \Z(G)$ and so $\Z(G)$ is non-cyclic;
in the case $o(a)=2^{m+2}$, we have $\l u,z\r\not\leq \Z(G)$ and so $\Z(G)$ is cyclic,  in which case $n\geq 4$.
\end{itemize}
\end{lemma}

Consequently, every admissible automorphism group belongs to one of these four
structural classes, which we analyze separately in Sections~3--6.

\vskip0.2in
\section{The case $G(2^{n+2};2,2)$}
\vskip0.1in

The simplest case where the commutator subgroup $G'$ contains a cyclic subgroup of index $2$ occurs when $G'\cong \ZZ_2\times \ZZ_2$. In this situation, the group $G$ is isomorphic to either $G(2^{n+2};2,2)$ or $G(2^5;2,2)$.
In this section, we consider the case $G=G(2^{n+2};2,2)$, which contains a normal elementary abelian subgroup of order $8$.

Let $G=G(2^{n+2};2,2)=EX,$ where $E=\l u,v,z\r$ is a normal elementary abelian subgroup of order $8$, $~X=\l x\r\cong \ZZ_{2^n}$ with $n\geq 3,$  and
$$E\cap X=\l z\r\cong \ZZ_2,~z=x^{2^{n-1}}, u^x=uz,~v^x=vu.$$ Then we have $G=\l xv\r\l x\r,$ $G'=\l u,z \r\cong \ZZ_2^2,~\Z(G)=\l x^4\r\cong \ZZ_{2^{n-2}},$
and $\Phi(G)=\l u\r\times \l x^2\r\cong \ZZ_2\times \ZZ_{2^{n-1}}$.
By the Berkovich--Janko classification, for each fixed $n\geq3$, the notation
$G(2^{n+2};2,2)$ specifies a single isomorphism class.

Our first task is to determine whether this group can serve as the automorphism group of a regular dessin whose underlying graph is $K_{2^e,2^f}$;
equivalently, we need to verify whether $G$ is an exact bicyclic group of type $(2^e,2^f)$. To this end, we establish formulas for computing powers of elements in $G(2^{n+2};2,2)$.

\begin{lemma}\label{G(2^{n+2};2,2)-power}
Let $G=G(2^{n+2};2,2)$ be as in
Lemma~\ref{G' has a subgroup of index 2}(1). Let \(g\) be a generator of
\(G\). Then \(g\) can be written in the form
$g=x^i(xv)^j$, with at least one of $i$ and $j$ odd; moreover, it satisfies
$$g^{2^2}=x^{2^2(i+j)}. $$
\end{lemma}

\proof Since $G=G(2^{n+2};2,2)=\l xv\r\l x\r,$  each element of $G$ can be written uniquely in the standard form $x^i(xv)^j$, where $i,j$ are integers.
If \(g\) is a generator of \(G\), then at least one of \(i\) and \(j\) is
odd. From the defining relations of \(G\), we have
$$[u,v]=[u,z]=[v,z]=[u,x^2]=[v,x^4]=[z,x]=1~\mbox{and}~xv=vxu.$$

A direct calculation gives
$$ (xv)^j=\left\{\begin{array}{llll}
x^jv & \mbox{if $j\equiv 1~(\mbox{mod}~4)$}\\
x^ju & \mbox{if $j\equiv 2~(\mbox{mod}~4)$}\\
x^juvz & \mbox{if $j\equiv 3~(\mbox{mod}~4)$}\\
x^j & \mbox{if $j\equiv 0~(\mbox{mod}~4)$}
\end{array}\right.$$
and $$ x^{-i}vx^i=\left\{\begin{array}{llll}
vu & \mbox{if $i\equiv 1~(\mbox{mod}~4)$}\\
vz & \mbox{if $i\equiv 2~(\mbox{mod}~4)$}\\
vuz & \mbox{if $i\equiv 3~(\mbox{mod}~4)$}\\
v & \mbox{if $i\equiv 0~(\mbox{mod}~4)$}
\end{array}\right.$$
Putting $j=2$ in the first identity, we get $(xv)^2=x^2u$ and hence $(xv)^{2^m}=x^{2^m}$ for $m\ge 2$; therefore $|xv|=2^n$.

The following cases follow by direct calculation from the two identities above.
\begin{itemize}
\item[(i)]If $j\equiv 1~(\mbox{mod}~4)$, then $ g^2=(x^i(xv)^j)^2=\left\{\begin{array}{llll}
x^{2(i+j)}u & \mbox{if $i\equiv 0~(\mbox{mod}~4)$}\\
x^{2(i+j)}z & \mbox{if $i\equiv 1~(\mbox{mod}~4)$}\\
x^{2(i+j)}uz & \mbox{if $i\equiv 2~(\mbox{mod}~4)$}\\
x^{2(i+j)}& \mbox{if $i\equiv 3~(\mbox{mod}~4)$}
\end{array}\right.$

\item[(ii)]If $j\equiv 2~(\mbox{mod}~4)$, then $g^2= (x^i(xv)^j)^2=\left\{\begin{array}{ll}
x^{2(i+j)} & \mbox{if $i\equiv 0~(\mbox{mod}~2)$}\\
x^{2(i+j)}z & \mbox{if $i\equiv 1~(\mbox{mod}~2)$}
\end{array}\right.$

\item[(iii)]If $j\equiv 3~(\mbox{mod}~4)$, then $ g^2=(x^i(xv)^j)^2=\left\{\begin{array}{llll}
x^{2(i+j)}u & \mbox{if $i\equiv 0~(\mbox{mod}~4)$}\\
x^{2(i+j)} & \mbox{if $i\equiv 1~(\mbox{mod}~4)$}\\
x^{2(i+j)}uz & \mbox{if $i\equiv 2~(\mbox{mod}~4)$}\\
x^{2(i+j)}z& \mbox{if $i\equiv 3~(\mbox{mod}~4)$}
\end{array}\right.$

\item[(iv)]If $j\equiv 0~(\mbox{mod}~4)$, then $g^2= (x^i(xv)^j)^2=x^{2(i+j)}$.
\end{itemize}
As $z\in \Z(G)$ and $[u,x^2]=1$, in each of these four cases, we have
\[g^{2^2}=(x^i(xv)^j)^{2^2}=x^{2^2(i+j)}.\]
This completes the proof. \qed

\begin{lemma}\label{G(2^{n+2};2,2)-number}
There is no regular dessin of type $(2^e,2^f)$ with automorphism group
$G(2^{n+2};2,2)$, where $e\geq f\geq2$.
\end{lemma}

\proof Suppose, to the contrary, that $G=G(2^{n+2};2,2)$ is the automorphism group of a regular dessin whose underlying graph is $\K_{2^e,2^f}$.
By Proposition~\ref{fundamental}, $G=\langle b\rangle\langle w\rangle$ is an exact bicyclic group of type $(2^e,2^f)$.
Thus $e+f=n+2$. By Lemma~\ref{exponent}, the exponent of $G$ is $2^e$, hence $e\ge n$. Therefore $f\le 2$. Since $e\ge f\ge 2$, it follows that $(e,f)=(n,2)$.

Let $(b,w)$ be an exact bicyclic generating pair of type $(2^n,2^2)$. By Lemma~\ref{G(2^{n+2};2,2)-power}, we may write
$b=x^i(xv)^j, w=x^k(xv)^\ell$ for some integers $i,j,k,\ell$, satisfying \[o(b)=2^n,~o(w)=2^2,~\langle b,w\rangle=G,~\langle b\rangle\cap\langle w\rangle=1.\]
Since $\langle b,w\rangle=G=\langle x\rangle\langle xv\rangle$, it follows from \cite[Lemma 3.1]{Fan-1} that the parameters $i,j,k,\ell$ satisfy
$$\begin{vmatrix} i & j \\ k & \ell \end{vmatrix}\not\equiv 0 \pmod 2. $$

As $n\ge 3$, Lemma~\ref{G(2^{n+2};2,2)-power} implies that the condition $o(b)=2^n$ gives
$$b^{2^{n-1}}=x^{2^{n-1}(i+j)}\neq 1,$$
so $i+j$ is odd. Consequently,
$$b^{2^{n-1}}=x^{2^{n-1}}. $$
Also, since $o(w)=2^2$, Lemma~\ref{G(2^{n+2};2,2)-power} gives
\[w^{2^2}=x^{2^2(k+\ell)}=1,\]
so $2^{n-2}\mid (k+\ell)$. Thus $k+\ell$ is even; since at least one of $k,\ell$ is odd, both are odd.
Lemma~\ref{G(2^{n+2};2,2)-power} then yields
$$w^2=x^{2(k+\ell)}z \quad\text{or}\quad w^2=x^{2(k+\ell)}.$$
As $2^{n-1}\mid 2(k+\ell)$, we get
$$w^2\in\{1,\,x^{2^{n-1}}\}=\{1,\,b^{2^{n-1}}\},$$
contradicting $o(w)=4$ and $\langle b\rangle\cap\langle w\rangle=1$. Therefore no such regular dessin exists (equivalently, no such exact bicyclic generating pair exists).\qed

\section{The case $G(2^5;2,2)$}

In this section, we consider the case $G=G(2^5;2,2)$, where $G'\cong \ZZ_2^2$ and $G$ has no normal elementary abelian subgroup of order $8$.
Let \[G=G(2^5;2,2)=\langle a,x \mid a^8=x^4=1,\ a^4=x^2=z,\ [a,x]=v,\ v^2=1,\ [v,a]=z \rangle,\]
where $\Z(G)=\langle z\rangle\cong \mathbb Z_2$, $G'=\langle z,v\rangle\cong \mathbb Z_2^2$, and $G=\langle ax\rangle\langle a\rangle$.
\vskip0.1in
As in the previous section, we first determine whether
$G=G(2^5;2,2)$ can occur as the automorphism group of a regular dessin with
underlying graph $\K_{2^e,2^f}$.
To this end, we need to study the generators of \(G\) and their power rules.

\begin{lemma}\label{G(2^5;2,2)-power}
Let \(G=G(2^{5};2,2)\) be as above. Then each generator of \(G\) can be
written in the form \(g=a^i(ax)^j\) with at least one of \(i\) and \(j\) odd,
and satisfies $$g^{2^2}=(a^i(ax)^j)^{2^2}=a^{2^2(i+j)}.$$
\end{lemma}

\proof  As $[a,x]=v$ and $[v,a]=z$, we have
\[a^x=av,~x^a=xv,~v^a=vz,~a^v=az~\mbox{and}~[v,x]=1.\]
By direct calculation,
\[ax=xav,~ (ax)^2=x^2a^2v,~(ax)^3=x^3a^3,~(ax)^4=x^4a^4=z,\]
\[(ax)^5=x^4a^4(ax)=x^5a^5v,~(ax)^6=x^6a^6v,~(ax)^7=x^7a^7,~(ax)^8=1.\]
Hence $o(ax)=8$ and
\[(ax)^j=
\begin{cases}
x^j a^j v, & j\equiv 1,2 \pmod 4,\\
x^j a^j,   & j\equiv 3,0 \pmod 4.
\end{cases}\]

Since \(G=\langle a\rangle\langle ax\rangle\), each generator \(g\in G\)
can be written as
\[g=a^i(ax)^j,\]
where $1\le i,j\le 2^3$ and at least one of $i$ and $j$ is odd.
Using the expression for $(ax)^j$ obtained above, we have the explicit form
\[g=a^i(ax)^j=\begin{cases}
a^{i+j}x     & j\equiv 1 \pmod 4\\
a^{i+j}x^2v  & j\equiv 2 \pmod 4\\
a^{i+j}xv    & j\equiv 3 \pmod 4\\
a^{i+j}      & j\equiv 0 \pmod 4
\end{cases}.\]

We now compute  $g^{2^2}$ and complete the proof in four cases.
\begin{itemize}
\item[(1)] If $j\equiv 1~(\mbox{mod}~4)$, then $$g^2=(a^{i+j}x)^2=a^{2(i+j)}x^{a^{i+j}}x=\left\{\begin{array}{llll}
a^{2(i+j)}x^2v  & \mbox{if $i+j\equiv 1~(\mbox{mod}~4)$ }\\
a^{2(i+j)} & \mbox{if $i+j\equiv 2~(\mbox{mod}~4)$}\\
a^{2(i+j)}v & \mbox{if $i+j\equiv 3~(\mbox{mod}~4)$} \\
a^{2(i+j)}x^2 & \mbox{if $i+j\equiv 0~(\mbox{mod}~4)$}
\end{array}.\right.$$
Since $[v,x]=[v,a^2]=1$ and $x^2=z\in \Z(G),$ we have $$g^{2^2}=(a^i(ax)^j)^{2^2}=a^{2^2(i+j)}.$$

\item[(2)] If $j\equiv 2~(\mbox{mod}~4)$, then $i$ is odd and
$$g^2=(a^i(ax)^j)^2=(a^{i+j}x^{2}v )^2=a^{2(i+j)}v^{a^{i+j}}v=a^{2(i+j)}vzv=a^{2(i+j)}z,$$
and so $$g^{2^2}=(a^{2(i+j)}z)^{2}=a^{2^2(i+j)}.$$

\item[(3)] If $j\equiv 3~(\mbox{mod}~4)$, then
$$g^2=(a^{i+j}xv)^2=a^{2(i+j)}x^{a^{i+j}}v^{a^{i+j}}xv=\left\{\begin{array}{llll}
a^{2(i+j)}v  & \mbox{if $i+j\equiv 1~(\mbox{mod}~4)$ }\\
a^{2(i+j)} & \mbox{if $i+j\equiv 2~(\mbox{mod}~4)$}\\
a^{2(i+j)}x^2v  & \mbox{if $i+j\equiv 3~(\mbox{mod}~4)$} \\
a^{2(i+j)}x^2 & \mbox{if $i+j\equiv 0~(\mbox{mod}~4)$}
\end{array}.\right.$$
Since $[v,x]=[v,a^2]=1$ and $x^2=z\in \Z(G),$ we have $$g^{2^2}=(a^i(ax)^j)^{2^2}=a^{2^2(i+j)}.$$

\item[(4)] If $j\equiv 0~(\mbox{mod}~4)$, then $g=a^{i+j}$,
and so $$g^{2^2}=(a^{i+j})^{2^2}=a^{2^2(i+j)}.$$
\end{itemize}
Thus in all cases, $g^{2^2}=a^{2^2(i+j)}$. \qed

\begin{lemma}\label{G(2^5;2,2)-number}
There is no regular dessin of type $(2^e,2^f)$ with automorphism group
$G(2^{5};2,2)$, where $e\geq f\geq2$.
\end{lemma}

\proof Suppose that there exists a regular dessin $\calD(G,b,w)$ with underlying graph $\K_{2^e,2^f}$ and automorphism group $G=G(2^{5};2,2)$.
Then by Proposition~\ref{fundamental} and Lemma~\ref{G(2^5;2,2)-power},  $(b,w)=(a^i(ax)^j,a^k(ax)^{\ell})$ is a generating pair of $G$ such that $$o(b)=2^e, o(w)=2^f, \l b,w\r=G~\mbox{and}~\l b\r\cap\l w\r=1,$$
where $1\le i,j,k,\ell \le 2^3$ and the parameters $i,j,k,\ell$ satisfy
$$\begin{vmatrix} i & j \\ k & \ell \end{vmatrix}\not\equiv 0 \pmod 2. $$

Since $|G|=2^5=2^{e+f}$ and $e\ge f\ge 2$, we have $(e,f)=(3,2)$. Thus, by Lemma~\ref{G(2^5;2,2)-power},
\[1\neq b^{2^2}=(a^i(ax)^j)^{2^2}=a^{2^2(i+j)}\] and \[1=w^{2^2}=(a^k(ax)^\ell)^{2^2}=a^{2^2(k+\ell)}.\]
It follows that $i+j$ is odd and $k+\ell$ is even. Hence $i$ and $j$ have opposite  parity, while both $k$ and $\ell$ are odd.
In this case,  we have $b^{2^2}=a^{2^2}=z$, and $$w^2=(a^k(ax)^\ell)^2=\left\{\begin{array}{ll}
a^{2(k+\ell)}=a^{2^2}=z & \mbox{if $k+\ell\equiv 2~(\mbox{mod}~4)$}\\
a^{2(k+\ell)}x^2=z & \mbox{if $k+\ell\equiv 0~(\mbox{mod}~4)$}
\end{array}.\right.$$
Therefore,  $\l b^{2^2}\r\cap \l w^2\r=\l z\r,$  contradicting $\langle b\rangle\cap\langle w\rangle=1$.
Therefore no such regular dessin exists. \qed

\section{The case $G(2^{n+4};2,2^n)$}

Having treated the groups with $G'\cong \ZZ_2\times \ZZ_2$ in the preceding two sections,
we now turn to groups with $G'\cong \ZZ_2\times \ZZ_{2^n}$, where $n\geq 2$.
In this section, let $G$ be a group in the family $G(2^{n+4};2,2^n)$.
For such a group, $G/\Phi(G')$ has no normal elementary abelian subgroup of order $8$.
Under this condition, $G$ is isomorphic to one of the following two types,
according to whether $\Z(G)$ is cyclic or non-cyclic:
\begin{itemize}
\item[(i)] $G\cong G_1(2^{n+4};2,2^n)$, with $\Z(G)=\langle u,z\rangle\cong \ZZ_2^2$; or
\item[(ii)] $G\cong G_2(2^{n+4};2,2^n)$, with $\Z(G)=\langle z\rangle\cong \ZZ_2$.
\end{itemize}
Their precise presentations are given in Lemma~\ref{G' has a subgroup of index 2}(3).

\vskip0.2in
\subsection{The groups $G_1(2^{n+4};2,2^n)$}
\vskip0.15in

Let \[\begin{array}{lll}
      G=G_1(2^{n+4};2,2^n)=\l a,x~|&a^8=x^4=1,~x^2=u, a^4=uz^\eta,~\eta=0,1,\\
                                   &[a,x]=v,~ v^{2^n}=1, n\geq 2, [u,a]=1, \\
                                   &v^{2^{n-1}}=z, v^x=v^{-1},~[v,a]=uv^{-2}z^\xi,~\xi=0,1\r,\end{array}\]
where $\Z(G)=\l u,z\r\cong \ZZ_2^2$ and $G'=\l u,v\r\cong \ZZ_2\times \ZZ_{2^n}$. Here, we have $G=\l ax\r\l a\r$.

Since $G_1(2^{n+4};2,2^n)$ depends on the parameters
$\eta,\xi\in\{0,1\}$, for brevity write
\[G_1(\eta,\xi):=G_1(2^{n+4};2,2^n),\]

\subsubsection{Isomorphism classes of $G_1(\eta,\xi)$}

The Berkovich--Janko classification~\cite{B-J} does not determine which of
the groups $G_1(\eta,\xi)$ are isomorphic. We therefore first compare
$G_1(\eta,\xi)$ for different parameter pairs $(\eta,\xi)$. The following
lemma shows that there are at least two isomorphism classes.

\begin{lemma}\label{lem:diag-offdiag}
Let $n\ge2$, and let $\eta,\eta',\xi'\in\{0,1\}$ with $\eta'\ne\xi'$.
Then
\[
  G_1(\eta,\eta)\ncong G_1(\eta',\xi').
\]
Moreover, if $n\ge3$, then
$G_1(0,0)\ncong G_1(1,1).$
\end{lemma}

\proof
Let $G=G_1(\eta,\xi)$. Since $G'$ is characteristic in $G$ and
$\Phi(G')=\langle v^2\rangle$, the subgroup $\langle v^2\rangle$ is characteristic in $G$.
For $t\in\{u,uz\}$, let
\[\kappa(t)=|\{\,g\in G\mid g^2=t\,\}|.\]
Since $z$ is the unique involution of $\langle v^2\rangle$, it is fixed by
every automorphism. Moreover, $\Z(G)=\langle u,z\rangle\cong\ZZ_2^2$ is
characteristic, so every isomorphism either fixes or interchanges $u$ and
$uz$. Even if these elements are interchanged, only the two numbers are
swapped. Hence the multiset $\{\kappa(u),\kappa(uz)\}$ is an isomorphism
invariant.
To compute these numbers, we consider elements $g\in G$ with $g^2\in\Z(G)$.
Since $\Z(G)\le G'$, such an element satisfies $\bar g^2=1$ in
\[ G/G'=\langle aG'\rangle\times\langle xG'\rangle\cong\ZZ_{4}\times\ZZ_{2}, \]
where $\bar g=gG'$. The elements of order at most $2$ in this quotient are
represented by the cosets
\[ G',~a^2G',~a^2xG',~xG'. \]
Thus $g=g_0u^iv^j$ with $g_0\in\{ 1,a^2,a^2x,x \}$, and so
\[ t=g^2=\begin{cases}
    v^{2j} & \text{ if $g_0=1$, }\\
    a^4v^{2j}=uz^{\eta}v^{2j} & \text{ if $g_0=a^2$, }\\
    x^2a^4uz^{\xi}=uz^{\eta+\xi} & \text{ if $g_0=a^2x$, }\\
    x^2=u & \text{ if $g_0=x$. }
\end{cases} \]

If $t=u$, then $g_0\in\{ a^2,a^2x,x \}$.
For $g_0=a^2$, the equation $u=uz^{\eta}v^{2j}$ requires $2^{n-1}\eta\equiv 2j\pmod{2^n}$, so here $j$ has $2$ different choices. For $g_0=a^2x$, the equation $u=uz^{\eta+\xi}$ is solvable if and only if $\eta=\xi$; when this holds, $j$ is arbitrary. If $g_0=x$, the equation holds for every $j$. In conclusion,
\[ \kappa(u)=\begin{cases}
    2\cdot 2+2\cdot2^{n+1} & \text{ if $\eta=\xi$, }\\
    2\cdot 2+2^{n+1} & \text{ if $\eta\ne\xi$. }
\end{cases} \]

If $t=uz$, then $g_0\in\{ a^2,a^2x \}$. For $g_0=a^2$, the equation $uz=uz^{\eta}v^{2j}$ requires $2^{n-1}(\eta+1)\equiv 2j\pmod{2^n}$, so here $j$ has $2$ different choices. For $g_0=a^2x$, the equation $uz=uz^{\eta+\xi}$ is solvable if and only if $\eta\ne\xi$; when this holds, $j$ is arbitrary. In conclusion,
\[ \kappa(uz)=\begin{cases}
    2\cdot 2 & \text{ if $\eta=\xi$, }\\
    2\cdot 2+2^{n+1} & \text{ if $\eta\ne\xi$. }
\end{cases} \]

In conclusion, the multiset of these two values is
\[ \{\kappa(u),\kappa(uz)\}=\begin{cases}
    \{4+2^{n+2},4\} & \text{ if $\eta=\xi$, }\\
    \{4+2^{n+1},4+2^{n+1}\} & \text{ if $\eta\ne \xi$. }
\end{cases} \]
These two multisets are distinct, so they prove the first assertion. We now
prove that, for $n\ge3$, $G_1(0,0)\ncong G_1(1,1)$.

Let $K=\{g^4\mid g\in G\}$. Since fourth powers are preserved under
isomorphisms, $K$ is an isomorphism invariant. We first prove that
\[
  \Z(G)\cap K=\{1,z,a^4\}.
\]
The inclusion $\{1,z,a^4\}\subseteq\Z(G)\cap K$ is immediate, because
$z=(v^{2^{n-3}})^4$ when $n\ge3$.

Conversely, take $h\in\Z(G)\setminus\{1,z,a^4\}$ and suppose that $h\in K$,
say $h=g^4$. Since the image of $g^2$ in
$G/G'\cong\ZZ_4\times\ZZ_2$ is either $G'$ or $a^2G'$, we have
$g^2\in G'$ or $g^2\in a^2G'$. If $g^2\in G'$, then
\[
  h=g^4=(g^2)^2\in(G')^2=\langle v^2\rangle.
\]
Since $\langle v^2\rangle\cap\Z(G)=\langle z\rangle$, this gives
$h\in\{1,z\}$, a contradiction. Hence $g^2\in a^2G'$. Write
$g^2=a^2u^iv^j$. Then
\[
  h=g^4=(a^2u^iv^j)^2=a^4v^{2j}.
\]
Since $h,a^4\in\Z(G)$, we have $v^{2j}\in\Z(G)$. As
$\l v\r\cap\Z(G)=\langle z\rangle$ and $h\ne a^4$, it follows that
$v^{2j}=z$, and so\[j\equiv2^{n-2}\pmod{2^{n-1}}.\]

Write $g=a^kx^\ell v^d$. From $g^2\in a^2G'$ it follows that $k$ is odd and
$\ell\in\{0,1\}$. In $G/\Z(G)$, the two expressions for $g^2$ give
$\overline g^{\,2}=\overline a^{\,2}\overline v^{\,j}$ and
\[
  \overline g^{\,2}=
  \begin{cases}
    \overline a^{\,2}, & \text{if }\ell=0,\\
    \overline a^{\,2}\overline v^{\,2d+1}, & \text{if }\ell=1.
  \end{cases}
\]
The first case gives $j\equiv0\pmod{2^{n-1}}$, while the second gives
$j\equiv2d+1\pmod{2^{n-1}}$, which is odd. Both contradict the congruence for
$j$ above, so $h\notin K$. Therefore $\Z(G)\cap K=\{1,z,a^4\}$.

We now define\[t=a^4 ~~\mbox{and}~~\Z(G)\setminus\{1,z,t\}=\{s\}.\]
Since $t$ is selected by the invariant set $\Z(G)\cap K$, every isomorphism
sends the corresponding pair $(t,s)$ for one group to that for the other.
Consequently, the ordered pair
$(\kappa(t),\kappa(s))$ is an isomorphism invariant.

When $\eta=\xi$, the computations above give
\[\kappa(u)=4+2^{n+2},
  \qquad
  \kappa(uz)=4.\]
Since $a^4=uz^\eta$, we have
\[(t,s)=\begin{cases}
    (u,uz), & \text{if }\eta=0,\\
    (uz,u), & \text{if }\eta=1.
  \end{cases}\]
Moreover,
\[ (\kappa(t),\kappa(s))=
  \begin{cases}
    (4+2^{n+2},4), & \text{if }\eta=0,\\
    (4,4+2^{n+2}), & \text{if }\eta=1.
  \end{cases}\]
The two ordered pairs are different, so
$G_1(0,0)\ncong G_1(1,1)$ when $n\ge3$.

This completes the proof.\qed

By Lemma~\ref{lem:diag-offdiag}, for $n\ge3$, the groups $G_1(0,0)$ and
$G_1(1,1)$ represent two distinct isomorphism classes, while at least one further
class is represented by $G_1(0,1)$ or $G_1(1,0)$. For $n=2$, there are at least
two isomorphism classes: one is represented by $G_1(0,0)$ or $G_1(1,1)$, and
a second by $G_1(0,1)$ or $G_1(1,0)$. Thus, it remains to determine whether
$G_1(0,1)\cong G_1(1,0)$ for $n\ge2$, and whether $G_1(0,0)\cong
G_1(1,1)$ for $n=2$.

\begin{lemma}\label{lem:G_1(0,1)cong G_1(1,0)}
For every $n\ge2$, $G_1(0,1)\cong G_1(1,0). $
\end{lemma}

\proof
Let $G_1(\eta,\xi)=\l a,x\r$. Put $g=a^3$ and $h=a^2x$. Then $G_1(\eta,\xi)=\l a,x\r=\l g,h\r. $
Now we check the relations satisfied by $g$ and $h$:
\[ v':=[g,h]=[a^3,a^2x]=[a^3,x]=uvz^{\xi}, \]
and hence $v'^{\,2^{n-1}}=z$ and $v'^{\,h}=v'^{-1}$; and further,
\[ u':=h^2=(a^2x)^2=a^2x^2(av)^2=uz^{\eta+\xi}, \]
and so $g^4=a^4=uz^{\eta}=u'z^{\xi}$ and $[u',g]=1$;
finally, we obtain
\[ [v',g]=[v,a^3]=[v,a]=uv^{-1}z^{\xi}=u'v'^{-2}z^{\eta}. \]
Thus
\begin{align*}
    G_1(\eta,\xi)=\l g,h~|~&g^{8}=h^4=1,~h^2=u',~g^4=u'z^{\xi},~\xi=0,1,\\
    & [g,h]=v',~v'^{2^{n}}=1,~n\ge 2,~[u',g]=1,\\
    & v'^{2^{n-1}}=z,~v'^h=v'^{-1},~[v',g]=u'v'^{-2}z^{\eta},\eta=0,1\r\cong G_1(\xi,\eta),
\end{align*}
and so $G_1(0,1)\cong G_1(1,0)$. This completes the proof.\qed

\begin{lemma}\label{0-0-cong-1-1}
If $n=2$, then $G_1(0,0)\cong G_1(1,1)$.
\end{lemma}

\proof
Let $n=2$ and $G_1(\eta,\xi)=\l a,x\r$. Put $g=ax$.
Then $G_1(\eta,\xi)=\l a,x\r=\l g,x\r.$
Now we check the relations satisfied by $g$ and $x$:
\[ v':=[g,x]=[ax,x]=[a,x]^x=v^{-1}, \]
and hence $(v')^{2^{n-1}}=v^2=z$ and $(v')^x=(v')^{-1}$.
Moreover, $u=x^2$, and a direct calculation gives
\[ g^4=(ax)^4=(x^2a^2v)^2=a^4v^2=uz^{\eta+1}, \]
so $[u,g]=1$. Finally,
\[ [v',g]=[v^{-1},ax]=v(v^{ax})^{-1}
=uz^{\xi}=u(v')^{-2}z^{\xi+1}. \]
Put $\eta'\equiv\eta+1\pmod2$ and $\xi'\equiv\xi+1\pmod2$. Thus
\begin{align*}
    G_1(\eta,\xi)\cong\l g,x~|~&g^{8}=x^4=1,~x^2=u,~g^4=uz^{\eta+1},~\eta=0,1,\\
    & [g,x]=v',~(v')^{2^{n}}=1,~n=2,~[u,g]=1,\\
    & (v')^{2^{n-1}}=z,~(v')^x=(v')^{-1},~[v',g]=u(v')^{-2}z^{\xi+1},\xi=0,1\r\\
    &\cong G_1(\eta',\xi'),
\end{align*}
and so $G_1(0,0)\cong G_1(1,1)$. This completes the proof.\qed

Combining Lemmas~\ref{lem:diag-offdiag}--\ref{0-0-cong-1-1}, we obtain
the classification of the groups in this family.

\begin{theorem}\label{iso-3}
    Let \(G_1(\eta,\xi)\), where \(\eta,\xi\in\{0,1\}\), be as in
    Lemma~\ref{G' has a subgroup of index 2}(3)(i). Up to isomorphism,
    these groups are classified as follows:
    \begin{itemize}
        \item[(1)] If $n\ge 3$, there are exactly three classes, represented by
        \[ G_1(0,0),\quad G_1(1,1),\quad G_1(0,1). \]

        \item[(2)] If $n=2$, there are exactly two classes, represented by
        \[ G_1(0,0),\quad G_1(0,1). \]
    \end{itemize}
\end{theorem}

\vskip0.1in
\subsubsection{Exact bicyclic generating pairs}

As before, we need to determine whether $G$ can be the automorphism group of a regular dessin whose underlying graph is $\K_{2^e,2^f}$; to this end, we establish the power rules for its generators.

\begin{lemma}\label{G_1(2^{n+4};2,2^n)-power}
Let \(G=G_1(\eta,\xi)\), where \(n\ge2\). Then each generator of \(G\)
has the form \(g=a^i(ax)^j\) with at least one of \(i\) and \(j\) odd,
and satisfies $$g^{2^2}=\left\{\begin{array}{llll}
a^{2^2} & \mbox{if $j$ is even and $i$ is odd}\\
a^{2^2}v^{2j}  & \mbox{if $j$ is odd and $i$ is even }\\
1 & \mbox{if $j$ is odd and $i$ is odd}
\end{array}.\right.$$
\end{lemma}

\proof  From the defining relations of $G$, we have $$v^a=uv^{-1}z^\xi,~[v,a^2]=1,~a^v=av^2uz^\xi, ~x^a=xv^{-1}~\mbox{and}~a^x=av,$$
and further, $(a^2)^x=a^2uz^\xi, (a^4)^x=a^4$.
A direct calculation gives \(ax=xav\). Applying the conjugation relations
above and arguing inductively on \(j\), we obtain
\[
(ax)^j=x^j a^j v^{\lceil j/2\rceil},\qquad j\ge1.
\]
Here \(\lceil x\rceil\) denotes the least integer not less than \(x\).
For each integer \(s\ge2\), this yields
\[
(ax)^{2^s}=x^{2^s}a^{2^s}v^{2^{s-1}},
\]
and hence \(o(ax)=2^{n+1}\).

Since \(G=\langle a\rangle\langle ax\rangle\), each generator \(g\in G\)
has the form \(g=a^i(ax)^j\), where \(1\le i\le2^3\),
$1\leq j\leq 2^{n+1}$, and at least one of $i$ and $j$ is odd.
Furthermore, using the expression for $(ax)^j$, we obtain
$$g=a^i(ax)^j=a^ix^j a^j v^{\lceil\frac{j}{2}\rceil}=\left\{\begin{array}{llll}
a^{i+j}xv^{\frac{j-1}{2}}   & \mbox{if $j\equiv 1~(\mbox{mod}~4)$ }\\
a^{i+j}uv^{\frac{j}{2}} & \mbox{if $j\equiv 2~(\mbox{mod}~4)$}\\
a^{i+j}x v^{\frac{j-1}{2}}z^\xi & \mbox{if $j\equiv 3~(\mbox{mod}~4)$} \\
a^{i+j}v^{\frac{j}{2}} & \mbox{if $j\equiv 0~(\mbox{mod}~4)$}
\end{array}.\right.\eqno(5.1)$$

Notice that $a^4=uz^\eta \in \Z(G)$ and $[a^2,v]=1$,
so we need to consider the remaining residue classes of $i+j$ modulo $4$. By calculation,  we have $x^a=xv^{-1},~x^{a^2}=xuz^\xi$ and $x^{a^3}=xv^{-1}uz^\xi$.
\begin{itemize}
\item[(i)] If $j\equiv 1~(\mbox{mod}~4)$, then by Eq.(5.1) we have $$g^2=(a^{i+j}xv^{\frac{j-1}{2}})^2=\left\{\begin{array}{llll}
a^{2(i+j)}uv^j & \mbox{if $i+j\equiv 1~(\mbox{mod}~4)$}\\
a^{2(i+j)}z^\xi  & \mbox{if $i+j\equiv 2~(\mbox{mod}~4)$ }\\
a^{2(i+j)}v^jz^\xi & \mbox{if $i+j\equiv 3~(\mbox{mod}~4)$}\\
a^{2(i+j)}u & \mbox{if $i+j\equiv 0~(\mbox{mod}~4)$}
\end{array}.\right.\eqno(5.2)$$
Since $o(a)=8,  [a^2,v]=1$ and $a^4\in \Z(G)$, it follows that
$$g^{2^2}=\left\{\begin{array}{llll}
a^{2^2}v^{2j} & \mbox{if $i+j\equiv 1~(\mbox{mod}~2)$}\\
1  & \mbox{if $i+j\equiv 0~(\mbox{mod}~2)$ }
\end{array}.\right.$$

\item[(ii)] If $j\equiv 2~(\mbox{mod}~4)$, then $i$ is odd and $i+j$ is odd.  By Eq.(5.1) we have
$$g^2=(a^{i+j}x^2v^{\frac{j}{2}})^2=a^{2(i+j)}uz^\xi,$$ and so $g^{2^2}=a^{2^2}.$
Thus, $o(g)=o(a)=2^3$.

\item[(iii)] If $j\equiv 3~(\mbox{mod}~4)$, then by Eq.(5.1) we have $$g^2=(a^{i+j}xv^{\frac{j-1}{2}}z^\xi)^2=\left\{\begin{array}{llll}
a^{2(i+j)}v^jz^\xi & \mbox{if $i+j\equiv 1~(\mbox{mod}~4)$}\\
a^{2(i+j)}z^\xi & \mbox{if $i+j\equiv 2~(\mbox{mod}~4)$ }\\
a^{2(i+j)}uv^j & \mbox{if $i+j\equiv 3~(\mbox{mod}~4)$}\\
a^{2(i+j)}u & \mbox{if $i+j\equiv 0~(\mbox{mod}~4)$}
\end{array},\right.\eqno(5.3)$$ and further,
$$g^{2^2}=\left\{\begin{array}{llll}
a^{2^2}v^{2j} & \mbox{if $i+j\equiv 1~(\mbox{mod}~2)$}\\
1  & \mbox{if $i+j\equiv 0~(\mbox{mod}~2)$ }
\end{array}.\right.$$

\item[(iv)] If $j\equiv 0~(\mbox{mod}~4)$, then $i$ is odd and $i+j$ is odd.  By Eq.(5.1) we have
$$g^2=(a^{i+j}v^{\frac{j}{2}})^2=a^{2(i+j)},$$ and then $g^{2^2}=a^{2^2}.$
So $o(g)=o(a)=2^3$.
\end{itemize}

In conclusion,  we have $$g^{2^2}=\left\{\begin{array}{llll}
a^{2^2} & \mbox{if $j$ is even and $i$ is odd}\\
a^{2^2}v^{2j}  & \mbox{if $j$ is odd and $i$ is even }\\
1 & \mbox{if $j$ is odd and $i$ is odd}
\end{array}.\right.$$ This completes the proof of the lemma.\qed

The following lemma shows that the group $G_1(\eta,\xi)$ can occur as the automorphism group of a regular dessin whose underlying graph is $\K_{2^e,2^f}$,
and moreover provides all generating pairs of such regular dessins.

\begin{lemma}\label{G_1(2^{n+4};2,2^n)-generating pairs}
Let $G=G_1(\eta,\xi)$ be as in
Lemma~\ref{G' has a subgroup of index 2}(3)(i), and let
$$\Omega=\{(b,w)=(a^i(ax)^j,a^k(ax)^{\ell}) \mid o(b)=2^e,\ o(w)=2^f,\ \langle b,w\rangle=G,\ \langle b\rangle\cap\langle w\rangle=1\}$$
be the set of all generating pairs of $G$ of type $(2^e,2^f)$, where $e\geq f\geq 2$. Then $$(e,f)=(n+1,3)$$ and the following statements hold.
\begin{itemize}
\item[(1)] If $n=2$, then $|\Omega|=2\cdot 2^{8}$, where
\[1\leq i,j,k,\ell\leq 2^3,\quad i\equiv\ell\pmod2,\quad j\equiv k\equiv i+1\pmod2.\]
\item[(2)] If $n>2$, then $|\Omega|=2^{2n+4}$, where
\[1\leq i,k\leq 2^3,\ 1\leq j,\ell\leq 2^{n+1},\ j,k\ \mbox{are both odd},\ i,\ell\ \mbox{are both even}.\]
\end{itemize}
\end{lemma}

\proof Let $(b,w)=(a^i(ax)^j,a^k(ax)^{\ell})\in \Omega$. Then $$o(b)=2^e, o(w)=2^f, \l b,w\r=G~~\mbox{and}~~\l b\r\cap\l w\r=1,$$ where $e\geq f\geq 2$.
The fact $2^{e+f}=|G|=2^{n+4}$ implies that $e+f=n+4$. By
Lemma~\ref{G_1(2^{n+4};2,2^n)-power}, the maximum order of an element of $G$
is $2^{n+1}$; hence $\exp(G)=2^{n+1}$. By Lemma~\ref{exponent}, we have
$2^e=\exp(G)$. It follows that $e=n+1$. Since $e+f=n+4$, we obtain
\[
  (e,f)=(n+1,3).
\]

If $n=2$, then $o(b)=o(w)=2^3$. Since $\l b\r\cap \l w\r=1$, it follows from  Lemma~\ref{G_1(2^{n+4};2,2^n)-power} that $\{b^{2^2},w^{2^2}\}=\{a^{2^2}, a^{2^2}v^2\}$
and $b^{2^2}\neq w^{2^2}$,  that is,
\begin{itemize}
\item $i$ and $\ell$ are even, $j$ and $k$ are odd and $b^{2^2}=a^{2^2}v^2, w^{2^2}=a^{2^2}$; or
\item $i$ and $\ell$ are odd, $j$ and $k$ are even and $b^{2^2}=a^{2^2}, w^{2^2}=a^{2^2}v^2.$
\end{itemize}
As $1\leq i,j,k,\ell\leq2^3$,  we have $|\Omega|=2\cdot 2^8$, as stated in part (1).

If $n>2$, then $o(b)=2^{n+1}>2^3$, and by Lemma~\ref{G_1(2^{n+4};2,2^n)-power}, we obtain that $j$ and $k$ are odd and $i$ and $\ell$ are even.
In this case, $(b^{2^{e-1}}, w^{2^{f-1}})=(v^{2^{n-1}},a^{2^2})$,  which satisfies  $\l b\r\cap \l w\r=1$.  Hence $|\Omega|=2^{2n+4}$, as stated in part (2).
\qed

\vskip0.1in
\subsubsection{Automorphisms of $G_1(\eta,\xi)$}

By Lemma~\ref{iso-criterion}, the number of non-isomorphic regular dessins associated with the automorphism group $G=G_1(\eta,\xi)$ is equal to the number of orbits of $\Aut(G)$ acting on $\Omega$,
and the size of each orbit coincides with $|\Aut(G)|$. Consequently, the next step is to determine the order of $\Aut(G)$.

\begin{lemma}\label{G_1(2^{n+4};2,2^n)-automorphisms}
Let $G=G_1(\eta,\xi)=\l a,x\r$ be as listed in
Lemma~\ref{G' has a subgroup of index 2}(3). Then
$$|\Aut(G)|=\left\{\begin{array}{ll}
2^{2n+4} & \mbox{if $n>2$ and $\eta+\xi\equiv0\pmod2$ }\\
2^{2n+3} & \mbox{if $n>2$ and $\eta+\xi\equiv1\pmod2$}\\
2^{8}  & \mbox{if $n=2$ }
\end{array}.\right.$$
\end{lemma}
\proof  Since $G=\l a,x\r=\l a\r\l ax\r\cong\ZZ_{2^3}\ZZ_{2^{n+1}}$,  it follows that each automorphism $\sigma\in \Aut(G)$ can be written in the following form
$$\sigma:\left\{\begin{array}{ll}
a\longmapsto a^i(ax)^j \\
x\longmapsto a^k(ax)^{\ell}
\end{array},\right.$$
where $1\leq i,k\leq 2^3,~1\leq j,\ell\leq 2^{n+1}$.  Thus the order of $\Aut(G)$ is equal to the number of all possible choices of $i, j, k$ and $\ell$ satisfying the defining relations.

Since $\sigma\in \Aut(G)$, we have $|a^\sigma|=|a|$, $|x^\sigma|=|x|$,  and $(x^2)^\sigma=u^\sigma,~(a^4)^\sigma=(uz^\eta)^\sigma$, and further, $\sigma$ preserves the following defining relations:
\[ [a,x]^\sigma=v^\sigma,~|v^\sigma|=2^n,~ [u,a]^\sigma=1,~ (v^{2^{n-1}})^\sigma=z^\sigma,~ (v^x)^\sigma=(v^{-1})^\sigma,~ [v,a]^\sigma=(uv^{-2}z^\xi)^\sigma.\]

\vskip0.1in
{\bf Case~1:~$n>2$}
\vskip0.1in
By Lemma~\ref{G_1(2^{n+4};2,2^n)-power},  the conditions $|a^\sigma|=|a^i(ax)^j|=2^3$ and $|x^\sigma|=|a^k(ax)^{\ell}|=2^2$ mean that $j$ is even and $i,k,\ell$ are all odd.
Then by Eq.(5.1), we have $$a^\sigma=a^i(ax)^j=\left\{\begin{array}{ll}
a^{i+j}uv^{\frac{j}{2}} & \mbox{if $j\equiv 2~(\mbox{mod}~4)$}\\
a^{i+j}v^{\frac{j}{2}} & \mbox{if $j\equiv 0~(\mbox{mod}~4)$}
\end{array}\right. $$
and $$ x^\sigma=a^k(ax)^{\ell}=\left\{\begin{array}{ll}
a^{k+\ell}xv^{\frac{\ell-1}{2}} & \mbox{if $\ell \equiv 1~(\mbox{mod}~4)$}\\
a^{k+\ell}xv^{\frac{\ell-1}{2}}z^\xi & \mbox{if $\ell \equiv 3~(\mbox{mod}~4)$}
\end{array}.\right.$$
It follows from Eq.(5.2) and Eq.(5.3) that  $$u^\sigma=(x^2)^\sigma=(x^\sigma)^2=(a^k(ax)^\ell)^2=\left\{\begin{array}{ll}
a^{2(k+\ell)}z^\xi=uz^{\xi+\eta} & \mbox{if $k+\ell\equiv 2~(\mbox{mod}~4)$}\\
a^{2(k+\ell)}u=u & \mbox{if $k+\ell\equiv 0~(\mbox{mod}~4)$}
\end{array}.\right.\eqno(5.4)$$
As $u,z\in \Z(G)$ and $[a^2,v]=1$, we have $[u,a]^\sigma=[u^\sigma,a^\sigma]=1$. A direct calculation gives
$$v^\sigma=[a^\sigma,x^\sigma]=[a^i(ax)^j,a^k(ax)^{\ell}]=[a^{i+j}v^{\frac{j}{2}},a^{k+\ell}xv^{\frac{\ell-1}{2}}]=[a^{i+j}v^{\frac{j}{2}}, xv^{\frac{\ell-1}{2}}]=v^{\ell-j}~\mbox{or}~v^{\ell-j}uz^\xi.$$
Since ${\ell-j}$ is odd, it follows that $|v^\sigma|=2^n$ and $$z^\sigma=(v^{2^{n-1}})^\sigma=(v^\sigma)^{2^{n-1}}=v^{2^{n-1}(\ell-j)}=v^{2^{n-1}}=z.$$
Furthermore, since $k+\ell$ is even and $[v,a^2]=1$, we have $$(v^\sigma)^{x^\sigma}=(v^\sigma)^{a^{k+\ell}xv^{(\ell-1)/2}}=(v^\sigma)^x=(v^{-1})^\sigma.$$
Thus the relation $(v^x)^\sigma=(v^{-1})^\sigma$ is automatically satisfied.

Moreover, the relation $[v,a]^\sigma=(uv^{-2}z^\xi)^\sigma$ yields $$u^\sigma v^{-2(\ell-j)}z^\xi=(uv^{-2}z^\xi)^\sigma=[v^\sigma,a^\sigma]=[v^{\ell-j},a^{i+j}v^{\frac{j}{2}}]=uv^{-2(\ell-j)}z^\xi,$$
hence $u^\sigma=u.$ Thus, among all the defining relations, only the relation $u^\sigma=u$ imposes a restriction on the parameters.
By Eq.(5.4), the condition $u^\sigma=u$ is equivalent to:
\begin{itemize}
\item if $\eta+\xi\equiv 0\pmod 2$, then every pair $(k,\ell)$ with $k,\ell$ odd is admissible;
\item if $\eta+\xi\equiv 1\pmod 2$, then $k+\ell\equiv 0\pmod 4$ (with $k,\ell$ odd).
\end{itemize}
Therefore, when $\eta+\xi\equiv0\pmod2$, the numbers of choices for
$i,j,k,\ell$ are $2^2,2^n,2^2,2^n$, respectively. When
$\eta+\xi\equiv1\pmod2$, the numbers of choices for $i,j,(k,\ell)$ are
$2^2,2^n,2^{n+1}$, respectively.
Hence
$$|\Aut(G)|=\left\{\begin{array}{ll}
2^{2n+4} & \mbox{if } \eta+\xi\equiv 0\pmod 2\\
2^{2n+3} & \mbox{if } \eta+\xi\equiv 1\pmod 2
\end{array}.\right.$$

\vskip0.1in
{\bf Case~2:~$n=2$}
\vskip0.1in

If $n=2$, then $|v|=2^2$ and $|ax|=2^3$,  so $1\leq i,j,k,\ell\leq 2^3.$
By Lemma~\ref{G_1(2^{n+4};2,2^n)-power}, the conditions $|a^\sigma|=|a^i(ax)^j|=2^3$ and $|x^\sigma|=|a^k(ax)^{\ell}|=2^2$ imply that either
\begin{itemize}
\item[(i)] $j$ is even and $i,k,\ell$ are all odd; or
\item[(ii)]$i$ is even and $j,k,\ell$ are all odd.
\end{itemize}

\vskip0.1in
For case (i), the same calculation as in Case~1 above shows that the relation $[v,a]^\sigma=(uv^{-2}z^\xi)^\sigma$ is equivalent to $u^\sigma=u$. By Eq.(5.4),
$$u^\sigma=\left\{\begin{array}{ll}
uz^{\eta+\xi} & \mbox{if } k+\ell\equiv 2\pmod 4,\\
u & \mbox{if } k+\ell\equiv 0\pmod 4.
\end{array}\right.$$
Thus $(k,\ell)$ has $2^4$ choices if $\eta+\xi\equiv 0\pmod 2$, and $2^3$ choices if $\eta+\xi\equiv 1\pmod 2$. Together with $2^2$ choices for $i$ and $2^2$ choices for $j$, case (i) contributes $2^8$ automorphisms when $\eta+\xi\equiv 0\pmod 2$, and $2^7$ automorphisms when $\eta+\xi\equiv 1\pmod 2$.

\vskip0.1in
We now turn to case (ii), where $i$ is even and $j,k,\ell$ are all odd. By Eq.(5.1),
$$a^\sigma=\left\{\begin{array}{ll}
a^{i+j}xv^{\frac{j-1}{2}} & \mbox{if } j\equiv 1\pmod 4\\
a^{i+j}xv^{\frac{j-1}{2}}z^\xi & \mbox{if } j\equiv 3\pmod 4
\end{array}\right.$$
and
$$x^\sigma=\left\{\begin{array}{ll}
a^{k+\ell}xv^{\frac{\ell-1}{2}} & \mbox{if } \ell\equiv 1\pmod 4\\
a^{k+\ell}xv^{\frac{\ell-1}{2}}z^\xi & \mbox{if } \ell\equiv 3\pmod 4
\end{array}.\right.$$
A direct calculation gives
$$u^\sigma=(x^\sigma)^2=\left\{\begin{array}{ll}
u & \mbox{if } k+\ell\equiv 0\pmod 4\\
uz^{\eta+\xi} & \mbox{if } k+\ell\equiv 2\pmod 4
\end{array},\right. \eqno(5.5)$$ and hence $[u,a]^\sigma=[u^\sigma,a^\sigma]=1,$ since $u,z\in \Z(G)$.

Furthermore,  using $[a^2,v]=1$,  a direct calculation yields
$$v^\sigma=[a^\sigma,x^\sigma]=[a^{i+j}xv^{\frac{j-1}{2}},a^{k+\ell}xv^{\frac{\ell-1}{2}}]=[a^{i+j}xv^{\frac{j-1}{2}},xv^{\frac{\ell-1}{2}}]=v^{-j}(uz^\xi)^{\frac{\ell-1}{2}}~\text{or}~v^{-j}(uz^\xi)^{\frac{\ell+1}{2}},$$
which has order $4$.  Consequently,
$$z^\sigma=(v^2)^\sigma=(v^\sigma)^2=v^{-2j}=v^2=z,$$  and
$$(v^\sigma)^{x^\sigma}=(v^{-j}(uz^\xi)^{\frac{\ell\pm 1}{2}})^{a^{k+\ell}xv^{(\ell-1)/2}}=v^j(uz^\xi)^{\frac{\ell\pm 1}{2}}=(v^\sigma)^{-1}.$$
Thus the relations $|z^\sigma|=|z|$ and $(v^x)^\sigma=(v^{-1})^\sigma$ are automatically satisfied.

Finally, the relation $[v,a]^\sigma=(uv^{-2}z^\xi)^\sigma$ gives
$$u^\sigma z^{1+\xi}=(uv^{-2}z^\xi)^\sigma=[v^\sigma,a^\sigma]=[v^{-j},a^{i+j}xv^{\frac{j-1}{2}}]=uz^\xi,$$
which forces $u^\sigma=uz$ (since $v^{2j}=z$).  With $u^\sigma=uz$,  the relation $(a^4)^\sigma=(a^\sigma)^4=a^4v^{2j}=uz^{1+\eta}=(uz^\eta)^\sigma$ also holds.

In summary, within case (ii) (i.e., $i$ even and $j,k,\ell$ odd), $\sigma$ is an automorphism of $G$ if and only if $u^\sigma=uz$.
By Eq.(5.5), this occurs precisely when $k+\ell\equiv 2\pmod 4$ and $\eta+\xi\equiv 1\pmod 2$. Under these conditions, $i$, $j$ and $(k,\ell)$ have $2^2$, $2^2$, and $2^3$ choices, respectively, yielding $2^7$ automorphisms.

Combining the contributions from both cases, we obtain
$$|\Aut(G)|=\left\{\begin{array}{ll}
2^8 & \mbox{if } \eta+\xi\equiv 0\pmod 2,\\
2^7+2^7=2^8 & \mbox{if } \eta+\xi\equiv 1\pmod 2.
\end{array}\right.$$
Hence, in all cases, $|\Aut(G)|=2^8$ when $n=2$. This completes the proof of the lemma.
\qed

\subsubsection{Counting regular dessins}

Combining
Lemmas~\ref{G_1(2^{n+4};2,2^n)-generating pairs}
and~\ref{G_1(2^{n+4};2,2^n)-automorphisms} yields the enumeration of
non-isomorphic regular dessins of $\K_{2^e,2^f}$ whose automorphism group is
isomorphic to $G_1(\eta,\xi)$.

\begin{lemma}\label{G_1(2^{n+4};2,2^n)-number}
There are exactly four non-isomorphic regular dessins of
\(\K_{2^e,2^f}\) whose automorphism group is isomorphic to
\(G_1(\eta,\xi)\) for some \(\eta,\xi\in\{0,1\}\).
\end{lemma}

\proof
Let $G=G_1(\eta,\xi)$, and let $\Omega$ be the set of its exact generating
pairs of type $(2^e,2^f)$. Let $n(G)$ denote the number of non-isomorphic
regular dessins of \(\K_{2^e,2^f}\) whose automorphism group is isomorphic
to \(G\). By Lemma~\ref{iso-criterion} and
Lemmas~\ref{G_1(2^{n+4};2,2^n)-generating pairs}
and~\ref{G_1(2^{n+4};2,2^n)-automorphisms},
\[
  n(G)=\frac{|\Omega|}{|\Aut(G)|}=
  \begin{cases}
    1, & \text{if }n>2\text{ and }\eta+\xi\equiv0\pmod2,\\
    2, & \text{otherwise}.
  \end{cases}
\]

By Theorem~\ref{iso-3}, the relevant isomorphism classes are represented by
$G_1(0,0)$, $G_1(0,1)$, and $G_1(1,1)$ when \(n\ge3\), and by
$G_1(0,0)$ and $G_1(0,1)$ when \(n=2\). Consequently, for \(n\ge3\),
\[
  n(G_1(0,0))+n(G_1(0,1))+n(G_1(1,1))
  =1+2+1=4,
\]
and for \(n=2\),
\[
  n(G_1(0,0))+n(G_1(0,1))=2+2=4.
\]
Hence, for every \(n\ge2\), the groups \(G_1(\eta,\xi)\) yield a total of
four non-isomorphic regular dessins. This completes the proof.\qed

\vskip0.2in
\subsection{The groups $G_2(2^{n+4};2,2^n)$}
\vskip0.15in

  We now turn to the case $G_2(2^{n+4};2,2^n)$, where $n\geq 4$.  Let \[\begin{array}{lll}
     G=G_2(2^{n+4};2,2^n)=\l a,x~|&a^{16}=x^4=1,~x^2=u,~a^4=uv^{2^{n-2}}z^\eta,~\eta=0,1,\\
               &[a,x]=v, v^{2^n}=1,~n\geq 4,~u^a=uz,~v^{2^{n-1}}=z,\\
               &v^x=v^{-1}z,~[u,v]=1,[v,a]=uv^{-2+2^{n-2}}z^\xi,~\xi=0,1\r,
               \end{array}\]
where $\Z(G)=\l z\r\cong \ZZ_2$,~$G'=\l u,v\r\cong \ZZ_2\times \ZZ_{2^n}$ and $G=\l ax\r\l a\r$. Since the group $G$ depends on the parameters $\eta$ and $\xi$, for convenience we denote it by
\[
  G_2(\eta,\xi):=G_2(2^{n+4};2,2^n),
\]
where $\eta,\xi\in\{0,1\}$.

\subsubsection{Isomorphism classes of $G_2(\eta,\xi)$}

We first determine the isomorphism classes of the groups $G_2(\eta,\xi)$. The following result shows that there are at most $2$ isomorphism classes.

\begin{lemma}\label{lem:G_2(0,0)cong G_2(1,1)}
    The following isomorphisms hold:
    \[
    G_2(0,0)\cong G_2(1,1),
    \qquad
    G_2(0,1)\cong G_2(1,0).
    \]
\end{lemma}

\proof
Let $G_2(\eta,\xi)=\langle a,x\rangle$. Put $h=a^3$. Then we have
$G_2(\eta,\xi)=\l a,x\r=\l h,x \r. $
Now we check the relations satisfied by $h$ and $x$:
\[ v':=[h,x]=[a^3,x]=(x^{a^3})^{-1}x=(xv^{-1}a^{-4}z^{\xi+\eta})^{-1}x=a^4z^{\xi+\eta}v, \]
and hence $(v')^{2^{n-1}}=z$ and
$(v')^x=(a^4z^{\xi+\eta}v)^x=a^{-4}z^{\xi+\eta}v^{-1}z=(v')^{-1}z$;
since $x^2=u$, we have $[u,v']=1$ and $u^h=u^{a^3}=u^a=uz$; moreover,
\[  h^4=a^{-4}=uv^{-2^{n-2}}z^{\eta}=u(v')^{2^{n-2}}z^{\eta+1}, \]
and
\[ [v',a]=[a^4z^{\xi+\eta}v,a]=[a^4v,a]=[v,a]
=uv^{-2+2^{n-2}}z^{\xi}=u(v')^{-2+2^{n-2}}z^{\xi+1}. \]
Since $a^2$ centralizes $v'$, we also have $[v',h]=[v',a]$.
In conclusion, we have
\[\begin{array}{lll}
     G_2(\eta,\xi)=\l h,x~|&h^{16}=x^4=1,~x^2=u,~h^4=u(v')^{2^{n-2}}z^{\eta+1},~\eta=0,1,\\
               &[h,x]=v',~(v')^{2^n}=1,~n\geq 4,~u^h=uz,(v')^{2^{n-1}}=z,\\
               &(v')^x=(v')^{-1}z,~[u,v']=1,[v',h]=u(v')^{-2+2^{n-2}}z^{\xi+1},~\xi=0,1\r,
               \end{array}\]
which gives $G_2(0,0)\cong G_2(1,1)$ and $G_2(0,1)\cong G_2(1,0)$. This completes the proof.\qed

It remains to determine whether the two representatives $G_2(0,0)$ and
$G_2(0,1)$ are isomorphic.

\begin{lemma}\label{lem:G_2(0,0)ncong G_2(0,1)}
    The groups $G_2(0,0)$ and $G_2(0,1)$ are non-isomorphic.
\end{lemma}

\proof
Let $G=G_2(\eta,\xi)$ and $N=G'=\langle u\rangle\times\l v\r$.
We first note that
\[
  g^2=z\quad\Longrightarrow\quad g\in N.
\]
Indeed, if \(g^2=z\), then its image in
$G/N\cong\ZZ_4\times\ZZ_2$ is the identity. Hence, if \(g\notin N\), its coset is one of $a^2N$, $xN$ and $a^2xN$. Reducing the defining relations modulo $\langle v^2\rangle$ in the three cases gives
$g^2\langle v^2\rangle=u\langle v^2\rangle$, which contradicts \(g^2=z\)
because $z\in\langle v^2\rangle$ and $u\notin\langle v^2\rangle$.

To distinguish \(G_2(0,0)\) and \(G_2(0,1)\), we use the existence of a
\(Q_8\)-subgroup as an isomorphism invariant. We prove the following claim.

\textit{\bf Claim.} $G\text{ contains }Q_8
  \quad\Longleftrightarrow\quad
  \eta\equiv\xi+1\pmod2.$
  
Suppose that \(G\) contains a subgroup \(Q\) with \(Q\cong Q_8\). Since \(N\)
is abelian, \(Q\nleq N\). Choose \(g\in Q\setminus N\). Then
$Q'=\langle g^2\rangle\le N$, and because \(g\notin Q'\), its square is the
central involution of \(Q\). If \(g^2=z\), this observation would give
\(g\in N\), a
contradiction. Hence
\[
  g^2\in\{u,uz\}.
\]
If $Q\cap N$ contained an element $w\notin Q'$, then $w\in Q\setminus Q'$ and
$w^2=g^2$. On the other hand, \(w\) has order \(4\) in the abelian group \(N\),
so $w^2=z$. Hence $g^2=z$, contradicting this observation because
\(g\notin N\). Therefore
\[
  Q\cap N=Q'=\langle g^2\rangle.
\]
Consequently,
\[
  QN/N\cong Q/Q'\cong\ZZ_2\times\ZZ_2
\]
is the unique \(V_4\) subgroup of $G/N\cong\ZZ_4\times\ZZ_2$. After relabelling
the three noncentral cosets of \(Q\), we may take
\[
  q_1=xv^j\in Q\cap xN,\qquad
  q_2=a^2v^k\in Q\cap a^2N.
\]
In \(Q_8\), these elements satisfy
$q_1^2=q_2^2=[q_1,q_2]$. A direct calculation gives
\[
  q_1^2=uz^j,
  \qquad
  q_2^2=uv^{2^{n-2}+2k}z^\eta,
\]
and
\[
  [q_1,q_2]=uz^{k+\xi+1}v^{2^{n-2}+2k}.
\]
The relation $q_2^4=1$ yields
$4k+2^{n-1}\equiv0\pmod{2^n}$, so \(k\) is even. Comparing
$q_1^2=q_2^2=[q_1,q_2]$ therefore gives
\[
  \eta\equiv k+\xi+1\equiv\xi+1\pmod2.
\]

Conversely, suppose that $\eta\equiv\xi+1\pmod2$. Put
\[
  q_1=xv^\xi,\qquad
  q_2=a^2v^{2^{n-3}}.
\]
Using the defining relations and the preceding commutator formula with
$j=\xi$ and $k=2^{n-3}$, we obtain
\[
  q_1^2=q_2^2=[q_1,q_2]=uz^\xi.
\]
Moreover, $q_1^4=q_2^4=1$ and $q_1^{q_2}=q_1^{-1}$. Hence
$\langle q_1,q_2\rangle\cong Q_8$.

Thus \(G_2(\eta,\xi)\) contains \(Q_8\) exactly when \(\eta\ne\xi\). In
particular, \(G_2(0,1)\) contains \(Q_8\), while \(G_2(0,0)\) does not.
Therefore $G_2(0,0)\ncong G_2(0,1)$. This completes the proof.\qed

Combining Lemmas~\ref{lem:G_2(0,0)cong G_2(1,1)}--\ref{lem:G_2(0,0)ncong G_2(0,1)}, we obtain the following classification theorem.

\begin{theorem}\label{iso-G2}
    The groups $G_2(\eta,\xi)$ with $\eta,\xi\in\{0,1\}$ fall into exactly two isomorphism classes, represented by $G_2(0,0)$ and $G_2(0,1)$.
\end{theorem}

\subsubsection{Power formulas and non-occurrence as automorphism groups}

\vskip0.1in
To determine whether these groups can occur as automorphism groups of regular
dessins with underlying graph $\K_{2^e,2^f}$, we first establish power formulas
for elements of $G_2(\eta,\xi)$.

\begin{lemma}\label{G_2(2^{n+4};2,2^n)-power}
Let \(G=G_2(\eta,\xi)\), where \(n\ge4\). Then every generator of \(G\)
can be written as
\[g=a^i(ax)^j,\qquad 1\leq i\leq2^4,\quad 1\leq j\leq2^{n+1},\]
where at least one of \(i\) and \(j\) is odd, and
\[g^{2^2}=\left\{
\begin{array}{ll}
a^{2^2}v^{2j}  & \text{if } j\equiv 1\pmod{4}\text{ and } i \text{ is even}\\
a^{2^2}v^{2j}z  & \text{if } j\equiv 3\pmod{4}\text{ and } i \text{ is even}\\
1  & \text{if } j\text{ is odd and } i\text{ is odd}\\
a^{2^2}z^{\frac{i-1}{2}} & \text{if } j \text{ is even and } i \text{ is odd}
\end{array}.\right.\]
\end{lemma}

\proof From the definition of $G_2(\eta,\xi)$, we have $$[u,a^2]=[v,a^2]=[v,x^2]=1,~(v^2)^x=v^{-2},~ a^x=av,~v^a=a^4v^{-1}z^{\xi+\eta}~\mbox{and}~a^8=z,$$ and furthermore,
$x^a=xv^{-1}, x^{a^2}=xa^{-4}z^{\xi+\eta}, x^{a^3}=xv^{-1}a^{-4}z^{\xi+\eta},~x^{a^4}=xz$, and more generally, $x^{a^{4t}}=xz^{t}$ for any positive integer $t$.
A direct calculation yields $$(ax)^j=\left\{\begin{array}{llll}
xa^jv^{\frac{j+1}{2}} & \mbox{if $j\equiv 1~(\mbox{mod}~4)$ }\\
x^2a^jv^{\frac{j}{2}}z & \mbox{if $j\equiv 2~(\mbox{mod}~4)$}\\
x^3a^jv^{\frac{j+1}{2}} & \mbox{if $j\equiv 3~(\mbox{mod}~4)$} \\
a^jv^{\frac{j}{2}} & \mbox{if $j\equiv 0~(\mbox{mod}~4)$}
\end{array}.\right.$$ In particular,
\[(ax)^{2^s}=v^{2^{s-1}}~\mbox{for}~s\geq 4,\] and hence, $o(ax)=2^{n+1}.$

Since \(G=\langle a\rangle\langle ax\rangle\), every generator of \(G\)
has the form described in the lemma. Substituting the expression for
$(ax)^j$ obtained above, we have
$$g=a^i(ax)^j=\begin{cases}
a^{i+j}xv^{\frac{j-1}{2}}z^{\frac{j-1}{4}} & \text{if } j\equiv 1\pmod{4}\\
a^{i+j}x^2v^{\frac{j}{2}}z & \text{if } j\equiv 2\pmod{4}\\
a^{i+j}xv^{\frac{j-1}{2}-2^{n-2}}z^{\xi+\frac{j+1}{4}} & \text{if } j\equiv 3\pmod{4}\\
a^{i+j}v^{\frac{j}{2}} & \text{if } j\equiv 0\pmod{4}
\end{cases}.\eqno(5.6)$$

We now compute $g^4$ in order to establish the formula stated in the lemma. Four cases are distinguished according to the congruence class of $j$ modulo $4$.

\begin{itemize}
\item[(i)] If $j\equiv 1\pmod{4}$,  then by Eq.(5.6), $$g^2=(a^{i+j}xv^{\frac{j-1}{2}}z^{\frac{j-1}{4}})^2=\left\{\begin{array}{llll}
a^{2(i+j)}uv^jz^{\frac{i}{4}+1} & \mbox{if $i+j\equiv 1~(\mbox{mod}~4)$}\\
a^{2(i+j)}v^{2^{n-2}}z^{\frac{i+j-2}{4}}z^\xi  & \mbox{if $i+j\equiv 2~(\mbox{mod}~4)$ }\\
a^{2(i+j)}v^{j+2^{n-2}}z^{\frac{i+2j}{4}+\xi} & \mbox{if $i+j\equiv 3~(\mbox{mod}~4)$}\\
a^{2(i+j)}uz^{\frac{i+j}{4}} & \mbox{if $i+j\equiv 0~(\mbox{mod}~4)$}
\end{array}.\right.$$ Simplifying the above expression according to the parity of $i+j$, we obtain
$$g^{2^2}=\left\{\begin{array}{llll}
a^{2^2}v^{2j}& \mbox{if $i+j\equiv 1~(\mbox{mod}~2)$}\\
1 & \mbox{if $i+j\equiv 0~(\mbox{mod}~2)$ }
\end{array}.\right.$$

\item[(ii)] If $j\equiv 2~(\mbox{mod}~4)$, then both $i$ and $i+j$ are odd. Since $[a^2,u]=[a^2,v]=1$, it follows from  Eq.(5.6) that
$$g^{2}=(a^{i+j}x^{2}v^{\frac{j}{2}}z)^2=a^{2(i+j)}u^a(v^{\frac{j}{2}})^auv^{\frac{j}{2}}=a^{2(i+j)+2j}z^{1+\xi+\eta}.$$  Thus
$$g^{2^2}=a^{2^2(i+j)}a^{2^2j}=a^{2^2(i+j)}z =a^{2^2}z^{\frac{i+j+1}{2}}=a^{2^2}z^{\frac{i-1}{2}}.$$

\item[(iii)] If $j\equiv 3~(\mbox{mod}~4)$, then by Eq.(5.6) we have
$$g^{2}=(a^{i+j}x v^{\frac{j-1}{2}-2^{n-2}}z^{\xi +\frac{j+1}{4}})^2=\left\{\begin{array}{llll}
a^{2(i+j)}v^{j-2^{n-2}\frac{j-1}{2}}z^{\frac{i+j+3}{4}+\xi} & \mbox{if $i+j\equiv 1~(\mbox{mod}~4)$}\\
a^{2(i+j)}v^{2^{n-2}}z^{\frac{i+j+2}{4}+\xi}  & \mbox{if $i+j\equiv 2~(\mbox{mod}~4)$ }\\
a^{2(i+j)}uv^{j}z^{\frac{i}{4}+1} & \mbox{if $i+j\equiv 3~(\mbox{mod}~4)$}\\
a^{2(i+j)}uz^{\frac{i+j}{4}+1} & \mbox{if $i+j\equiv 0~(\mbox{mod}~4)$}
\end{array}.\right.$$  Hence
$$g^{2^2}=\left\{\begin{array}{llll}
a^{2^2}v^{2j}z& \mbox{if $i+j\equiv 1~(\mbox{mod}~2)$}\\
1 & \mbox{if $i+j\equiv 0~(\mbox{mod}~2)$ }
\end{array}.\right.$$

\item[(iv)] If $j\equiv 0~(\mbox{mod}~4)$, then both $i$ and $i+j$ are odd. By Eq.(5.6),
$$g^2=(a^{i+j}v^{\frac{j}{2}})^2=a^{2(i+j)}(v^{{\frac{j}{2}}})^av^{\frac{j}{2}}=a^{2(i+j)+2j}=a^{2i}.$$ Therefore,
$$g^{2^2}=a^{2^2i}=a^{2^2}z^{\frac{i-1}{2}}.$$
\end{itemize}

Combining the four cases above completes the proof. \qed

We now prove that \(G_2(\eta,\xi)\) cannot be the automorphism group of a
regular dessin whose underlying graph is \(\K_{2^e,2^f}\), where
\(e\ge f\ge2\).

\begin{lemma}\label{G_2(2^{n+4};2,2^n)-number}
There exists no regular dessin of type $(2^e,2^f)$ with automorphism group $G_2(\eta,\xi)$, where $e\geq f\geq 2$.
\end{lemma}
\proof
Suppose to the contrary that there exists a regular dessin
$\mathcal{D}(G,b,w)$ of type $(2^e,2^f)$ with automorphism group
$G=G_2(\eta,\xi)$.
By Proposition~\ref{fundamental} and Lemma~\ref{G_2(2^{n+4};2,2^n)-power}, $(b,w)=(a^i(ax)^j,\,a^k(ax)^\ell)$ is a generating pair of $G$ such that
\[o(b)=2^e,~o(w)=2^f,~\langle b,w\rangle=G,~\mbox{and}~\langle b\rangle\cap\langle w\rangle=1.\]

Since \(b\) and \(w\) are generators of \(G\), at least one of \(i,j\) is
odd, and at least one of \(k,\ell\) is odd. By
Lemma~\ref{G_2(2^{n+4};2,2^n)-power}, the order of any element of $G$ is one of
$2^{n+1}$ ($n\geq4$), $2^4$, or $2^2$; hence the exponent of $G$ is $2^{n+1}$.
The equality $2^{e+f}=|G|=2^{n+4}$ implies that $e+f=n+4$, and by Lemma~\ref{exponent}, we have $e=n+1$. Thus $f=3$, and hence
\[(e,f)=(n+1,3),~n\geq 4.\]
However, by Lemma~\ref{G_2(2^{n+4};2,2^n)-power}, there is no generator of order $2^3$. This contradicts the fact that $o(w)=2^f=2^3$. Therefore, no such regular dessin exists.\qed

\vskip0.2in
\section{The case $G(2^{n+m+2};2,2^n)$}\label{sec:case4}
\vskip0.15in

In contrast to the preceding section, we now consider the groups $G=G(2^{n+m+2};2,2^n)$, where $G'\cong \mathbb{Z}_2\times \mathbb{Z}_{2^n}$ with $n\geq 2$, and $G/\Phi(G')$ possesses a normal elementary abelian subgroup of order $8$. This additional structural property will lead to a different enumeration of regular dessins, as we shall see in the sequel.
\vskip0.1in
Let
\begin{align*}
    G=G(2^{n+m+2};2,2^n)=\l a,x~|~&[a,x]=v,\quad v^{2^n}=1,\quad v^{2^{n-1}}=z,\quad x^2\in\langle z\rangle,\\
&[v,a]=uv^{2+4t},\quad u^2=[v,u]=1,\quad u^x=u,\quad v^x=v^{-1},\\
&a^{2^m}=uz^\eta \ \text{or} \ a^{2^m}=uv^{2^{n-2}}z^\eta,\quad \eta\in\{0,1\} \r,
\end{align*}
where $m,n\geq 2$ and $t$ is an integer. In the second case, i.e. when $a^{2^m}=uv^{2^{n-2}}z^\eta$, we require $n\geq 4$, $t+1\not\equiv 0\pmod{2^{n-3}}$, and $n\geq m+2$.

Here $G'=\langle u\rangle\times\l v\r\cong \mathbb{Z}_2\times\mathbb{Z}_{2^n}$ and $G=\l ax\r\l a\r$. In the case where $|a|=2^{m+1}$, we have $\langle u,z\rangle\leq \Z(G)$; hence $\Z(G)$ is non-cyclic. In the case where $|a|=2^{m+2}$, we have $\langle z\rangle\leq \Z(G)$ and $u^a=uz$; hence $\Z(G)$ is cyclic, and in this case $n\geq 4$.

Since $x^2\in\langle z\rangle$, we may write
\[ x^2=z^{\delta}. \]
Consequently, \(G\) depends on the parameters \(t,\eta,\delta\), and its structure is determined by the form of \(a^{2^m}\). As \(v\) has order \(2^n\), and 
\[v^a=uv^{3+4t}=uv^{-1+4(t+1)}\]
depends on \(t+1\) only modulo \(2^{n-2}\), it is convenient to index the
group by \(t+1\). Accordingly, write
\[H_{\epsilon}(\eta,t+1,\delta)
  :=G(2^{n+m+2};2,2^n).\]
where
\[\epsilon=\begin{cases}
    1, & \text{if }a^{2^m}=uz^\eta,\\[1mm]
    2, & \text{if }a^{2^m}=uv^{2^{n-2}}z^\eta.
  \end{cases}\]

\subsection{Isomorphism classes}\label{sec:isomorphism-classes}

We first normalize the parameter \(t+1\), and then determine the
isomorphism classes of the resulting groups.

For \(\epsilon=1\), the normalization is as follows. If
$t+1\equiv0\pmod{2^{n-2}},$
then \(v^a=uv^{-1}\); in this case we choose the representative
\(t+1=2^{n-2}\). Otherwise, we set $\lambda=\nu_2(t+1).$
Thus the normalized \(2\)-adic exponent of \(t+1\), denoted by
\(\lambda\), is
\[\lambda=
  \begin{cases}
    n-2, & \text{if }t+1\equiv0\pmod{2^{n-2}},\\[1mm]
    \nu_2(t+1), & \text{if }t+1\not\equiv0\pmod{2^{n-2}}.
  \end{cases}\]
The bound \(0\le\lambda\le n-2\) is a consequence of the chosen
representative and does not restrict the \(2\)-adic valuation of the original
\(t+1\).

For \(\epsilon=2\), the defining condition
\(t+1\not\equiv0\pmod{2^{n-3}}\) already excludes the exceptional case
\(t+1\equiv0\pmod{2^{n-2}}\); consequently,
\[
  \lambda=\nu_2(t+1)\le n-4.
\]
The corresponding parameter normalization is established in
Lemma~\ref{lem:m+n+2-t+1}.

\vskip0.1in
To determine the admissible parameter ranges for
\(H_{\epsilon}(\eta,t+1,\delta)\), we first establish the following relation
among \(m,n\), and the normalized exponent \(\lambda\).

\begin{lemma}\label{bound-n}
Let \(G=H_\epsilon(\eta,t+1,\delta)\), and let \(\lambda\) be the
representative exponent defined above. Then one of the following statements
holds.
\begin{itemize}
    \item[(1)] If $\epsilon=1$ and $\lambda\le n-3$, then $\lambda+3\le n\le m+\lambda+1$.
    \item[(2)] If $\epsilon=2$, then $\lambda=n-m-2$.
\end{itemize}
\end{lemma}

\proof
Let $r=3+4t$ and write \(\nu_2(t+1)=\lambda\). From the defining relation $[v,a]=uv^{2+4t}$, we have $v^a=uv^r$.

If \(\epsilon=1\) and \(\lambda\le n-3\), then, as
\(\langle u,z\rangle\le\Z(G)\), we have \(a^{2^m}\in\Z(G)\), and hence
\[ 1=[a^{2^m},x]=a^{-2^m}(av)^{2^m}=a^{-2^m}(a^{2^m}v^{(r^{2^m}-1)/(r-1)})=v^{(r^{2^m}-1)/(r-1)}. \]
Since
\[ \nu_2\left( \frac{r^{2^m}-1}{r-1} \right)=m+\lambda+1, \]
it follows that $n\le m+\lambda+1$.

If \(\epsilon=2\), then since
\((a^{2^m})^x=(uv^{2^{n-2}}z^{\eta})^x
=uv^{2^{n-2}}z^{\eta+1}=a^{2^m}z\), we have
\[ z=[a^{2^m},x]=a^{-2^m}(av)^{2^m}=a^{-2^m}(a^{2^m}v^{(r^{2^m}-1)/(r-1)})=v^{(r^{2^m}-1)/(r-1)}, \]
which forces $n-1=m+\lambda+1$. This completes the proof.
\qed

For \(\epsilon=1\) the center is non-cyclic, while for \(\epsilon=2\) it is
cyclic. Hence the two cases contain no common isomorphism type, and we treat
them separately below.

\subsubsection{The case \(\epsilon=1\)}

In the case $\epsilon=1$, we have $a^{2^m}=uz^{\eta}$ with
$\eta\in\{0,1\}$. For fixed $m,n,\eta,\delta$, the isomorphism type of
$H_1(\eta,t+1,\delta)$ depends only on the normalized $2$-adic exponent
$\lambda$ defined above. The following result proves this and also describes
the resulting isomorphisms between groups with different $\eta$.

\begin{lemma}\label{lem:exponent-lambda}\label{lem:m+n+2-t+1}
Let $\eta,\delta\in\{0,1\}$, and let $\lambda$ denote the representative exponent defined above. Then\[H_1(\eta,t+1,\delta)\cong H_1(\eta,2^{\lambda},\delta),\]
where $\max\{0,n-m-1\}\le \lambda\le n-2$.
In particular, when $n\ge 3$, the following statements hold.
\begin{itemize}
\item[(i)] When $\lambda\le n-4$, we have $H_1(0,2^{\lambda},\delta)\cong H_1(1,2^{\lambda},\delta)$.
\item[(ii)] When $\lambda\in\{n-3,n-2\}$, we have
\[ H_1(0,2^{n-3},\delta)\cong H_1(1,2^{n-2},\delta),~H_1(1,2^{n-3},\delta)\cong H_1(0,2^{n-2},\delta). \]
\end{itemize}
\end{lemma}

\proof
Let $G=H_1(\eta,t+1,\delta)$ and $r=4t+3=-1+4(t+1)$. By the definition of $\lambda$,
we replace $t+1$ by $2^{n-2}$ in the exceptional case
$t+1\equiv0\pmod{2^{n-2}}$; then $\lambda=\nu_2(t+1)$ and $\max\{0,n-m-1\}\le\lambda\le n-2$. Set $r_0=2^{\lambda+2}-1$.

Assume $n=2$. We have $r\equiv -1\pmod{2^n}$, and so $v^a=uv^{r}=uv^{-1}$. Then
\[ H_1(\eta,t+1,\delta)\cong H_1(\eta,2^0,\delta)=H_1(\eta,1,\delta). \]
This proves the result for $n=2$. Now assume $n\ge3$. By the structure of
the unit group $(\ZZ/2^n\ZZ)^\times$, choose an odd integer $q$ such that
$r^q\equiv r_0\pmod{2^n}$. Then $g=a^q$ is a generator, so
$G=\l a,x\r=\l g,x\r$, and
\[ v_1:=[g,x]=[a^q,x]=a^{-q}(av)^q=u^{\frac{q-1}{2}}v^{\frac{r^q-1}{r-1}}. \]
Here $(r^q-1)/(r-1)$ is odd; hence $v_1^{2^{n-1}}=z$ and $v_1^x=v_1^{-1}$. Moreover,
\[ v_1^g=v_1^{a^q}=u^{\frac{q+1}{2}}v^{\frac{r^q(r^q-1)}{r-1}}=uv_1^{r^q}. \]
Since $r^q\equiv r_0\pmod{2^n}$, we get $v_1^g=uv_1^{r_0}$, and hence
$u_1:=v_1^gv_1^{-r_0}=u.$  As $(r^q-1)/(r-1)\equiv 1\pmod{4}$, we have $v_1^{2^{n-2}}=v^{2^{n-2}}$, and therefore
\[ g^{2^m}=(a^q)^{2^m}=(a^{2^m})^q=u_1z^{\eta}. \]
Thus
\[\begin{aligned}
G=\l g,x~|~&[g,x]=v_1,\ v_1^{2^n}=1,\
v_1^{2^{n-1}}=z,\ x^2=z^{\delta},\ \delta\in\{0,1\},\\
&[v_1,g]=u_1\,v_1^{r_0-1},\ u_1^2=[v_1,u_1]=1,\
u_1^x=u_1,\\
&v_1^x=v_1^{-1},\ g^{2^m}=u_1z^{\eta},\ \eta\in\{0,1\}\r,
\end{aligned}\]
that is, $H_1(\eta,t+1,\delta)\cong H_1(\eta,2^{\lambda},\delta)$.

To obtain the isomorphisms involving \(\eta\), note that
\[v_1^g=uv_1^{r_0}=uzv_1^{r_0+2^{n-1}}.\]
Replacing \(u\) by \(u_2=uz\), the defining relations become
\[ g^{2^m}=u_2z^{\eta+1}\quad\text{and}\quad [v_1,g]=u_2v_1^{r_0+2^{n-1}-1}.\]
Hence
\[H_1(\eta,t+1,\delta)\cong H_1(\eta+1,t'+1,\delta),\quad\text{where}~t'+1=2^\lambda+2^{n-3}.\]
By the normalization established above,
\begin{itemize}
\item if \(\lambda\le n-4\), then \(\nu_2(t'+1)=\lambda\);
\item if \(\lambda=n-3\), then \(t'+1=2^{n-2}\);
\item if \(\lambda=n-2\), then \(t'+1=3\cdot2^{n-3}\), whose
  normalized exponent is \(n-3\).
\end{itemize}
Therefore,
\[H_1(0,2^{\lambda},\delta)\cong H_1(1,2^{\lambda},\delta) \quad\text{if}~ \lambda\le n-4,\]
and, for \(\lambda\in\{n-3,n-2\}\),
\[
  H_1(0,2^{n-3},\delta)\cong H_1(1,2^{n-2},\delta)\qquad \text{and}\qquad
  H_1(1,2^{n-3},\delta)\cong H_1(0,2^{n-2},\delta).
\]
This completes the proof.\qed

For \(n\ge3\), set
\[\mathcal{L}_{n,m}=\{\lambda\in\ZZ:\max\{0,n-m-1\}\le\lambda\le n-2\}.\]
The preceding lemma shows that every class with \(\eta=1\) is represented
by one with \(\eta=0\):
\[ H_1(1,2^\lambda,\delta)\cong H_1(0,2^{\lambda'},\delta),\]
where $\lambda'=\begin{cases}
    \lambda, & \lambda\le n-4,\\
    n-2, & \lambda=n-3,\\
    n-3, & \lambda=n-2.
  \end{cases}$
Consequently, there are at most \(2|\mathcal{L}_{n,m}|\) classes, represented by
\[ H_1(0,2^\lambda,\delta),
  \qquad\text{where}~\lambda\in\mathcal{L}_{n,m},~\delta\in\{0,1\}.\]
For \(n=2\), we have \(2^{n-2}=1\). Hence the condition
\(t+1\equiv0\pmod{2^{n-2}}\) always holds, so the normalized exponent is
\[ \lambda=n-2=0,\]
and the normalized representative is \(t+1=2^\lambda=1\). We next compare
the two \(\eta\)-values, beginning with \(m\ge3\).

\begin{lemma}\label{lem:n2-m3-eta}
  Let \(n=2\) and \(m\ge3\). Then
  \[ H_1(0,1,\delta)\cong H_1(1,1,\delta). \]
\end{lemma}

\proof
Let \(G=H_1(\eta,1,\delta)=\l a,x\r\). Since \(n=2\), \(v\) has order
\(4\), and \(v^a=uv^{-1}=uzv\). Put \(g=ax\). Then
\[G=\l g,x\r\quad\text{and}\quad v^g=(v^a)^x=uzv^{-1}.\]
Set \(u'=v^gv=uz\). Then \(v^g=u'v^{-1}\), and because \(m\ge3\),
\[
  g^{2^m}=a^{2^m}v^{2^{m-1}}=u'z^{\eta+1}.
\]
Replacing \(u\) by \(u'\) and \(\eta\) by \(\eta+1\) therefore preserves
all defining relations. Hence
\[
  H_1(0,1,\delta)\cong H_1(1,1,\delta).
\]
This completes the proof.\qed

The proof of Lemma~\ref{lem:n2-m3-eta} uses \(v^{2^{m-1}}=1\), so it does
not cover \(m=2\). The case \(m=n=2\) is treated in
Lemma~\ref{lem:at-least-condition}(2); in particular, its involution counts give
\[ H_1(0,1,\delta)\ncong H_1(1,1,\delta),\qquad\text{where }\delta=0,1.\]

We now fix \(\eta\) and \(\delta\), and show that distinct admissible values
of \(\lambda\) give non-isomorphic groups.

\begin{lemma}
    Let $n\ge 3$ and $\eta,\delta\in\{0,1\}$, and let $\lambda_1,\lambda_2\in\mathcal{L}_{n,m}$ with $\lambda_1\ne\lambda_2$. Then
\[H_1(\eta,2^{\lambda_1},\delta)\ncong H_1(\eta,2^{\lambda_2},\delta).\]
\end{lemma}

\proof
Let $G=H_1(\eta,2^{\lambda},\delta)$ and $r=2^{\lambda+2}-1$.
We first determine \(|\Z(G)|\).

Since $G'=\l u\r\times\l v\r\cong\ZZ_2\times\ZZ_{2^n}$ and
  $G/G'=\l aG'\r\times\langle xG'\rangle
  \cong\ZZ_{2^m}\times\ZZ_2,$
every element of \(G\) can be written as
$a^ix^ju^kv^\ell,$ where
  $1\le i\le2^m,~j,k\in\{0,1\}, 1\le\ell\le2^n.$
Let \(g\in \Z(G)\) have this form.
Suppose that \(j=1\). Then \(g=a^ixu^kv^\ell\), and the equality
\(g^a=g\) gives
\[ a^ixu^kv^\ell=a^i(xv^{-1})u^k(u^\ell v^{\ell r}).\]
Hence \(v^{(r-1)\ell-1}=u\), which is impossible because the exponent is odd
and \(\l u\r\cap\l v\r=1\). Therefore \(j=0\), so \(g=a^iu^kv^\ell\).
\[ a^iu^kv^{\ell}=g=g^a=a^iu^k(v^{\ell})^{a}=a^iu^k(u^{\ell}v^{\ell r}), \]
which gives $v^{(r-1)\ell}=u^{\ell}$, and so $\ell$ is even and
\[ (r-1)\ell\equiv 0\pmod{2^n}, \]
which gives $\ell\in\{2^{n-1},2^n\}$, and so $v^{\ell}\in\Z(G)$. Moreover,
\[ a^iu^kv^{\ell}=g=g^x=(a^i)^xu^k(v^{\ell})^x=(av)^iu^kv^{\ell}=a^{i}u^{(i-1)i/2}v^{(r^i-1)/(r-1)}u^kv^{\ell}, \]
which gives $u^{(i-1)i/2}=v^{(r^i-1)/(r-1)}$. As $\l u\r\cap\l v\r=1$, we have $u^{(i-1)i/2}=1$, and so $(i-1)i\equiv 0\pmod{4}$; furthermore, $v^{(r^i-1)/(r-1)}=1$ implies that $i$ is even, and hence $i\equiv 0\pmod{4}$. Since
\[ \nu_2\left( \frac{r^i-1}{r-1} \right)=\lambda+1+\nu_2(i)\ge n, \]
it follows that $i\equiv 0\pmod{2^{\max\{2,n-\lambda-1\}}}$. Thus \(i\), \(k\), and \(\ell\) have respectively \(2^{m-\max\{2,n-\lambda-1\}}\), \(2\), and \(2\) choices. Consequently,
\[|\Z(G)|=2^{\min\{m,m-n+\lambda+3\}}.\]

For \(\lambda\le n-3\), the center-order formula gives
\[|\Z(G)|=2^{m-n+\lambda+3},\]
which is strictly increasing in \(\lambda\). At \(\lambda=n-2\), it gives
$|\Z(G)|=2^m,$ the same value as at \(\lambda=n-3\). Hence only this pair requires a
separate argument. Set \(\lambda=n-2\) and define
\[S(\eta,\delta)=\{\,g^2\mid g\in H_1(\eta,2^{n-2},\delta)\,\}.\]
We use the set of squares to show that
\[H_1(0,2^{n-3},\delta)\ncong H_1(0,2^{n-2},\delta).\]
For \(\lambda=n-2\), we have $r\equiv -1\pmod{2^n}$.
Put $h=a^ix^ju^kv^{\ell}\in G$ where $1\le i\le 2^m$, $j,k\in\{0,1\}$ and $1\le \ell\le 2^n$. Then
\[ h^2=(a^ix^j)^2(u^kv^{\ell})^{a^ix^j}u^kv^{\ell}=\begin{cases}
    a^{2i}u^{i\ell}v^{(1+(-1)^i)\ell} & \text{ if $j=0$, }\\
    a^{2i}u^{i\ell+\frac{(i-1)i}{2}}z^{\delta}v^{\frac{1-(-1)^i}{2}+(1-(-1)^i)\ell} & \text{ if $j=1$, }
\end{cases} \]
which forces $h^2\in a^{2i}G'$. Since $a^{2i}G'=a^{2d}G'$ with $i\equiv d\pmod{2^{m-1}}$, it follows that $i=d+\varepsilon 2^{m-1}$ where $\varepsilon\in\{0,1\}$.

For each \(i\), let \(S_i(\eta,\delta)\) denote the set of squares in
\(S(\eta,\delta)\) lying in the coset \(a^{2i}G'\).

If $i$ is odd, then
\begin{align*}
    S_i(\eta,\delta)=&a^{2i}\big(\{1,u\}\cup\{z^{\eta},uz^{\eta}\}\cup\{u^{q}z^{\delta}v^{2\ell+1}~|~1\le\ell\le 2^{n-1},q\in\{0,1\}\}\\
    &\qquad\cup\{ u^{q}z^{\eta+\delta}v^{2\ell+1}~|~1\le\ell\le 2^{n-1},q\in\{0,1\} \} \big)\\
    =&\begin{cases}
        a^{2i}\big( \{1,u\}\cup\{u^qv^{2\ell+1}~|~1\le\ell\le2^{n-1},~q\in\{0,1\}\} \big) & \text{ if $\eta=0$, }\\
        a^{2i}\big( \{1,u,z,uz\}\cup\{u^qv^{2\ell+1}~|~1\le\ell\le2^{n-1},q\in\{0,1\}\} \big) & \text{ if $\eta=1$, }
    \end{cases}
\end{align*}
Thus $|S_i(0,\delta)|=2^n+2$ and $|S_i(1,\delta)|=2^n+4,$
and hence \(|S_i(0,\delta)|<|S_i(1,\delta)|\).

If $i$ is even, then
\begin{align*}
    S_i(\eta,\delta)
    &=a^{2i}\bigl(\{v^{2\ell}\mid1\le\ell\le2^{n-1}\}
      \cup\{uz^\eta v^{2\ell}\mid1\le\ell\le2^{n-1}\}
      \cup\{u^{i/2}z^\delta\}
      \cup\{u^{(i+2)/2}z^{\eta+\delta}\}\bigr)\\
    &=a^{2i}\bigl(\{v^{2\ell}\mid1\le\ell\le2^{n-1}\}
      \cup\{uz^\eta v^{2\ell}\mid1\le\ell\le2^{n-1}\}\bigr).
\end{align*}
Hence $|S_i(0,\delta)|=|S_i(1,\delta)|=2^n.$

Summing over representatives \(i\) of the distinct cosets \(a^{2i}G'\), the sets \(S_i(\eta,\delta)\) are disjoint; hence
\[ |S(0,\delta)|=\sum_{i}|S_i(0,\delta)|\ne |S(1,\delta)|=\sum_{i}|S_i(1,\delta)|. \]
Thus $H_1(0,2^{n-2},\delta)\ncong H_1(1,2^{n-2},\delta)$. By Lemma~\ref{lem:m+n+2-t+1}, \(H_1(0,2^{n-3},\delta)\cong H_1(1,2^{n-2},\delta)\); hence
\[ H_1(0,2^{n-3},\delta)\ncong H_1(0,2^{n-2},\delta). \]
This completes the proof.\qed

It remains to determine whether changing \(\delta\) changes the
isomorphism type when \(\lambda\) is fixed. The following lemma shows that,
when \(m\ge3\), the two values of \(\delta\) give non-isomorphic groups, and
that, when \(m=2\), only the possible isomorphism between
\(H_1(1,2^{n-2},0)\) and \(H_1(1,2^{n-2},1)\) remains.

\begin{lemma}\label{lem:at-least-condition}
    Let $n\ge3$, $m\ge2$, and $\eta\in\{0,1\}$, and let
    $\lambda\in\mathcal{L}_{n,m}$. Then the following statements hold.
    \begin{itemize}
        \item[(1)] If $m\ge 3$, then
        \[ H_1(\eta,2^{\lambda},0)\ncong H_1(\eta,2^{\lambda},1). \]

        \item[(2)] If $m=2$, then, among the four groups
        \[
          H_1(0,2^{n-2},0),\quad
          H_1(0,2^{n-2},1),\quad
          H_1(1,2^{n-2},0),\quad
          H_1(1,2^{n-2},1),
        \]
        the first three are pairwise non-isomorphic, and the fourth is
        isomorphic to neither of the first two.
    \end{itemize}
\end{lemma}

\proof
For each $\delta\in\{0,1\}$, write
$G_\delta=H_{1}(\eta,2^{\lambda},\delta)=\l a,x\r$, and set
$r=2^{\lambda+2}-1$. To compare \(G_0\) and \(G_1\), we count their
involutions.

Since
\(G_\delta/G_\delta'\cong\ZZ_{2^m}\times\ZZ_2\), the only cosets of
\(G_\delta'\) that can contain involutions are
\[
  G_\delta',~\quad
  a^{2^{m-1}}G_\delta',~\quad
  xG_\delta',~\quad
  a^{2^{m-1}}xG_\delta'.
\]
Each element in these cosets has the form $g=g_0u^kv^{\ell}$, where
$g_0\in\{1,a^{2^{m-1}},x,a^{2^{m-1}}x\}$. Put
\[I(\eta,\lambda,\delta)=\{ g\in G_\delta\mid g^2=1 \}.\] Since
\(G_\delta'=\langle u\rangle\times\langle v\rangle\) and
\(z=v^{2^{n-1}}\), the coset \(G_\delta'\) contains exactly the four
involutions \(1,u,uz,z\). The coset \(a^{2^{m-1}}G_\delta'\) contains
none: otherwise
\[ 1=g^2=(a^{2^{m-1}}u^kv^{\ell})^2=a^{2^m}v^{\ell(r^{2^{m-1}}+1)}=uz^{\eta}v^{\ell(r^{2^{m-1}}+1)}, \]
whose right-hand side is not in \(\langle v\rangle\). For the coset
\(xG_\delta'\), the equality \(g^2=1\) is equivalent to
\[ 1=g^2=(xu^kv^{\ell})^2=x^2=z^{\delta}, \]
so this coset contributes no involutions for \(\delta=1\). If
\(\delta=0\), the \(2\) choices of \(k\) and \(2^n\) choices of
\(\ell\) give \(2^{n+1}\) involutions.

Finally, suppose that \(g\in a^{2^{m-1}}xG_\delta'\) is an involution.
Then
\[ 1=g^2=(a^{2^{m-1}}xu^kv^{\ell})^2=u^{1+2^{m-2}}z^{\eta+\delta}v^{2^{m+\lambda}} \]
Since \(z\in\langle v\rangle\) and
\(\langle u\rangle\cap\langle v\rangle=1\), the displayed equality is
impossible when \(1+2^{m-2}\) is odd, that is, when \(m\ge3\). Hence this
coset contains no involution for \(m\ge3\). Now suppose that \(m=2\). Then the equality is equivalent to\[\eta+\delta+2^{\lambda-n+3}\equiv 0\pmod{2}.\]
The definition of \(\mathcal L_{n,m}\) gives
$n-3=\max\{0,n-m-1\}\le\lambda\le n-2,$
and hence \(\lambda\in\{n-3,n-2\}\). For these two values, the congruence
holds precisely when
\[\eta=\delta\quad\text{if }\lambda=n-2,\qquad\text{and}\qquad\eta\ne\delta\quad\text{if}~\lambda=n-3.\]
Under either condition, the choices of \(k\in\{0,1\}\) and
\(\ell\in\{1,\dots,2^n\}\) give \(2^{n+1}\) involutions in the coset.

Summarizing the above argument, we obtain the following cases.
\begin{itemize}
    \item[(i)] If $m\ge 3$, then
    \[ |I(\eta,\lambda,\delta)|=\begin{cases}
        4+2^{n+1} & \text{ if $\delta=0$, }\\
        4 & \text{ if $\delta=1$. }
    \end{cases} \]
    Hence $H_{1}(\eta,2^{\lambda},0)\ncong H_{1}(\eta,2^{\lambda},1)$.
    This proves part (1).

    \item[(ii)] If $m=2$ and $\lambda=n-2$, then
    \[ |I(\eta,\lambda,\delta)|=\begin{cases}
        4+2^{n+2} & \text{ if $(\eta,\delta)=(0,0)$, }\\
        4 & \text{ if $(\eta,\delta)=(0,1)$, }\\
        4+2^{n+1} & \text{ if $(\eta,\delta)=(1,0)$, }\\
        4+2^{n+1} & \text{ if $(\eta,\delta)=(1,1)$, }\end{cases} \]
        Hence the groups
        $H_1(0,2^{n-2},0)$, $H_1(0,2^{n-2},1)$, and
        $H_1(1,2^{n-2},0)$ are pairwise non-isomorphic. Moreover,
        $H_1(1,2^{n-2},1)$ has the same number of involutions as
        $H_1(1,2^{n-2},0)$ and a different number from the other two
        groups. This proves part (2) for $\lambda=n-2$.

    \item[(iii)] If $m=2$ and $\lambda=n-3$, then
    \[ |I(\eta,\lambda,\delta)|=\begin{cases}
        4+2^{n+1} & \text{ if $(\eta,\delta)=(0,0)$, }\\
        4+2^{n+1} & \text{ if $(\eta,\delta)=(0,1)$, }\\
        4+2^{n+2} & \text{ if $(\eta,\delta)=(1,0)$, }\\
        4 & \text{ if $(\eta,\delta)=(1,1)$, }\end{cases} \]
\end{itemize}

For \(m=2\), the definition of \(\mathcal L_{n,m}\) gives
\(\lambda\in\{n-3,n-2\}\). Each of the involution counts in (ii) and (iii)
has three distinct values. Hence, for each of these two values of
\(\lambda\), the four corresponding groups contain at least three pairwise
non-isomorphic classes. Moreover,
Lemma~\ref{lem:exponent-lambda}(ii) gives
\[ H_1(0,2^{n-3},\delta)\cong H_1(1,2^{n-2},\delta),~H_1(1,2^{n-3},\delta)\cong H_1(0,2^{n-2},\delta). \]
Thus, after exchanging the two values of \(\eta\), the case
\(\lambda=n-3\) can be reduced to \(\lambda=n-2\). Consequently, at least
three classes can be represented by the groups listed in part (2).

This completes the proof.\qed

The following lemma shows that the only two remaining groups
\(H_1(1,2^{n-2},0)\) and \(H_1(1,2^{n-2},1)\) are isomorphic, so that
\(m=2\) yields exactly three isomorphism classes.

\begin{lemma}\label{upper-bound1-eps1}
    Let $n\ge 2$ and $m=2$. Then
    \[ H_1(1,2^{n-2},0)\cong H_1(1,2^{n-2},1). \]
\end{lemma}

\proof
Let $m=2$ and $G=H_{1}(\eta,2^{\lambda},\delta)=\l a,x\r$, where $\lambda\in\mathcal{L}_{n,m}$ and $r=2^{\lambda+2}-1$. Put $h=a^{2^{m-1}}x$. Then we have
\[ G=\l a,x\r=\l a,h\r,\]
where $[a,h]=[a,x]=v$ and $v^h=v^{-1}$.
Moreover, we have
\[ h^2=(a^{2^{m-1}}x)^2=a^{2^{m-1}}x^2(av)^{2^{m-1}}=z^{\eta+\delta}v^{r+1}=\begin{cases}
    z^{\eta+\delta} & \text{ if $n=2$, } \\
    z^{\eta+\delta}v^{2^{\lambda+2}} & \text{ if $n\ge3$. }
\end{cases}. \]
Then the following statements hold.
\begin{itemize}
    \item[(i)] If $n=2$, then $H_1(1,2^{n-2},0)\cong H_1(1,2^{n-2},1)$.

    \item[(ii)] If $n\ge 3$, then $H_1(1,2^{n-2},0)\cong H_1(1,2^{n-2},1)$.
\end{itemize}
This completes the proof.\qed

Combining Lemmas~\ref{lem:exponent-lambda}--\ref{upper-bound1-eps1}, we obtain the following classification theorem.

\begin{theorem}\label{complete-classical-m+n+2-1}
    Let $H_{1}(\eta,t+1,\delta)=G(2^{m+n+2};2,2^n)$ be as in Lemma~\ref{G' has a subgroup of index 2}(4), and let $\lambda$ be the representative exponent. Then the following statements hold.
    \begin{itemize}
        \item[(1)] If $m\ge 3$ and $n\ge 2$, then $H_1(\eta,t+1,\delta)$ is isomorphic to one of the $2\cdot\min\{m,n-1\}$ pairwise non-isomorphic groups
        \[
          H_1(0,2^{\lambda},0),\quad H_1(0,2^{\lambda},1),
          \qquad\text{where }\lambda\in\mathcal{L}_{n,m}.
        \]

        \item[(2)] If $n\ge 2$ and $m=2$, then $H_1(\eta,t+1,\delta)$ is isomorphic to one of the three pairwise non-isomorphic groups
        \[ H_1(0,2^{n-2},0),\quad H_1(0,2^{n-2},1),\quad H_1(1,2^{n-2},0) \]
    \end{itemize}
\end{theorem}

\subsubsection{The case \(\epsilon=2\)}

In the case \(\epsilon=2\), we have $a^{2^m}=uv^{2^{n-2}}z^\eta,$ where \(n\ge m+2\ge 4\), and
\(t+1\not\equiv0\pmod{2^{n-3}}\). Here \(u^a=uz\), so the center \(\Z(G)=\l z\r\) is cyclic. 

By Lemma~\ref{bound-n}, the normalized exponent in this case is necessarily
\[
  \lambda=\nu_2(t+1)=n-m-2.
\]
The following lemma shows that, when \(m\ge3\), both \(t+1\) and \(\eta\)
can be normalized.

\begin{lemma}\label{normalization-eps2}
    Let \(m\ge3\), \(n\ge m+2\), and \(\eta,\delta\in\{0,1\}\). Then
    \[ H_2(\eta,t+1,\delta)\cong H_2(0,2^{n-m-2},\delta) \]
\end{lemma}

\proof
Let \(H_2(\eta,t+1,\delta)=\langle a,x\rangle\), and write
\(t+1=2^\lambda\omega\) with \(\omega\) odd. Then
\[ r=4(t+1)-1=2^{\lambda+2}\omega-1.\]
Set \(r_0=2^{\lambda+2}-1\). We now show that replacing \(r\) by
\(r_0\) yields an isomorphic group. Equivalently, this normalizes
\(t+1\) to \(2^\lambda\).

By the same argument as in Lemma~\ref{lem:exponent-lambda}, there is an
odd integer \(q\) such that \(r^q\equiv r_0\pmod{2^n}\). Put \(h=a^q\),
so \(H_2(\eta,t+1,\delta)=\langle h,x\rangle\), and set
\(v':=[h,x]\) and
\(A=(q-1)/2\). A direct computation gives
\[v'=u^Az^Av^{\frac{r^q-1}{r-1}}
\qquad\text{and}\qquad
(v')^h=u(v')^{r_0}.\]
Moreover, $h^{2^m}=(a^{2^m})^q
=u(v')^{2^{n-2}}z^{\eta+A}.$
Thus
\[
\begin{gathered}
\begin{aligned}
H_2(\eta,t+1,\delta)=\l h,x\mid{}&
    [h,x]=v',\
    (v')^{2^n}=1,\
    (v')^{2^{n-1}}=z,\
x^2=z^{\delta},\
\delta\in\{0,1\},\\
    &[v',h]=u\,(v')^{r_0-1},\
    u^2=[v',u]=1,\
    u^x=u,\\
    &(v')^x=(v')^{-1},\
    h^{2^m}=u\,(v')^{2^{n-2}}
    z^{\eta+A},\
\eta\in\{0,1\}\r,
\end{aligned}
\\
\cong H_2(\eta',2^{\lambda},\delta),
\end{gathered}\]
where $\eta'\equiv\eta+A\pmod{2}$.

Furthermore, as in Lemma~\ref{lem:exponent-lambda}, we rewrite
\((v')^h\) as
\[(v')^h=uz\,(v')^{r_0+2^{n-1}},\]
and put \(u':=uz\). Then
\[(v')^h=u'(v')^{r_0+2^{n-1}}
\qquad\text{and}\qquad
h^{2^m}=u'(v')^{2^{n-2}}z^{\eta+A+1}.\]
Since \(r_0=4\cdot2^\lambda-1\), the parameter \(r_0+2^{n-1}\)
corresponds to
\[t+1=\frac{r_0+2^{n-1}+1}{4}=2^\lambda+2^{n-3}.\]
Thus the defining relations of \(H_2(\eta,t+1,\delta)\) in terms of its
generators \(h,x\) are those of
\(H_2(\eta'+1,2^\lambda+2^{n-3},\delta)\). Hence
\[ H_2(\eta,t+1,\delta) \cong H_2\bigl(\eta'+1,2^\lambda+2^{n-3},\delta\bigr).\]
Since this group is also isomorphic to
\(H_2(\eta',2^\lambda,\delta)\), we obtain
\[H_2(\eta',2^\lambda,\delta) \cong H_2(\eta'+1,2^\lambda+2^{n-3},\delta).\]
Taking \(\eta'=0\) in the preceding isomorphism gives
\[
  H_2(0,2^\lambda,\delta)
  \cong
  H_2(1,2^\lambda+2^{n-3},\delta).
\]

We now compare the groups whose second parameters are
\(2^\lambda+2^{n-3}\) and \(2^\lambda\).
Put
\[
  d=2^{n-m}\qquad\text{and}\qquad q=1+2^{m-1}.
\]
Since \(m\ge3\), we have \(q\equiv1\pmod4\). For the two groups above,
the corresponding values of \(r=4(t+1)-1\) are
\[
  r=4(2^\lambda+2^{n-3})-1=dq-1,
  \qquad
  r_0=4\cdot2^\lambda-1=d-1.
\]
Expanding by the binomial theorem gives
\[
  r^q=(dq-1)^q
  \equiv -1+dq^2
  \equiv -1+d
  =r_0\pmod{2^n}.
\]
Moreover, $ A=\frac{q-1}{2}=2^{m-2}$ is even, so the normalization in the first part of the proof does not change \(\eta\). Consequently,
\[ H_2(\eta,2^{\lambda}+2^{n-3},\delta)
  \cong
  H_2(\eta,2^{\lambda},\delta).
\]
In particular, taking \(\eta=1\) gives
\[
  H_2(1,2^\lambda+2^{n-3},\delta)
  \cong H_2(1,2^\lambda,\delta).
\]
Combining this with $ H_2(0,2^\lambda,\delta)
  \cong H_2(1,2^\lambda+2^{n-3},\delta),$
we obtain
\[H_2(0,2^\lambda,\delta)\cong H_2(1,2^\lambda,\delta).\]
Now consider an arbitrary group \(H_2(\eta,t+1,\delta)\). The first
isomorphism in the proof gives
\[
  H_2(\eta,t+1,\delta)\cong H_2(\eta',2^\lambda,\delta).
\]
If \(\eta'=0\), the latter group is already \(H_2(0,2^\lambda,\delta)\).
If \(\eta'=1\), the isomorphism just obtained identifies it with
\(H_2(0,2^\lambda,\delta)\). In either case,
\[
  H_2(\eta,t+1,\delta)
  \cong H_2(0,2^\lambda,\delta)
  =H_2(0,2^{n-m-2},\delta).
\]
This completes the proof.\qed

The preceding lemma shows that, when \(m\ge3\), every group
\(H_2(\eta,t+1,\delta)\) can be normalized to
\(H_2(0,2^\lambda,\delta)\), where \(\lambda=n-m-2\). It therefore
remains only to determine whether the two choices \(\delta=0,1\) yield
non-isomorphic groups. The next lemma settles this point and also treats
the exceptional case \(m=2\).

\begin{lemma}\label{condition-delta}
    Let \(m\ge2\), \(n\ge m+2\), and \(\eta\in\{0,1\}\). Then the following
    statements hold.
    \begin{itemize}
        \item[(1)] If $m\ge 3$, then
        \[
          H_{2}(\eta,2^{n-m-2},0)
          \ncong
          H_{2}(\eta,2^{n-m-2},1).
        \]

        \item[(2)] If \(m=2\), then the groups
        \[
          H_{2}(0,2^{n-4},0),\quad
          H_{2}(1,2^{n-4},0),\quad
          H_{2}(1,2^{n-4},1).
        \]
        are pairwise non-isomorphic.
    \end{itemize}
\end{lemma}

\proof
Let \(G=H_{2}(\eta,2^{n-m-2},\delta)=\langle a,x\rangle\) with
\(r=2^{n-m}-1\). Since
\[ G/G'=\l aG'\r\times\l xG'\r\cong\ZZ_{2^{m}}\times \ZZ_{2}, \]
each involution in $G$ lies in one of the four cosets
\[ G',~a^{2^{m-1}}G',~xG',~a^{2^{m-1}}xG'. \]

Every element in these four cosets has the form
\(g=a^ix^ju^kv^{\ell}\), where \(i\in\{0,2^{m-1}\}\) and
\(j\in\{0,1\}\). Put
\[ I(\eta,\delta)=\{ g\in G~|~g^2=1 \}. \]
The coset \(G'\) contributes the four involutions \(1,u,uz,z\).
For \(g=a^{2^{m-1}}u^kv^\ell\), we have
\[
  g^2=a^{2^m}v^{\ell(r^{2^{m-1}}+1)}
  =uv^{2^{n-2}}z^\eta v^{\ell(r^{2^{m-1}}+1)},
\]
which is impossible because \(\langle u\rangle\cap\langle v\rangle=1\).
For \(g=xu^kv^\ell\), we have \(g^2=x^2=z^\delta\). Thus the coset
\(xG'\) contributes \(2^{n+1}\) involutions if and only if
\(\delta=0\), and none otherwise.

Finally, for \(g=a^{2^{m-1}}xu^kv^\ell\), a direct computation gives
\[
  g^2=u^{1+2^{m-2}}
  z^{\eta+\delta+\frac{(2^{m-2}-2)(2^{m-2}-1)2^{m-2}}{6}+1}.
\]
When \(m\ge3\), the exponent \(1+2^{m-2}\) is odd, so this coset
contains no involution. When \(m=2\), the displayed formula reduces to
\[g^2=z^{1+\eta+\delta}.\]
Hence the coset contributes \(2^{n+1}\) involutions precisely when
\(\eta\ne\delta\), and none otherwise.

Combining these contributions, we obtain the following cases.
If \(m\ge3\), then
\[
  |I(\eta,\delta)|=
  \begin{cases}
    4+2^{n+1}, & \delta=0,\\
    4,          & \delta=1.
  \end{cases}
\]
Hence \(H_{2}(\eta,2^{n-m-2},0)
\ncong H_{2}(\eta,2^{n-m-2},1)\). This proves part (1).

If \(m=2\), then
\[
  |I(\eta,\delta)|=
  \begin{cases}
    4+2^{n+1}, & (\eta,\delta)=(0,0),(0,1),\\
    4+2^{n+2}, & (\eta,\delta)=(1,0),\\
    4,          & (\eta,\delta)=(1,1).
  \end{cases}
\]
Thus the three groups
\[
  H_2(0,2^{n-4},0),\quad
  H_2(1,2^{n-4},0),\quad
  H_2(1,2^{n-4},1)
\]
are pairwise non-isomorphic. This proves part (2).
This completes the proof.
\qed

The preceding lemma does not distinguish between
\(H_2(0,2^{n-4},0)\) and \(H_2(0,2^{n-4},1)\), since they have the same
number of involutions. The following lemma shows that these two groups
are in fact isomorphic.

\begin{lemma}\label{upper-bound1-eps2}
    Let \(n\ge4\) and \(m=2\). Then
    \[ H_2(0,2^{n-4},0)\cong H_2(0,2^{n-4},1). \]
\end{lemma}

\proof
For \(\delta\in\{0,1\}\), write
\(G_\delta=H_2(0,2^{n-4},\delta)=\langle a,x\rangle\), and put
\(h=a^2x\). Then \(G_\delta=\langle a,h\rangle\). Since \(v^{a^2}=v\),
the relations for the generating pair \((a,h)\) are the same as those for
\((a,x)\), except that the relation \(x^2=z^\delta\) is replaced by
\[
  h^2=(a^2x)^2
  =a^2x^2(av)^2
  =z^{\delta}v^{2^{n-2}+2^{n-2}}
  =z^{\delta+1}.
\]
Thus, after replacing \(x\) by \(h\), the parameter \(\delta\) is replaced
by \(1+\delta\). Hence
\[ H_2(0,2^{n-4},0)\cong H_2(0,2^{n-4},1). \]
This completes the proof.\qed

Combining Lemmas~\ref{normalization-eps2}--\ref{upper-bound1-eps2},
we obtain the following classification of the groups
\(H_2(\eta,t+1,\delta)\).

\begin{theorem}\label{complete-classical-m+n+2-2}
Let \(H_{2}(\eta,t+1,\delta)=G(2^{m+n+2};2,2^n)\) be as in
Lemma~\ref{G' has a subgroup of index 2}(4). Then the following
statements hold.
\begin{itemize}
  \item[(1)] If \(m\ge3\), then \(H_2(\eta,t+1,\delta)\) is isomorphic
  to exactly one of the following pairwise non-isomorphic groups:
  \[
    H_2(0,2^{n-m-2},0),\qquad
    H_2(0,2^{n-m-2},1).
  \]

  \item[(2)] If \(m=2\), then \(H_2(\eta,t+1,\delta)\) is isomorphic
  to exactly one of the following pairwise non-isomorphic groups:
  \[
    H_2(0,2^{n-4},0),\quad
    H_2(1,2^{n-4},0),\quad
    H_2(1,2^{n-4},1).
  \]
\end{itemize}
\end{theorem}

\vskip0.1in

\subsection{Power formulas and exact generating pairs}

In this subsection, we determine the exact generating pairs of
\(H_{\epsilon}(\eta,t+1,\delta)\). To this end, recall the normalized
exponent \(\lambda\) of \(t+1\) defined in
Subsection~\ref{sec:isomorphism-classes}:
\[
  \lambda=
  \begin{cases}
    n-2,
    & \epsilon=1\quad\text{and}\quad
      t+1\equiv0\pmod{2^{n-2}},\\[1mm]
    \nu_2(t+1),
    & \text{otherwise}.
  \end{cases}
\]
Thus \(0\le\lambda\le n-2\) when \(\epsilon=1\), while in the case
\(\epsilon=2\) Lemma~\ref{bound-n} gives
\[
  \lambda=n-m-2\le n-4.
\]

We first give the generators and their power formulas in
\(H_{\epsilon}(\eta,t+1,\delta)\).

\begin{lemma}\label{G(2^{n+m+2};2,2^n)-power}
Let \(G=H_{\epsilon}(\eta,t+1,\delta)\), and let \(\lambda\) be the
normalized exponent of \(t+1\). Then every
generator of \(G\) can be written as \(g=a^i(ax)^j\), with at
least one of \(i\) and \(j\) odd, and the powers of \(g\) are given as
follows.
\begin{itemize}
\item[(i)] If $\epsilon=1$ and $\lambda=n-2$, then
\[g^{2^s}=\begin{cases}
a^{2^s(i+j)}  & \text{if } i \text{ is odd}\\
a^{2^s(i+j)}v^{2^{s-1}j} & \text{if } i \text{ is even}
\end{cases}.\]
	
\item[(ii)] If $\epsilon=1$ and $\lambda\le n-3$, then
\[g^{2^s}=\begin{cases}
a^{2^s(i+j)} v^{2^{s+\lambda+\nu_2(j)}\mu_1} & \text{if } i \text{ is odd and } j \text{ is even}\\
a^{2^s(i+j)} v^{2^{s+\lambda+\nu_2(i+j)}\mu_2} & \text{if } i \text{ is odd and } j \text{ is odd}\\
a^{2^s(i+j)} v^{2^{s-1} \mu_3} & \text{if } i \text{ is even and } j \text{ is odd}
\end{cases}.\]

\item[(iii)] If $\epsilon=2$, then $\lambda=n-m-2$ and
\[g^{2^s}=\begin{cases}
a^{2^s(i+j)}v^{2^{s+\lambda+\nu_2(j)}\mu_{1}} & \text{if } i \text{ is odd and } j \text{ is even}\\
a^{2^s(i+j)}v^{2^{s+\lambda+\nu_2(i+j)}\mu_{2}} & \text{if } i \text{ is odd and } j \text{ is odd}\\
a^{2^s(i+j)}v^{2^{s-1}\mu_{3}} & \text{if } i \text{ is even and } j \text{ is odd and } s\geq 3\\
a^{4(i+j)}v^{2\mu_{3}}z & \text{if } i \text{ is even and } j \text{ is odd and } s=2
\end{cases}.\]
\end{itemize}
where $s\geq 2$, and $\mu_{1},\mu_{2},\mu_{3}$ are odd integers.
\end{lemma}

\proof
Since \(G=\langle a\rangle\langle ax\rangle\), each generator \(g\in G\)
may be expressed as \(g=a^i(ax)^j\), where at least one of \(i,j\) is odd.

We first compute the powers of \(ax\). Put \(r=4(t+1)-1\). From
\([v,a]=uv^{2+4t}\) we obtain \(v^a=uv^r\). By induction one gets
\[v^{a^j}=\begin{cases}
u^jv^{r^j}&\text{if $|a|=2^{m+1}$}\\
u^jv^{r^j}z^{\lceil \frac{j-1}{2}\rceil}&\text{if $|a|=2^{m+2}$}
\end{cases},\eqno(6.1)
\]
where \(\lceil x\rceil\) denotes the least integer not less than \(x\).

On the other hand, from \([a,x]=v\) we have \(ax=xav\); hence we need
the powers of \(av\). A direct computation gives
\[(av)^2=a^2v^av=a^2uv^{r+1}\text{ and }(av)^3=a^2uv^{r+1}av=a^3u^a(v^a)^{r+1}v=a^3u^av^{r^2+r+1}.\]
Since \(u^a=u\) when \(\epsilon=1\), whereas \(u^a=uz\) when
\(\epsilon=2\), we treat the two cases separately.

\vskip0.1in
\noindent\textbf{Case 1: \(\epsilon=1\), i.e.\ \(a^{2^m}=uz^\eta\)}
\vskip0.1in
Here \(\langle u,z\rangle\le\Z(G)\), we have
\([a,u]=1\), so indeed \(u^a=u\). Hence $(av)^3=a^3uv^{\frac{r^3-1}{r-1}}.$
A straightforward induction on $j$ yields
$$(av)^j=a^j u^{\frac{(j-1)j}{2}} v^{\frac{r^j-1}{r-1}}.\eqno(6.2)$$
Since \(ax=xav\), we have
\[(ax)^2=x^2a^2v,\qquad (ax)^3=x^3a^3v^{r^2+1}, \qquad (ax)^4=x^4a^4v^{r^2+1}.\]
Together with (6.1), induction on \(j\) gives
$$(ax)^j=\begin{cases}
x^j a^j v^{\lceil j/2\rceil}   & \lambda=n-2\\
x^j a^j v^{\frac{r^{2\lceil j/2\rceil}-1}{r^2-1}}  & \lambda\le n-3
\end{cases}.\eqno(6.3)$$
In particular, for $s\ge2$, we have
$$(ax)^{2^s}=\begin{cases}
x^{2^s}a^{2^s}v^{2^{s-1}} & \lambda=n-2\\
x^{2^s}a^{2^s}v^{\frac{r^{2^s}-1}{r^2-1}} & \lambda\le n-3
\end{cases}.$$
If $\lambda\le n-3$, then $\nu_2(r+1)=\lambda+2$. Since \(r\) is odd,
the lifting-the-exponent formula gives $\nu_2(r^{2^s}-1)=\lambda+2+s$ and $\nu_2(r^2-1)=\lambda+3.$
Consequently,
\[\nu_2\!\left(\frac{r^{2^s}-1}{r^2-1}\right)=s-1.\]
In summary, we may write uniformly $$(ax)^{2^s}=x^{2^s}a^{2^s}v^{2^{s-1}\mu_0}, \eqno(6.4) $$
where $\mu_0$ is an odd integer. Since $|a|=2^{m+1}, |v|=2^n$, we obtain $|ax|=2^{\max\{m+1,n+1\}}.$

Now consider an arbitrary generator $g=a^i(ax)^j$, where $i$ or $j$ is odd.
\vskip0.1in
\textbf{Case 1.1: $\lambda=n-2$. }
\vskip0.1in
In this case, the assumption $\lambda=n-2$ gives $v^a=uv^{-1}$,
and from the definition of $G$ we have $[a,x^2]=[v,x^2]=1$.
Using (6.1)--(6.3), we obtain
\[g^2=\begin{cases}
a^{2(i+j)}u^{j/2},
  & \text{$i$ odd, $j$ even},\\[1mm]
x^2a^{2(i+j)}u^{(i+j)/2},
  & \text{$i$ odd, $j$ odd},\\[1mm]
x^2a^{2(i+j)}v^ju^{i/2},
  & \text{$i$ even, $j$ odd}.
\end{cases},\]
Iterating this expression and using \(x^2=z^\delta\in\Z(G)\),
we obtain, for \(s\ge2\),
\[g^{2^s}=
\begin{cases}
a^{2^s(i+j)}, & \text{$i$ odd},\\
a^{2^s(i+j)}v^{2^{s-1}j}, & \text{$i$ even}.
\end{cases},\] as stated in part (i) of the lemma.

\vskip0.1in
\textbf{Case 1.2: $\lambda\le n-3$. }
\vskip0.1in
In this case, \(v^a=uv^r\). Using (6.1)--(6.3), we obtain
\[g^2=\begin{cases}
a^{2(i+j)}v^{\frac{(r^{i+j}+1)(r^j-1)}{r^2-1}}u^{j/2},
  & \text{$j$ even},\\[2mm]
x^2a^{2(i+j)}v^{\frac{(r^{i+j}-1)(r^j+1)}{r^2-1}}
  u^{\lceil(i+j)/2\rceil},
  & \text{$j$ odd}.
\end{cases}.\]
Iterating this expression gives, for every integer \(s\ge2\),
$$g^{2^s}=\begin{cases}
a^{2^s(i+j)}v^{\frac{(r^{i+j}+1)(r^j-1)\prod_{u=1}^{s-1}(r^{2^u(i+j)}+1)}{r^2-1}}&\text{if $j$ is even}\\
a^{2^s(i+j)}v^{\frac{(r^{i+j}-1)(r^j+1)\prod_{u=1}^{s-1}(r^{2^u(i+j)}+1)}{r^2-1}}&\text{if $j$ is odd}
\end{cases}.\eqno(6.5)$$

We now determine \(\nu_2\) of the exponent of \(v\) in (6.5).
Since \(\nu_2(r+1)=\lambda+2\), it follows from the
lifting-the-exponent formula that
\(\nu_2(r^{2^u}-1)=\lambda+2+u\), and hence
\(r^{2^u}\equiv1\pmod{2^{u+2}}\) for each \(u=1,2,\ldots,s-1\).
Therefore
\[r^{2^u(i+j)}\equiv 1 \pmod{2^{u+2}}, ~u=1,2,\ldots,s-1,\]
which implies that
\(\nu_2(r^{2^u(i+j)}+1)=1\) for each \(u=1,2,\ldots,s-1\).
Consequently,
\[
\nu_2\!\left(\prod_{u=1}^{s-1}\bigl(r^{2^u(i+j)}+1\bigr)\right)=s-1.
\]
On the other hand, if $j$ is even, then $i$ must be odd (since at least one of $i$ and $j$ is odd).
We have $\nu_2(r^{i+j}+1)=\lambda+2$ and $\nu_2(r^j-1)=\lambda+2+\nu_2(j).$
Hence
\[\nu_2\!\left(\frac{(r^{i+j}+1)(r^j-1)}{r^2-1}\right)=\lambda+1+\nu_2(j).\]
Similarly, if $j$ is odd, then \(\nu_2(r^j+1)=\lambda+2\), and
\[
\nu_2(r^{i+j}-1)=\begin{cases}
\lambda+2+\nu_2(i+j), & \text{if \(i\) is odd},\\
1, & \text{if \(i\) is even}.
\end{cases}
\]
Thus
\[
\nu_2\!\left(\frac{(r^{i+j}-1)(r^j+1)}{r^2-1}\right)
=\begin{cases}
\lambda+1+\nu_2(i+j), & \text{if \(i\) is odd},\\
0, & \text{if \(i\) is even}.
\end{cases}
\]
Combining the above computations, we obtain
\[g^{2^s}=(a^i(ax)^j)^{2^s}=\begin{cases}
a^{2^s(i+j)} v^{2^{s+\lambda+\nu_2(j)}\mu_1} & \text{if } j \text{ is even and } i \text{ is odd}\\
a^{2^s(i+j)} v^{2^{s+\lambda+\nu_2(i+j)}\mu_2} & \text{if } j \text{ is odd and } i \text{ is odd}\\
a^{2^s(i+j)} v^{2^{s-1} \mu_3} & \text{if } j \text{ is odd and } i \text{ is even}
\end{cases},\]
where \(\mu_1,\mu_2,\mu_3\) are odd integers, as stated in part (ii) of the
lemma.

\vskip0.1in
\noindent\textbf{Case 2: \(\epsilon=2\), i.e.\ \(a^{2^m}=uv^{2^{n-2}}z^\eta\)}
\vskip0.1in
Here \(\Z(G)=\l z\r\), \(n\ge4\), and \(v^a=uv^r\);
by Lemma~\ref{bound-n}, \(\lambda=n-m-2\).
Furthermore, the elements \(u\) and \(a\) satisfy
\[u^a=(a^{2^m}v^{-2^{n-2}}z^{\eta})^a=a^{2^m}v^{-2^{n-2}r}z^{\eta}=uz,\]
that is, \([a,u]=z\). Inductive arguments give
\[(av)^{j}=a^ju^{\frac{(j-1)j}{2}}z^{\frac{(j-2)(j-1)j}{6}}v^{\frac{r^j-1}{r-1}}.\]
Applying \(ax=xav\) repeatedly, we obtain
\[(ax)^j=x^ja^jv^{\frac{r^{2\lceil\frac{j}{2}\rceil}-1}{r^2-1}}z^{\left\lfloor\frac{j+1}{4}\right\rfloor}.\]
Here \(\lfloor x\rfloor\) denotes the greatest integer not exceeding \(x\).
Substituting these two formulas into \(g=a^i(ax)^j\) gives
\[g^2=\begin{cases}
a^{2(i+j)}u^{j/2}z^{\frac{j(i+j-1)}{4}}
 v^{\frac{(r^{i+j}+1)(r^j-1)}{r^2-1}},
  & \text{$j$ even},\\[3mm]
x^2a^{2(i+j)}
 v^{\frac{(r^{i+j}-1)(r^j+1)}{r^2-1}}
 u^{\frac{(i+j)(j-1)}{2}+\frac{(i+j-1)(i+j)}{2}}z^c,
  & \text{$j$ odd},
\end{cases}.\]
for some \(c\in\{0,1\}\). Iterating this expression gives, for \(s\ge2\),
\[g^{2^s}=\begin{cases}
a^{2^s(i+j)}v^{\frac{(r^{i+j}+1)(r^j-1)\prod_{u=1}^{s-1}(r^{2^{u}(i+j)}+1)}{r^2-1}}&\text{if $j$ is even}\\
a^{2^s(i+j)}v^{\frac{(r^{i+j}-1)(r^j+1)\prod_{u=1}^{s-1}(r^{2^{u}(i+j)}+1)}{r^2-1}}&\text{if $j$ is odd and $s\ge 3$,}\\
a^{2^2(i+j)}v^{\frac{(r^{2(i+j)}+1)(r^{i+j}-1)(r^j+1)}{r^2-1}}z^{(i+1)\frac{(r^{i+j}-1)(r^j+1)}{r^2-1}}&\text{if $j$ is odd and $s=2$.}
\end{cases}\]

From the analysis in Case 1.2, we have the following:
\begin{itemize}
\item[(i)] If $j$ is even, then $i$ must be odd and
\[
\nu_2\!\left(
 \frac{(r^{i+j}+1)(r^j-1)\prod_{u=1}^{s-1}(r^{2^u(i+j)}+1)}
 {r^2-1}
\right)=s+\lambda+\nu_2(j).
\]

\item[(ii)] If $j$ is odd, then
\[
\nu_2\!\left(\frac{(r^{i+j}-1)(r^j+1)}{r^2-1}\right)
=\begin{cases}
\lambda+1+\nu_2(i+j), & \text{if \(i\) is odd},\\
0, & \text{if \(i\) is even}.
\end{cases}.\]
Consequently,
\[
\nu_2\!\left(
 \frac{(r^{i+j}-1)(r^j+1)\prod_{u=1}^{s-1}(r^{2^u(i+j)}+1)}
 {r^2-1}
\right)
=\begin{cases}
s+\lambda+\nu_2(i+j), & \text{if \(i\) is odd},\\
s-1, & \text{if \(i\) is even}.
\end{cases}\]
In particular, if $s=2$, the exponent of $z$ satisfies
\[(i+1)\frac{(r^{i+j}-1)(r^j+1)}{r^2-1}\equiv\begin{cases}
0 \pmod{2} & \text{if } i \text{ is odd}\\
1 \pmod{2} & \text{if } i \text{ is even}
\end{cases}.\]
Hence, when $i$ is even, we obtain
\[g^{2^2}=a^{2^2(i+j)}v^{2u}z.\]
\end{itemize}
In summary, we have $$g^{2^s}=\begin{cases}
			a^{2^s(i+j)}v^{2^{s+\lambda+\nu_2(j)}\mu_{1}}&\mbox{if $i$ is odd and $j$ is even}\\
            a^{2^s(i+j)}v^{2^{s+\lambda+\nu_2(i+j)}\mu_{2}}&\mbox{if $i$ is odd and $j$ is odd}\\
			a^{2^s(i+j)}v^{2^{s-1}\mu_{3}}&\mbox{if $i$ is even and $j$ is odd and $s\ge 3$}\\
			a^{2^2(i+j)}v^{2\mu_{3}}z&\text{if }i\text{ is even and }j\text{ is odd and }s=2
		\end{cases},$$ as stated in part (iii) of the lemma.
This completes the proof.\qed

The following lemma shows that \(H_{\epsilon}(\eta,t+1,\delta)\)
can occur as the automorphism group of a regular dessin whose underlying
graph is \(\K_{2^e,2^f}\) only when \(\epsilon=1\).

\begin{lemma}\label{G(2^{m+n+2};2,2^n)-generating pair}
Let \(G=H_{\epsilon}(\eta,t+1,\delta)
=G(2^{n+m+2};2,2^n)\) be as listed in
Lemma~\ref{G' has a subgroup of index 2}(4), let \(\lambda\) be the
normalized exponent of \(t+1\), and let \(e\ge f\ge2\).
Then \(G\) admits an exact generating pair of type \((2^e,2^f)\)
if and only if
\[
\epsilon=1
\quad\text{and}\quad
(e,f)=(n+1,m+1),
\quad\text{where}\quad
m\le n\le m+\lambda+1.
\]
In this case, define
\[
\Omega=
\left\{
(b,w):
\begin{array}{l}
b=a^i(ax)^j,\quad w=a^k(ax)^\ell,\quad
i,j,k,\ell\in\ZZ,\\
|b|=2^e,\quad |w|=2^f,\quad
\langle b,w\rangle=G,\quad
\langle b\rangle\cap\langle w\rangle=1
\end{array}
\right\}.
\]
The exact generating pairs of \(G\) of type \((2^e,2^f)\)
are described as follows.
	\begin{itemize}
		\item[(1)] If $n=m$, then $|\Omega|=2^{4m+1}$, where
		\begin{equation*}
			1\le i,j,k,\ell\le 2^{m+1},~~
			i\equiv\ell\pmod 2
			\quad\text{and}\quad
			j\equiv k\equiv i+1\pmod 2.
		\end{equation*}
		\item[(2)] If $m<n\le m+\lambda+1$, then $|\Omega|=2^{2n+2m}$ where
		\begin{equation*}
			1\le i,k\le 2^{m+1},~~ 1\le j,\ell\le 2^{n+1},\qquad
			i\equiv\ell\equiv0\pmod 2
			\quad\text{and}\quad
			j\equiv k\equiv1\pmod 2.
		\end{equation*}
	\end{itemize}
\end{lemma}

\proof
Let $(b,w)=(a^i(ax)^j,a^k(ax)^{\ell})\in \Omega$. Then
$$|b|=2^e,\quad |w|=2^f,\quad \l b,w\r=G
~~\mbox{and}~~\l b\r\cap\l w\r=1,$$
where $e\geq f\geq 2$.
 Since the underlying graph of the corresponding regular dessin is $\K_{2^e,2^f}$, we must have $|G|=2^{e+f}=2^{n+m+2}$,  that is, \[e+f=m+n+2.\]
Moreover, because $\langle b,w\rangle=G=\langle a\rangle\langle ax\rangle$, i follows from \cite[Lemma 3.1]{Fan-1} that the parameters $i,j,k,\ell$ satisfy
\[\begin{vmatrix}i & j \\k & \ell\end{vmatrix}\not\equiv 0 \pmod 2.\]
Thus, at least one of $i,j$ is odd, and at least one of $k,\ell$ is odd.

Suppose first that \(i\) and \(j\) are both odd. Then \(i+j\) is even.
By Lemma~\ref{exponent}, \(\exp(G)=2^e\); since \(m\ge2\),
\(2^e\ge|a|\ge2^{m+1}\ge8\), hence \(e\ge3\).
Thus Lemma~\ref{G(2^{n+m+2};2,2^n)-power} applies with
\(s=e-1\ge2\), and we have
\[ b^{2^{e-1}}=(a^i(ax)^j)^{2^{e-1}}=a^{2^{e-1}(i+j)}
\quad \text{or}\quad
a^{2^{e-1}(i+j)}v^{2^{e-1+\lambda+\nu_2(i+j)}\mu_2}.\]
Since \(\exp(G)=2^e\), in either case we obtain
\(b^{2^{e-1}}=1\), a contradiction. Thus \(i\) and \(j\) have opposite parity.
\vskip0.1in
We next show that $\epsilon=1$.  Suppose, to the contrary, that $\epsilon=2$.
Then $|a|=2^{m+2}$ and $n\ge m+2\ge 4$. By Lemma~\ref{bound-n}, $\lambda=n-m-2$. It then follows from Eq.~(6.4) that $|ax|=2^{n+1}$.
In this case, since $\exp(G)=2^e$, we have $m+3\le n+1\le e$.  Then, by Lemma~\ref{G(2^{n+m+2};2,2^n)-power},
\[1\ne b^{2^{e-1}}=(a^i(ax)^j)^{2^{e-1}}=\begin{cases}
a^{2^{e-1}(i+j)}v^{2^{e-2}\mu_{3}}=v^{2^{e-2}}&\text{if $i$  is even and $j$ is odd}\\
a^{2^{e-1}(i+j)}v^{2^{e-1+\lambda+\nu_2(j)}\mu_1}=1&\text{if $i$ is odd and $j$ is even}\\
\end{cases}.\]
Hence $i$ must be even and $j$ odd.
Since $\begin{vmatrix}
i & j \\
k & \ell\end{vmatrix}\not\equiv 0 \pmod 2,$
it follows that $k$ is odd.
Moreover, in this case we have $1\ne b^{2^{e-1}}=v^{2^{e-2}}\in \l v\r$. As $v$ has order $2^n$, this yields $e-2\leq n-1$, i.e., $e\le n+1$. Together with $e\ge n+1$ established earlier, we get $e=n+1$ and $f=m+1$.
Applying Lemma~\ref{G(2^{n+m+2};2,2^n)-power} to $w$, we get
\[1=w^{2^f}=(a^k(ax)^\ell)^{2^{m+1}}=\begin{cases}
a^{2^{m+1}(k+\ell)}v^{2^{m+1+\lambda+\nu_2(\ell)}\mu_{1}}=a^{2^{m+1}} \ne 1& \text{if $\ell$ is even}\\
a^{2^{m+1}(k+\ell)}v^{2^{m+1+\lambda+\nu_2(k+\ell)}\mu_{2}}=1 & \text{if $\ell$ is odd}
\end{cases}.\] This forces $\ell$ to be odd.
Then, again by Lemma~\ref{G(2^{n+m+2};2,2^n)-power},
\[1\ne w^{2^{f-1}}=(a^k(ax)^\ell)^{2^m}=a^{2^m(k+\ell)}v^{2^{m+\lambda+\nu_2(k+\ell)}\mu_{2}}\in \l v\r\]
because $a^{2^{m+1}}=(uv^{2^{n-2}}z^{\eta})^2\in \l v\r$. However, we already have $1\ne b^{2^{e-1}}=v^{2^{e-2}}\in \l v\r$,
contradicting $\langle b\rangle\cap\langle w\rangle=1$, as claimed.

\vskip0.1in
In what follows, we assume that $\epsilon=1$, which implies that $a^{2^m}=uz^{\eta}$ and $|a|=2^{m+1}$. We distinguish two cases according to the parity of $i$ and $j$.
\vskip0.1in
\textbf{Case 1:  $i$ is even and $j$ is odd.}
\vskip0.1in
By the determinant condition, $k$ is odd. We shall show that $\ell$ is even.

Since $3\le m+1\le e$, Lemma~\ref{G(2^{n+m+2};2,2^n)-power} yields
\[1 = b^{2^{e}} =\begin{cases}
a^{2^{e}(i+j)}v^{2^{e-1}j}=v^{2^{e-1}} & \text{if } \lambda=n-2\\
a^{2^{e}(i+j)}v^{2^{e-1}\mu_{3}}=v^{2^{e-1}} & \text{if } \lambda\le n-3
\end{cases},\]
so $v^{2^{e-1}}=1$.  Since $|v|=2^n$, we get $e-1\ge n$, i.e., $e\ge n+1$. Combining with $e+f=m+n+2$, we have $f\le m+1$. We now split into two subcases.

\vskip0.1in
\textbf{Case 1.1: $\lambda=n-2$.}
\vskip0.1in
By Lemma~\ref{G(2^{n+m+2};2,2^n)-power},
\[1\ne b^{2^{e-1}}=a^{2^{e-1}(i+j)}v^{2^{e-2}j}\quad\text{and}\quad 1\ne w^{2^{f-1}}=a^{2^{f-1}(k+\ell)}.\]
Since $\langle b\rangle\cap\langle w\rangle=1$, we must have $v^{2^{e-2}j}\ne 1$; otherwise $b^{2^{e-1}}\in\langle w\rangle$, a contradiction.
As $|v|=2^n$ and $j$ is odd, this gives $e-2\leq n-1$, so $e\le n+1$. Together with $e\ge n+1$, we get $e=n+1$; hence $f=m+1$.
Now $w^{2^{f-1}}=a^{2^m(k+\ell)}\ne 1$, so $k+\ell$ is odd. Since $k$ is odd, $\ell$ is even.

\vskip0.1in
\textbf{Case 1.2: $\lambda\le n-3$.}
\vskip0.1in
By Lemma~\ref{G(2^{n+m+2};2,2^n)-power}, we have
\[1=w^{2^{f}}=\begin{cases}
a^{2^f(k+\ell)}v^{2^{f+\lambda}\ell_2\mu_{1}}&\text{if $\ell$ is even}\\
  a^{2^f(k+\ell)}v^{2^{f+\lambda+\nu_2(k+\ell)}\mu_{2}}&\text{if $\ell$ is odd}\\
\end{cases}.\]
Since $\langle a\rangle\cap\l v\r=1$, we get $a^{2^f(k+\ell)}=1$, so $2^{m+1-f}\mid (k+\ell)$.

Suppose, for contradiction, that $\ell$ is odd. Then $k+\ell$ is even.
If $2^{m-f+2}\mid (k+\ell)$, then $a^{2^{f-1}(k+\ell)}=1$, and it follows from Lemma~\ref{G(2^{n+m+2};2,2^n)-power} that \(w^{2^{f-1}}\) is a nonidentity element of \(\langle v\rangle\). The triviality of \(\langle b\rangle\cap\langle w\rangle\) forces
\(b^{2^{e-1}}\notin\langle v\rangle\). By Lemma~\ref{G(2^{n+m+2};2,2^n)-power}, this gives
\(e\le m+1\), contradicting \(e\ge n+1\ge m+2\). Thus $2^{m-f+2}\nmid (k+\ell)$.
Together with \(2^{m+1-f}\mid(k+\ell)\), this yields
\(\nu_2(k+\ell)=m-f+1\). Because \(k+\ell\) is even,
we have \(f\le m\). Since \(e+f=m+n+2\), it follows that
\(e\ge n+2\). On the other hand, Lemma~\ref{bound-n} gives \(m<n\),
so \(m+1\le n<e\). In this case the power formula yields
\[1\ne b^{2^{e-1}}=a^{2^{e-1}(i+j)},\]
so \(e\le m+1\). Thus \(e\le m+1\le n<e\), a contradiction.
Therefore \(\ell\) is even.

Now with $\ell$ even,  the equality $a^{2^f(k+\ell)}=1$ gives $m+1\le f$, i.e., $e\le n+1$. Together with $e\ge n+1$, we get $e=n+1$, and hence $f=m+1$. In particular, $n\ge m$ since $e\ge f$.
By Lemma~\ref{bound-n}, we have
\[m\le n\le m+\lambda+1.\] By Lemma~\ref{G(2^{n+m+2};2,2^n)-power}, we obtain $b^{2^e}=w^{2^f}=1$, with
\[b^{2^{e-1}}=a^{2^n(i+j)}v^{2^{n-1}\mu_3},
\qquad w^{2^{f-1}}=a^{2^m(k+\ell)}v^{2^{m+\lambda}\ell_2\mu_1}=a^{2^m(k+\ell)},\]
and these satisfy $\langle b\rangle\cap\langle w\rangle=1$.

\vskip0.1in
In conclusion, $(e,f)=(n+1,m+1)$, where $m\le n\le m+\lambda+1$, and for parameters satisfying
$1\le i,k\le 2^{m+1}, 1\le j,\ell\le 2^{n+1},$
with \[i,\ell ~\mbox{ even and }~j,k~\mbox{odd}, \] the pair $\bigl(a^i(ax)^j,\; a^k(ax)^\ell\bigr)$ forms an exact generating pair of $G$ of type $(2^e,2^f)$.

\vskip0.1in
\textbf{Case 2: $i$  is odd and $j$ is even.}
\vskip0.1in
By the determinant condition, $\ell$ is odd. We claim that $k$ is even.

By Lemma~\ref{exponent}, $\exp(G)=2^e\ge \max\{|a|,|v|\}=\max\{2^{m+1},2^n\}$.
Applying Lemma~\ref{G(2^{n+m+2};2,2^n)-power}, we obtain
\[1\ne b^{2^{e-1}}=(a^i(ax)^j)^{2^{e-1}}=\begin{cases}
a^{2^{e-1}(i+j)}, & \text{if } \lambda=n-2\\[1.2ex]
a^{2^{e-1}(i+j)}v^{2^{e-1+\lambda}\ell_2\mu_1}=a^{2^{e-1}(i+j)} & \text{if } \lambda\le n-3
\end{cases}.\]
In either case, we have $b^{2^{e-1}}=a^{2^{e-1}(i+j)}\ne 1$, so $e-1\le m$, hence $e=m+1$. Consequently,
\[(e,f)=(m+1,n+1),\]
and since $e\ge f$, we get $m\ge n$. Moreover, $b^{2^{e-1}}=a^{2^m}$.

Again by Lemma~\ref{G(2^{n+m+2};2,2^n)-power}, we have
\[1\ne w^{2^{f-1}}=(a^k(ax)^\ell)^{2^n}=\begin{cases}
a^{2^n(k+\ell)} & \text{if } k \text{ is odd}\\
a^{2^n(k+\ell)}v^{2^{n-1}} & \text{if } k \text{ is even}
\end{cases}.\]
If $k$ were odd, then $w^{2^{f-1}}=a^{2^n(k+\ell)}\in\langle a\rangle$. But $b^{2^{e-1}}=a^{2^m}\in\langle a\rangle$ as well, which would imply $\langle b\rangle\cap\langle w\rangle\ne 1$, a contradiction.
Therefore $k$ is even.
In this case,  Lemma~\ref{G(2^{n+m+2};2,2^n)-power} yields
\[1=w^{2^f}=a^{2^{n+1}(k+\ell)}.\]
Since \(k+\ell\) is odd, this equality and \(|a|=2^{m+1}\)
yield \(m\le n\). Together with \(m\ge n\), we obtain \(m=n\).
Hence, in Case 2, we have established:
\[(e,f)=(m+1,n+1),\qquad ~\mbox{where} ~m=n,\]
with parameters satisfying $1\le i, j, k, \ell \le 2^{m+1}$
and \[i,\ell~\mbox{are odd and}~j, k~\mbox{are even}.\]
For such parameters, the pair $\bigl(a^i(ax)^j,\; a^k(ax)^\ell\bigr)$ constitutes an exact generating pair of $G$ of type $(2^e,2^f)$.

Combining Case 1 and Case 2, we obtain the following complete description.
\begin{itemize}
\item If $m=n$, then $1\le i,j,k,\ell\le 2^{m+1},$ and either $i,\ell$  are even and $ j,k$ are odd,  or $i,\ell$  are odd and $ j,k $  are even.
In this case, $|\Omega|=2^{4m+1}$.

\item If $m<n\le m+\lambda+1$, then $ 1\le i,k\le 2^{m+1}, 1\le j,\ell\le 2^{n+1},$
with $i,\ell$ even and $j,k $ are odd.  In this case, $|\Omega|=2^{2m+2n}$.
\end{itemize}
This completes the proof. \qed

\subsection{Automorphisms of the admissible groups}

Lemma~\ref{G(2^{m+n+2};2,2^n)-generating pair} shows that
\(H_2(\eta,t+1,\delta)\) cannot be the automorphism group of a regular
dessin with underlying graph \(\K_{2^e,2^f}\). We therefore restrict our
attention to \(H_1(\eta,t+1,\delta)\).

By Proposition~\ref{fundamental}, in order to count all non-isomorphic regular dessins whose automorphism group is isomorphic to $H_1(\eta,t+1,\delta)$ and whose underlying graph is $\K_{2^e,2^f}$,
it remains to determine the order of the automorphism group
\[|\operatorname{Aut}(H_1(\eta,t+1,\delta))|.\]
For this purpose, we first investigate the automorphisms of a certain quotient of $H_1(\eta,t+1,\delta)$.

\begin{lemma}\label{auto-M(2^{m+3};2,2)}
	Let $M=\l x,y,z\mid x^{2^{m+1}}=y^2=z^2=1,[x,y]=z,[z,x]=x^{2^m},[x^{2^m},z]=[x^{2^m},y]=[z,y]=1 \r$, where $m\ge 2$. Then
	\begin{equation*}
		|\Aut(M)|=\begin{cases}
			2^{m+4}&\text{if }m\ge 3,\\
			2^7&\text{if } m=2.
		\end{cases}
	\end{equation*}
\end{lemma}

\proof
Since \(\langle x,z\rangle\) has index \(2\) in \(M\), we have
\(M=\langle x,z\rangle\langle y\rangle\). The relations
\([x,y]=z\) and \([z,y]=1\) show that \(y\) normalizes
\(\langle x,z\rangle\); since \(y\notin\langle x,z\rangle\), it follows
that $M=\langle x,z\rangle\rtimes\langle y\rangle.$
Also, \([z,x]=x^{2^m}\) shows that \(z\) normalizes \(\langle x\rangle\),
so \(\langle x,z\rangle=\langle x\rangle\langle z\rangle\).
Together with \([z,y]=1\), this gives every element \(h\in M\) a unique
expression
\[
h=x^i y^j z^k,
\quad\text{where}\quad
0\le i\le2^{m+1}-1
\quad\text{and}\quad
j,k\in\{0,1\}.
\]
Now we determine the elements of order $2^{m+1}$ in $M$ and the elements of order $2$, as these will be needed to describe the images of the generators under an arbitrary automorphism.
A direct computation using the defining relations gives
\[h^2=(x^i y^j z^k)^2=\begin{cases}
x^{2i+2^m k}z^j & \text{if } i\equiv 1 \pmod 4\\
x^{2i+2^m j} & \text{if } i\equiv 2 \pmod 4\\
x^{2i+2^m(j+k)}z^j & \text{if } i\equiv 3 \pmod 4\\
x^{2i} & \text{if } i\equiv 0 \pmod 4
\end{cases}.\]
Moreover, for $s\ge 2$, $$h^{2^s}=x^{2^s i}. \eqno(6.6)$$
So all the elements of order $2^{m+1}$ in $M$ are of the form $x^i y^j z^k$ with $i$ odd.

 We now determine the elements of order $2$ in $M$. Let $h=x^i y^j z^k$ be an element of order $2$. Suppose first that $i$ is odd. Then from the formula for $h^2$ above, we have
\[1=h^2=\begin{cases}
x^{2i+2^m k}z^j & \text{if } i\equiv 1 \pmod 4\\
x^{2i+2^m(j+k)}z^j & \text{if } i\equiv 3 \pmod 4
\end{cases}.\]
This forces $j=0$ and $2i+2^m k \equiv 0 \pmod{2^{m+1}},$ which is impossible since $i$ is odd and $m\ge 2$. Hence $i$ must be even.
Then\[1 = h^2 = x^{2i + \delta 2^m j},\]where $\delta =\begin{cases}
1 & i \equiv 2 \pmod 4\\
0 & i \equiv 0 \pmod 4
\end{cases}.$
Since $|x|=2^{m+1}, $ we have $2^{m+1} \mid 2i + \delta 2^m j.$
Equivalently,
\[{2^{m-1} \mid \frac{i}{2} + \delta 2^{m-2} j,}\]
with $\delta$ defined as above.

If $m > 2$, the case $\delta = 1$ is impossible because $\frac{i}{2} + 2^{m-2}j$ is odd while the modulus $2^{m-1}$ is even.
Hence $\delta = 0$, so $i \equiv 0 \pmod 4$ and $2^m \mid i$.
Thus the elements of order $2$ are exactly
\[
x^{2^m i_1} y^j z^k,
\quad\text{where}\quad
i_1,j,k\in\{0,1\}
\quad\text{and}\quad
(i_1,j,k)\ne(0,0,0).
\]

If $m=2$, then $|x|=8$. The condition becomes $2 \mid \frac{i}{2} + \delta j,$
For $\delta = 1$, write $i = 2i_1$ with $i_1$ odd; the condition gives \(2\mid i_1+j\), so $j=1$, and $i_1 \in \{1,3\}$.
For $\delta = 0$, the condition is automatic, giving $i = 4i_1$.
Therefore, the complete set of elements of order $2$ when $m = 2$ is
\[\{ x^{2i_1} y z^k : i_1 \in \{1,3\},\ k \in \{0,1\} \}\;\cup\;\{ x^{4i_1} y^j z^k : i_1, j, k \in \{0,1\},\ (i_1,j,k) \neq (0,0,0) \}.\]

To compute $|\Aut(M)|$, we now determine the possible images of the generators $x,y,z$ under an arbitrary automorphism $\sigma\in\Aut(M)$.

Since the commutator subgroup $M'=\langle z,x^{2^m}\rangle$ is characteristic in $M$,  we have $z^\sigma\in\langle z,x^{2^m}\rangle$.
Also $z\notin \Z(M)$, so $z^\sigma\notin \Z(M)$, forcing $$z^\sigma = x^{2^m i_2} z,\quad i_2\in\{0,1\}.$$
Since $|x^\sigma|=|x|=2^{m+1}$, it follows from the earlier classification of elements of order $2^{m+1}$ that
\[x^\sigma = x^i y^j z^k,  ~\mbox{where $i$ is odd with $0\le i\le 2^{m+1}-1$, and $j,k\in\{0,1\}$.}\]
As for $y^\sigma$, which is an element of order $2$, its possible forms depend on $m$. We treat the two cases separately.

\vskip0.1in
\noindent\textbf{Case 1: $m>2$.}
\vskip0.1in
In this case, the order-$2$ elements of $M$ are precisely those of the form
$x^{2^m i_1} y^j z^k,~ i_1,j,k\in\{0,1\}.$
Consequently, \(y^\sigma\) must take the form
\[
y^\sigma=x^{2^m i_1}y^{j_1}z^{k_1},
\quad\text{where}\quad
i_1,j_1,k_1\in\{0,1\}
\quad\text{and}\quad
(i_1,j_1,k_1)\ne(0,0,0).
\]
Thus every automorphism $\sigma\in\Aut(M)$ can be written in the following standard form:
\begin{equation*}
	\sigma:\begin{cases}
		x\mapsto x^i y^j z^k & \text{with } i \text{ odd},\ 0\le i\le 2^{m+1}-1,\ j,k\in\{0,1\},\\
		y\mapsto x^{2^m i_1} y^{j_1} z^{k_1} & \text{with } i_1,j_1,k_1\in\{0,1\},\ (i_1,j_1,k_1)\ne(0,0,0),\\
		z\mapsto x^{2^m i_2} z & \text{with } i_2\in\{0,1\}.
	\end{cases}
\end{equation*}
By (6.6), \((x^{2^m})^\sigma=x^{2^m}\in\Z(M)\). Hence
\[
[x^{2^m},z]^\sigma=[x^{2^m},y]^\sigma=[z,y]^\sigma=1
\]
automatically. A direct calculation also gives
\[
[z,x]^\sigma=[z,x^iy^jz^k]=x^{2^m}=(x^{2^m})^\sigma.
\]
Thus it remains only to verify
\([x,y]^\sigma=z^\sigma\). Using the commutator formula
\([x^a,y^b]=z^{ab}x^{2^{m-1}a(a-1)b}\), we obtain
\begin{align*}
x^{2^m i_2}z=z^{\sigma}=[x,y]^{\sigma}&=[x^i y^j z^k,\ x^{2^m i_1} y^{j_1} z^{k_1}]=[x^i y^j z^k,\ y^{j_1} z^{k_1}] \quad (\text{since }x^{2^m i_1}\in \Z(M))\\
&=[x^i y^j,\ y^{j_1} z^{k_1}]=[x^i,y^{j_1}z^{k_1}]^{y^j}[y^j,y^{j_1}z^{k_1}]\\
&=[x^i,z^{k_1}]^{y^j}([x^i,y^{j_1}]^{z^{k_1}})^{y^j}
=z^{j_1}x^{2^{m-1}(i-1)ij_1+2^m k_1}.
\end{align*}
Comparing the two expressions for $z^\sigma$, we obtain $j_1=1$ together with the congruence
\[2^m i_2 \equiv 2^{m-1}(i-1) + 2^m k_1 \pmod{2^{m+1}}.\]
Equivalently, dividing both sides by $2^{m-1}$, we get
$$\frac{i-1}{2} \equiv i_2 - k_1 \pmod{2}. $$
This condition admits exactly two solutions $(k_1,i_2)\in\{0,1\}^2$ for each fixed odd $i$:
\begin{itemize}
    \item if $i\equiv 1\pmod 4$, then $(k_1,i_2)=(0,0)$ or $(1,1)$;
    \item if $i\equiv 3\pmod 4$, then $(k_1,i_2)=(0,1)$ or $(1,0)$.
\end{itemize}
In either case, there are precisely $2$ choices for $(k_1,i_2)$ for each $i$.

Consequently, the standard form of an automorphism $\sigma$ is given by
\begin{equation*}
	\sigma:\begin{cases}
		x\mapsto x^i y^j z^k & \text{with } i \text{ odd},\ 0\le i\le 2^{m+1}-1,\ j,k\in\{0,1\},\\
		y\mapsto x^{2^m i_1} y z^{k_1} & \text{with } i_1,k_1\in\{0,1\},\\
		z\mapsto x^{2^m i_2} z & \text{with } i_2\in\{0,1\},
	\end{cases}
\end{equation*}
where $i$ is odd and $(k_1,i_2)$ satisfies $\frac{i-1}{2} \equiv i_2 - k_1 \pmod{2}.$

We now count the number of admissible choices.
The independent parameters $j,k,i_1\in\{0,1\}$ together contribute $2^3=8$ choices.
For the parameter $i$, which ranges over the odd integers from $1$ to $2^{m+1}$, there are $2^m$ possibilities.
For each fixed $i$, there are $2$ choices for $(k_1,i_2)$ as described above.
Therefore,
\[|\Aut(M)| = 2^m \cdot 8 \cdot 2 = 2^{m+4}.\]

\vskip0.1in
\noindent\textbf{Case 2: $m=2$.}
\vskip0.1in
In this case, we have $|x|=8$. By the classification of order-$2$ elements established earlier, the elements of order $2$ in $M$ are precisely those of the form
\[x^{2i_1} y z^k \ (i_1\in\{1,3\},\ k\in\{0,1\})\quad\text{or}\quad x^{4i_1} y^j z^k \ (i_1,j,k\in\{0,1\},\ (i_1,j,k)\neq(0,0,0)).\]
Consequently, $y^\sigma$ must take the form
\[y^\sigma = x^{i_1} y^{j_1} z^{k_1},\]
where \(i_1\in\{0,2,4,6\}\) and \(j_1,k_1\in\{0,1\}\).
Thus every automorphism $\sigma\in\Aut(M)$ can be written in the following standard form:
\begin{equation*}
    \sigma:\begin{cases}
        x\mapsto x^i y^j z^k & \text{with } i \text{ odd},\ 0\le i\le 7,\ j,k\in\{0,1\},\\
        y\mapsto x^{i_1} y^{j_1} z^{k_1} & \text{with } i_1\in\{0,2,4,6\},\
        j_1,k_1\in\{0,1\},\ (i_1,j_1,k_1)\ne(0,0,0),\\
        z\mapsto x^{4i_2} z & \text{with } i_2\in\{0,1\}.
    \end{cases}
\end{equation*}

For such a map to be a homomorphism, it must preserve the defining relations of $M$.
As in the previous case, the relations
\[[x^{4},z]^{\sigma}=[x^{4},y]^{\sigma}=1\]
are automatically satisfied since $(x^4)^{\sigma}=x^{4i}=x^4\in \Z(M)$.
Moreover,
\[[z,y]^{\sigma}=[x^{4i_2}z,\ x^{i_1}y^{j_1}z^{k_1}]=[z,\ x^{i_1}y^{j_1}z^{k_1}]=x^{4i_1}=1\]
holds trivially.

Next, the relation $[z,x]^{\sigma}=(x^4)^{\sigma}$ gives
$[z,x]^{\sigma}=[x^{4i_2}z,\ x^i y^j z^k]=[z,\ x^i y^j z^k]=x^4,$
which coincides with $(x^4)^{\sigma}=x^4$.
Hence this relation imposes no additional restrictions.

It remains, therefore, to impose the relation $[x,y]^{\sigma}=z^{\sigma}$.
A direct computation using the commutator relations gives
\begin{align*}
x^{4i_2}z=z^{\sigma}=[x,y]^{\sigma}&=[x^i y^j z^k,\ x^{i_1} y^{j_1} z^{k_1}]=[x^i y^j,\ x^{i_1} y^{j_1} z^{k_1}]\\
&=[x^i,y^{j_1}z^{k_1}]^{y^j}[y^j,y^{j_1}z^{k_1}][y^j,x^{i_1}]^{y^{j_1}z^{k_1}}\\
&=x^{4ik_1+2(i_1-1)i_1j+2(i-1)ij_1} z^{ij_1}=x^{4k_1+2i_1j+2(i-1)j_1}z^{j_1}.
\end{align*}
Comparing the two expressions for $z^\sigma$, we obtain $j_1=1$ (which implies $i_1$ is even) together with the congruence
\[4i_2 \equiv 4k_1 + 2i_1j + 2(i-1) \pmod{2^3}. \]
Equivalently, dividing both sides by $2^2$, we get
$$i_2-k_1 \equiv\frac{i_1j}{2} + \frac{i-1}{2} \pmod{2}.\eqno{(6.7)}$$

We now count the number of admissible choices.
The parameters $i$, $j$, $k$ and $i_1$ have $4$, $2$, $2$ and $4$ choices respectively.
For each fixed choice of $i$, $j$, and $i_1$, the congruence (6.7) admits exactly $2$ solutions $(k_1,i_2)\in\{0,1\}^2$.
Therefore,
\[|\Aut(M)| = 4 \cdot 2\cdot 2 \cdot 4 \cdot 2 = 2^7.\]
This completes the proof.
\qed

With these preparations, we now determine the order of the automorphism group of $H_1(\eta,t+1,\delta)$.

\begin{theorem}\label{G(2^{m+n+2};2,2^n)-automorphisms}
	Let \(G=H_1(\eta,t+1,\delta)=G(2^{m+n+2};2,2^n)\) be as
	listed in Lemma~\ref{G' has a subgroup of index 2}(4), and let
	\(\lambda\) be the normalized exponent of \(t+1\). Then
	$\max\{0,n-m-1\}\le\lambda\le n-2,$
	and the following statements hold.
	\begin{itemize}
\item[(1)] If $m>2$, then
    \[|\Aut(G)|=\begin{cases}
                2^{2n+m+1}, & \text{if } \lambda=n-2,\\
                2^{n+m+\lambda+4}, & \text{if } \lambda+3\le n\le m+\lambda+1.\end{cases}\]
\item[(2)] If $m=2$, then
    \[|\Aut(G)|=\begin{cases}
             2^{2n+5-\eta}, & \text{if } \lambda=n-2 \text{ and }~n=2,\\
             2^{2n+4-\eta}, & \text{if } \lambda=n-2 \text{ and }~n\ge 3,\\
             2^{2n+3+\eta}, & \text{if } n=\lambda+3.\end{cases}\]
\end{itemize}	
\end{theorem}
\proof
Let \(G=H_1(\eta,t+1,\delta)=\langle a,x,v\rangle\), where
\(v=[a,x]\). Let \(\lambda\) be the normalized exponent of \(t+1\),
that is,
\[\lambda=\begin{cases}
n-2, & \text{if }t+1\equiv0\pmod{2^{n-2}},\\[1mm]
\nu_2(t+1), & \text{if }t+1\not\equiv0\pmod{2^{n-2}}.
\end{cases}\]
Then, by Lemma~\ref{bound-n}, we have
\[\max\{0,n-m-1\}\le\lambda\le n-2.\]
Here the endpoint \(\lambda=n-2\) is the representative chosen in the
exceptional case; it need not equal \(\nu_2(t+1)\).

Since \(G'=\langle u\rangle\times\l v\r\), it follows that
\(\Phi(G')=\langle v^2\rangle\), and so \(\langle v^2\rangle\) is a characteristic subgroup of \(G\).
Set\[\overline{G}=G/\langle v^2\rangle=\langle \bar{a},\bar{x},\bar{v}\rangle,\]
	where $\bar{a},\bar{x},\bar{v}$ denote the images of $a,x,v$, respectively. A direct computation using the relations of $G$ gives
	\begin{align*}
		\overline{G}&=\bigl\langle \bar{a},\bar{x},\bar{v} \mid
		\bar{a}^{2^{m+1}}=\bar{x}^2=\bar{v}^2=1,\,
		[\bar{a},\bar{x}]=\bar{v},\,
		[\bar{v},\bar{a}]=\bar{a}^{2^m},\,
		[\bar{a}^{2^m},\bar{v}]=[\bar{a}^{2^m},\bar{x}]=[\bar{v},\bar{x}]=1
		\bigr\rangle \\
		&\cong M(2^{m+3};2,2).
	\end{align*}
Notice that each $\sigma\in\Aut(G)$ induces an automorphism
$\ov{\sigma}$ of $\ov{G}$ by
\[(g\l v^2\r)^{\ov{\sigma}}=g^{\sigma}\l v^2\r,\text{ where }g\l v^2\r\in\ov{G}.\]
Thus we obtain a homomorphism $\rho:\sigma\to\ov{\sigma}$ from $\Aut(G)$ to $\Aut(\ov{G})$. Consequently,
\[\Aut(G)/\ker\rho \cong \Aut(G)^\rho \le \Aut(\overline{G}).\]
Therefore, in order to determine $|\Aut(G)|$, it suffices to compute the orders of the kernel $\Ker\rho$ and the image $\Aut(G)^{\rho}$, respectively.
\vskip0.1in
(1) Firstly, we will determine the order of the kernel
\begin{equation*}
	\Ker\rho=\{\sigma\in\Aut(G)\mid g^{\sigma}\l v^2\r=g\l v^2\r\text{ for each }g\l v^2\r\in \overline{G}\}.
\end{equation*}
As $G=\l a,x,v\r$,  each $\sigma\in\Ker\rho$ has the form
\begin{equation*}
	\sigma:\begin{cases}
		a \mapsto a\cdot v^{2k}\\
		x \mapsto x\cdot v^{2\ell}\\
		v \mapsto v\cdot v^{2s}
	\end{cases}
\end{equation*}
 where $0\le k,\ell,s\le 2^{n-1}-1$.
Since \(\sigma\in\Aut(G)\), it must preserve the defining relations of
\(G\). We now impose these relations to derive the restrictions on
\(k,\ell,s\). Put \(r=4(t+1)-1\).

Since \(v^\sigma=v^{1+2s}\), we have \(|v^\sigma|=|v|\) and
\[z^\sigma=(v^{2^{n-1}})^\sigma=(v^\sigma)^{2^{n-1}}=(v^{1+2s})^{2^{n-1}}=v^{2^{n-1}}=z.\]
Also, $(x^\sigma)^2=(xv^{2\ell})^2=x^2(v^{2\ell})^xv^{2\ell}=x^2.$
Hence $|x^\sigma|=|x|$ and $(x^2)^\sigma\in\langle z\rangle=\langle z\rangle^\sigma$. Moreover,
$(v^x)^\sigma=(v^{1+2s})^{xv^{2\ell}}=v^{-(1+2s)}=(v^{-1})^\sigma,$
so the relation $v^x=v^{-1}$ is preserved. Furthermore, from
\[u^\sigma v^{r(1+2s)}=(uv^r)^\sigma=(v^a)^\sigma=(v^{1+2s})^{av^{2k}}=(uv^r)^{1+2s}=uv^{r(1+2s)},\]
we get $u^\sigma=u$. Hence the relations $(u^2)^\sigma=[v,u]^\sigma=[u,x]^\sigma=1$ hold automatically.

Now consider $(a^{2^m})^\sigma=(uz^\eta)^\sigma$. We have
\[(a^{2^m})^\sigma=(a^\sigma)^{2^m}=(av^{2k})^{2^m}=a^{2^m}v^{2k\frac{r^{2^m}-1}{r-1}}.\]
A direct computation gives $\nu_2\!\left(\frac{r^{2^m}-1}{r-1}\right)=m+\lambda+1;$
since Lemma~\ref{bound-n} gives \(n\le m+\lambda+1\), it follows that $v^{2k\frac{r^{2^m}-1}{r-1}}=1$. Thus \(|a^\sigma|=|a|\) and
$(a^{2^m})^\sigma=a^{2^m}=uz^\eta=(uz^\eta)^\sigma.$
The verifications above have so far imposed no restriction on
the parameters \(k,\ell,s\).

Finally, we examine $[a,x]^\sigma=v^\sigma$. Since
\[v^{1+2s}=v^\sigma=[a,x]^\sigma=[av^{2k},xv^{2\ell}]=v^{1-4k+2\ell(1-r)},\]
it follows that
$2s\equiv-4k+2\ell(1-r)\pmod{2^n}$.
Since \(r-1=2(1+2t)\), dividing by \(2\) gives
\[s\equiv-2k-2\ell(1+2t)\pmod{2^{n-1}}.\]
Thus, for each of the \(2^{n-1}\) choices of each of \(k\) and
\(\ell\), the congruence determines \(s\) uniquely modulo
\(2^{n-1}\). Consequently,
\[|\Ker\rho|=2^{n-1}\cdot2^{n-1}=2^{2n-2}.\]

\vskip0.1in
(2) Now we determine the order of the image $\Aut(G)^{\rho}$. Note that $\Aut(G)^{\rho}\le \Aut(\ov{G})$, where $\ov{G}\cong M(2^{m+3};2,2)$.
By Lemma~\ref{auto-M(2^{m+3};2,2)}, the parameter tuples satisfying the
displayed congruences below are in bijection with $\Aut(\ov{G})$. We
therefore characterize those tuples that admit a lift to $\Aut(G)$; their
number is exactly $|\Aut(G)^{\rho}|$.

\vskip0.1in
{\bf Case 1: $m>2$}

Let $\bar{\tau}$ be an arbitrary automorphism of $\bar{G}$. Then it follows from the proof of Lemma~\ref{auto-M(2^{m+3};2,2)} that $\bar{\tau}$ is of the form
\begin{equation*}
	\bar{\tau}:\begin{cases}
		\bar{a}\mapsto \bar{a}^{i}\bar{x}^{j}\bar{v}^{k} & \text{with } 0\le i\le 2^{m+1}-1 \text{ odd, } j,k\in\{0,1\},\\
		\bar{x}\mapsto \bar{a}^{2^m i_1}\bar{x}\bar{v}^{k_1} & \text{where } i_1,k_1\in\{0,1\},\\
		\bar{v}\mapsto \bar{a}^{2^m i_2}\bar{v} & \text{where } i_2\in\{0,1\},
	\end{cases}
\end{equation*}
and satisfies the condition $$\frac{i-1}{2} \equiv i_2 - k_1 \pmod{2}.\eqno(6.8)$$
We now determine which of the automorphisms $\bar{\tau}$ of the above form admit a lift to $\Aut(G)$, namely for which values of the parameters $i,j,k,i_1,k_1,i_2$ there exists $\tau\in\Aut(G)$ such that $\rho(\tau)=\bar{\tau}$.

Suppose that \(\bar{\tau}\) admits a lift, and let
\(\tau\in\Aut(G)\) be a preimage of \(\bar{\tau}\) under \(\rho\).
Then \(\tau\in \Aut(G)\), and it is of the form
\begin{equation*}
	\tau:\begin{cases}
		a\mapsto a^ix^jv^{k}\cdot v^{2\ell} & \text{with } 0\le i\le 2^{m+1}-1 \text{ odd, } j,k\in\{0,1\},\\
		x\mapsto a^{2^m i_1}xv^{k_1}\cdot v^{2\ell_1} & \text{where } i_1,k_1\in\{0,1\},\\
		v\mapsto a^{2^m i_2}v\cdot v^{2\ell_2} & \text{where } i_2\in\{0,1\},
	\end{cases}
\end{equation*}
 where \(0\le \ell,\ell_1,\ell_2\le 2^{n-1}-1\), and satisfying the above
conditions. Since \(\tau\in\Aut(G)\), it must preserve all defining
relations of \(G\). We now derive the resulting restrictions.

Since $a^{2^m}=uz^\eta$, where $u,z\in \mathbf{Z}(G)$, it follows that $a^{2^m}\in \mathbf{Z}(G)$. Consequently, $(v^{\tau})^2=(a^{2^m i_2}v^{1+2\ell_2})^2=v^{2(1+2\ell_2)},$
and hence \[ (v^{\tau})^{2^{n-1}}=v^{2^{n-1}(1+2\ell_2)}=v^{2^{n-1}}=z.\]
Thus $|v^{\tau}|=|v|=2^n$, and moreover, \[ z^{\tau}=(v^{2^{n-1}})^{\tau}=(v^{\tau})^{2^{n-1}}=v^{2^{n-1}}=z.\]
Also, $(x^{\tau})^2=(a^{2^m i_1}xv^{k_1+2\ell_1})^2=(xv^{k_1+2\ell_1})^2=x^2,$
hence $|x^{\tau}|=|x|$, and
\[(v^x)^{\tau}=(a^{2^m i_2}v^{1+2\ell_2})^{a^{2^m i_1}xv^{k_1+2\ell_1}}
    =a^{2^m i_2}v^{-(1+2\ell_2)}=(v^{\tau})^{-1}.\]
Thus the relations verified so far are preserved automatically and
impose no additional restrictions on the parameters.

We now consider $u^{\tau}$. On one hand, from the relation $(v^a)^{\tau}=(uv^r)^{\tau}=u^\tau(v^\tau)^r$, we obtain
\[u^{\tau}a^{2^m i_2}v^{r(1+2\ell_2)}
=(a^{2^m i_2}v^{1+2\ell_2})^{a^i x^j v^{k+2\ell}}
=a^{2^m i_2}uv^{(-1)^j r^i(1+2\ell_2)}.\]
Hence $$u^{\tau}=uv^{r(1+2\ell_2)[(-1)^j r^{i-1}-1]}.\eqno(6.9)$$
On the other hand, since $a^{2^m}=uz^\eta$, we have $u=a^{2^m}z^\eta$, and therefore
$u^{\tau}=(a^{\tau})^{2^m}z^\eta.$
A direct computation gives
 $$(a^{\tau})^{2^m}=a^{2^m}v^{\left[(k+2\ell)(1+(-1)^j r^i)+(-1)^{j+1}j\frac{r^i-1}{r-1}\right]\prod\limits_{s=1}^{m-1}(r^{2^s i}+1)}.\eqno(6.10)$$
Substituting $a^{2^m}=uz^\eta$ into the above expression gives
\[u^{\tau}=uv^{\left[(k+2\ell)(1+(-1)^j r^i)+(-1)^{j+1}j\frac{r^i-1}{r-1}\right]\prod\limits_{s=1}^{m-1}(r^{2^s i}+1)}.\]
Comparing this with (6.9), we obtain
\[r(1+2\ell_2)\big[(-1)^j r^{i-1}-1\big]\equiv
\left[(k+2\ell)(1+(-1)^j r^i)+(-1)^{j+1}j\frac{r^i-1}{r-1}\right]\prod_{s=1}^{m-1}(r^{2^s i}+1)\pmod{2^n}.\eqno(6.11)\]
We first rule out the case $j=1$. Suppose $j=1$. Then (6.11) becomes
\[-r(1+2\ell_2)(r^{i-1}+1)\equiv\left[(k+2\ell)(1-r^i)+\frac{r^i-1}{r-1}\right]\prod_{s=1}^{m-1}(r^{2^s i}+1)\pmod{2^n}.\]
Since $r(1+2\ell_2)$ is odd, the left-hand side has $2$-adic valuation $1$, while the right-hand side is divisible
by \(2^{m-1}\) with \(m>2\). This is impossible. Hence \(j=0\), and $a^\tau=a^iv^{k+2\ell}.$

With \(j=0\), the \(v\)-exponent in (6.10) contains the factor
$(k+2\ell)\prod\limits_{s=0}^{m-1}(r^{2^s i}+1),$
whose \(2\)-adic valuation is at least \(m+\lambda+1\geq n\). Hence
 \[(a^\tau)^{2^m}=a^{2^m},\] and so \(|a^\tau|=|a|\). It remains to check the defining relation
\([a,x]^\tau=v^\tau\). Indeed, we have
\[[a,x]^\tau = [a^i v^{k+2\ell}, x v^{k_1+2\ell_1}]= u^{k_1+\frac{i-1}{2}} v^{(k_1+2\ell_1)(1-r^i)-2(k+2\ell)+\frac{r^i-1}{r-1}},\]
while \[v^\tau = a^{2^m i_2} v^{1+2\ell_2}= u^{i_2} v^{1+2\ell_2+2^{n-1}i_2\eta}.\]
By (6.8), we have $u^{k_1+\frac{i-1}{2}} = u^{i_2}.$
Moreover, both $1+2\ell_2+2^{n-1}i_2\eta$ and $(k_1+2\ell_1)(1-r^i)-2(k+2\ell)+\frac{r^i-1}{r-1}$ are odd, hence the $v$-components agree as well. Therefore
$[a,x]^\tau = v^\tau,$ and this identity imposes no additional restrictions on the parameters.

With $j=0$ established, we now return to (6.9) to extract further constraints on the parameters $i, k, i_1, i_2$ and $k_1$. Equation (6.9) gives
$$u^{\tau}=uv^{r(1+2\ell_2)(r^{i-1}-1)}. \eqno(6.12)$$
The congruence (6.11) then reduces to $$r(1+2\ell_2)(r^{i-1}-1)\equiv(k+2\ell)\prod_{s=0}^{m-1}(r^{2^s i}+1)\pmod{2^n}.\eqno(6.13)$$

\vskip0.1in
{\bf Case 1.1.} Suppose first that \(\lambda=n-2\). Then
\(r\equiv-1\pmod{2^n}\), \(u^\tau=u\), and (6.13) holds identically.
Moreover, the relations
\[(u^2)^\tau=[u,v]^\tau=[u,x]^\tau=1\]
also hold. Hence every odd \(i\) is admissible, and there are no further
restrictions on \(k\) or \(i_1\). The pair \((k_1,i_2)\) remains subject
only to condition (6.8), while the preceding argument gives \(j=0\).
Consequently,
\[
|\Aut(G)^{\rho}|=2^m\cdot1\cdot2\cdot2\cdot2=2^{m+3},
\]
where the factors correspond respectively to
\(i,j,k,i_1,(k_1,i_2)\).

\vskip0.1in
{\bf Case 1.2.} Suppose now that $\lambda\le n-3$. Together with Lemma~\ref{bound-n},
this yields $\lambda+3\le n\le m+\lambda+1$.
Since \(\tau\in\Aut(G)\), it preserves element orders, so
\(|u^\tau|=|u|=2\). Equivalently, \((u^\tau)^2=1\). Substituting (6.12)
gives $v^{2r(1+2\ell_2)(r^{i-1}-1)}=1.$
As $v$ has order $2^n$ and $r(1+2\ell_2)$ is odd, this is equivalent to
\[2^{n-1}\mid (r^{i-1}-1).\]
Hence $u^\tau = u$ or $uz$. In either case, we have
$[u,v]^\tau=[u,x]^\tau=1.$
Write \(i-1=2^\mu i_0\) with \(i_0\) odd. Since \(i\) is odd, we have
\(\mu\ge1\). From (6.13),
\[\nu_2(r^{i-1}-1)=2+\lambda+\mu,\]
while the right-hand side has \(2\)-adic valuation
\[\nu_2(k+2\ell)+m+1+\lambda.\]
Thus (6.13) can be written as
\[2^{2+\lambda+\mu}v_1\equiv2^{m+1+\lambda+\nu_2(k+2\ell)}v_2\equiv0\pmod{2^n},\eqno(6.14)\]
where \(v_1,v_2\) are odd.
It follows that \(n\le2+\lambda+\mu\), that is, \(\mu\ge n-2-\lambda\).
Thus, for odd $i$ with $0\le i\le 2^{m+1}-1$, the number of admissible choices is
\[2^{m+1-(n-\lambda-2)}=2^{m+3-n+\lambda}.\]
For each such fixed odd $i$, Condition (6.8) shows that $(k_1,i_2)$ has exactly $2$ choices, consistent with the original parameter range in $\Aut(\ov{G})$.
Next we consider the choices for \(k\). From congruence (6.14),
\[
2^{m+1+\lambda+\nu_2(k+2\ell)}\equiv0\pmod{2^n},
\]
which is satisfied for both \(k=0\) and \(k=1\); hence \(k\) has
\(2\) choices.
Combining these counts directly gives
\[|\Aut(G)^\rho|=2^{m+3-n+\lambda}\cdot1\cdot2\cdot2\cdot2=2^{m+\lambda+6-n},\]
where the factors correspond respectively to
\(i,j,k,i_1,(k_1,i_2)\).

Recall that $|\Ker\rho|=2^{2n-2}$. Hence, combining this with the above expression for $|\Aut(G)^\rho|$, we obtain
\[|\Aut(G)|=|\Ker\rho|\,|\Aut(G)^\rho|=\begin{cases}
2^{2n+m+1}, & \text{if } \lambda=n-2,\\
2^{n+m+\lambda+4}, & \text{if } \lambda\le n-3.
\end{cases}\]

\vskip0.1in
{\bf Case 2: $m=2$}
\vskip0.1in

By the proof of Lemma~\ref{auto-M(2^{m+3};2,2)},
every \(\overline{\tau}\in\Aut(\overline{G})\) is determined by
\[i\in\{1,3,5,7\},\qquad i_1\in\{0,2,4,6\},\qquad j,k,k_1,i_2\in\{0,1\},\]
which satisfy
\[i_2-k_1\equiv\frac{i_1j}{2}+\frac{i-1}{2}\pmod 2.\eqno(6.15)\]
Any lift \(\tau\in\Aut(G)\) of \(\overline{\tau}\) must
therefore have the form
\[\tau:\begin{cases}
	a\mapsto a^i x^j v^{k+2\ell},\\
	x\mapsto a^{i_1} x v^{k_1+2\ell_1},\\
	v\mapsto a^{4i_2} v^{1+2\ell_2},
\end{cases}\]
where \(0\le\ell,\ell_1,\ell_2\le 2^{n-1}-1\).
Its reduction modulo \(\langle v^2\rangle\) recovers
\(\overline{\tau}\).
As \(\tau\) is an automorphism, the images of the generators
must again satisfy all defining relations of \(G\). We now impose
these relations to determine the admissible parameter choices.

Since \(a^4=uz^\eta\in\Z(G)\), we have
\[(v^{2^{n-1}})^{\tau}=(v^\tau)^{2^{n-1}}
=(a^{4i_2})^{2^{n-1}}v^{2^{n-1}(1+2\ell_2)}
=v^{2^{n-1}(1+2\ell_2)}=z.\]
Hence \(|v^\tau|=|v|\) and \(z^\tau=z\). 
From $(v^x)^\tau=(v^{-1})^\tau$, we obtain
$a^{4i_2}v^{-(1+2\ell_2)}=(v^\tau)^{-1}=(v^x)^\tau=a^{4i_2}v^{-r^{i_1}(1+2\ell_2)}.$
Thus,
$$r^{i_1}\equiv 1 \pmod{2^n}.\eqno(6.16)$$
Now, in view of $r^{i_1}\equiv 1 \pmod{2^n}$ and $a^{2i_1}=(a^4)^{\frac{i_1}{2}}=(uz^\eta)^{\frac{i_1}{2}}$, it follows that
\[x^2=z^\delta=(z^\delta)^\tau=(x^2)^\tau=(x^\tau)^2=a^{2i_1}v^{(1-r^{i_1})(k_1+2\ell_1)+\frac{r^{i_1}-1}{r-1}}u^{\frac{(i_1-1)i_1}{2}}=x^2v^{\frac{r^{i_1}-1}{r-1}+2^{n-1}\eta\frac{i_1}{2}}.\]
Hence
$$\frac{r^{i_1}-1}{r-1}+2^{n-1}\eta\frac{i_1}{2}\equiv 0 \pmod{2^n}.\eqno(6.17)$$

We now determine the possible values of \(i_1\) from (6.16) and (6.17).
\vskip0.1in

Suppose first that \(\lambda=n-2\). Then \(t+1\equiv0\pmod{2^{n-2}}\), and hence
\(r\equiv-1\pmod{2^n}\). Since \(i_1\) is even, we have
\(r^{i_1}\equiv1\pmod{2^n}\) and $\frac{r^{i_1}-1}{r-1}=1+r+\cdots+r^{i_1-1}\equiv0\pmod{2^n},
$so (6.16) holds automatically, and (6.17) reduces to
\[2^{n-1}\eta\frac{i_1}{2}\equiv0\pmod{2^n}.\]
If \(\eta=0\), all \(i_1\in\{0,2,4,6\}\) are admissible. If \(\eta=1\),
then \(i_1/2\) must be even, so \(i_1\in\{0,4\}\).

Now suppose that \(\lambda\le n-3\). Then \(r+1=4(t+1)\not\equiv0\pmod{2^n}\).
Together with Lemma~\ref{bound-n} and \(m=2\), we obtain
$\lambda+3\le n\le m+\lambda+1=\lambda+3,$
and therefore \(n=\lambda+3\).
For \(i_1=0\), both (6.16) and (6.17) are immediate identities. Suppose
now that \(i_1\ne0\), and write \(i_1=2^\gamma i_1'\) with \(i_1'\)
odd. Since \(i_1\in\{2,4,6\}\), we have \(1\le\gamma\le2\), and
\[\nu_2(r^{i_1}-1)=\lambda+2+\gamma\ge n.\]
Thus (6.16) holds automatically, and (6.17) can be rewritten as
\[2^{\lambda+\gamma+1}w+2^{n-1}\eta\frac{i_1}{2}\equiv 0\pmod{2^n}, \eqno(6.18)\]
where \(w\) is odd.
\begin{itemize}
\item[(i)] If \(\eta=0\), then (6.18) becomes
\(2^{\lambda+\gamma+1}w\equiv0\pmod{2^n}\). Since \(n=\lambda+3\),
this requires \(\gamma\ge2\), hence \(i_1=4\). Together with the
trivial value \(i_1=0\), we obtain \(i_1\in\{0,4\}\).

\item[(ii)] If \(\eta=1\), then (6.18) takes the form
\[
2^{\lambda+\gamma+1}w+2^{n-1}\frac{i_1}{2}
\equiv0\pmod{2^n}. \eqno(6.19)
\]
Dividing (6.19) by \(2^{n-1}\) yields
\(2^{\gamma-1}w+\frac{i_1}{2}\equiv0\pmod2\). This holds for all
\(i_1\in\{2,4,6\}\). Together with \(i_1=0\), we obtain
\(i_1\in\{0,2,4,6\}\).
\end{itemize}

Combining the two cases, the admissible values are
\[i_1\in
\begin{cases}
\{0,2,4,6\}, & \eta=0,\ \lambda=n-2
\ \text{or}\ \eta=1,\ \lambda\le n-3,\\
\{0,4\}, & \eta=0,\ \lambda\le n-3
\ \text{or}\ \eta=1,\ \lambda=n-2.
\end{cases}
\]

\vskip0.1in
We next examine the consequences of the relations involving $u^\tau$. On one hand, from $(v^a)^\tau=(uv^r)^\tau$ we obtain
$$u^\tau=(v^a)^\tau(v^\tau)^{-r}=\bigl(a^{4i_2}v^{1+2\ell_2}\bigr)^{a^i x^j v^{k+2\ell}}(v^\tau)^{-r}=uv^{r(1+2\ell_2)\bigl[(-1)^j r^{i-1}-1\bigr]}.\eqno(6.20)$$
On the other hand, from $(a^4)^\tau=(uz^\eta)^\tau=u^\tau z^\eta$ we get
$$u^\tau=(a^\tau)^4z^\eta=\begin{cases}
uv^{\left[(k+2\ell)(1-r^i)+\frac{r^i-1}{r-1}\right](r^{2i}+1)}, & \text{if } j=1,\\
uv^{(k+2\ell)(r^i+1)(r^{2i}+1)}, & \text{if } j=0.
\end{cases}\eqno(6.21)$$
Thus we need to discuss the two cases $j=0$ and $j=1$ separately.

\vskip0.1in
{\bf Case 2.1.} Suppose first that $j=1$. From (6.20) and (6.21) we obtain
$$u^{\tau}=uv^{-r(1+2\ell_2)(r^{i-1}+1)}=uv^{\left[(k+2\ell)(1-r^i)+\frac{r^i-1}{r-1}\right](r^{2i}+1)}.$$
Note that $-r(1+2\ell_2)$ and $(k+2\ell)(1-r^i)+\frac{r^i-1}{r-1}$ are both odd, and
\(\nu_2(r^{i-1}+1)=\nu_2(r^{2i}+1)=1\).
Hence from $(u^{\tau})^2=1$ we get $n=2$ and $|v|=2^2.$
In this case we have
\[r=4(t+1)-1\equiv-1\pmod4\quad\text{and}\quad u^\tau=uv^2=uz.\]
Moreover, using \(|v|=2^2\) and \(z=v^2\), we obtain
\[(a^4)^\tau=(a^\tau)^4=(a^i x v^{k+2\ell})^4=a^4v^2=uz^{1+\eta}=(uz^\eta)^\tau.\]
Also,
$[u,x]^\tau=[u,v]^\tau=1$ because $u,z\in\Z(G)$. It remains only to verify that
$[a,x]^{\tau}=v^{\tau}$. Using \(v^2=z\in\Z(G)\) to simplify the
commutator, we obtain
$$[a,x]^{\tau}=[a^ixv^{k},a^{i_1}xv^{k_1}]=u^{k_1+\frac{i-1}{2}+\frac{i_1}{2}}v^{k_1(r^i+1)-k(r^{i_1}+1)-\frac{r^i-1}{r-1}+\frac{r^{i_1}-1}{r-1}}.$$
As $r^i+1\equiv 0\pmod{2^2}$ and $r^{i_1}+1\equiv 2\pmod{2^2}$, then from congruences (6.15) we get
$$[a,x]^{\tau}=u^{i_2}v^{-\frac{r^i-1}{r-1}+\frac{r^{i_1}-1}{r-1}-2k}.$$
Combining this with $v^\tau=a^{4i_2}v^{1+2\ell_2}=u^{i_2}z^{\eta i_2}v^{1+2\ell_2}=u^{i_2}v^{1+2\ell_2+2\eta i_2},$
we obtain $$1+\frac{r^i-1}{r-1}-\frac{r^{i_1}-1}{r-1}+2k+2\ell_2+2\eta i_2 \equiv 0 \pmod{2^2}.$$
Since $r\equiv -1\pmod{4}$, $i$ is odd and $i_1$ is even, we have
$$\frac{r^i-1}{r-1}=1+r+\cdots+r^{i-1}\equiv 1 \pmod{4}$$ and
$$\frac{r^{i_1}-1}{r-1}=1+r+\cdots+r^{i_1-1}\equiv 0 \pmod{4}.$$
Substituting these into the above congruence we obtain$2+2(k+\ell_2+\eta i_2) \equiv 0 \pmod{4}.$
That is, $$k+\eta i_2 \equiv 1-\ell_2 \pmod{2}.\eqno(6.22)$$
For each $0\le \ell_2\le 2^{n-1}-1$, the parity of $k+\eta i_2$ varies with $\ell_2$.
If $\eta=0$, then $k\equiv 1-\ell_2 \pmod{2}$, so $k\in\{0,1\}$.
If $\eta=1$, then $k+i_2\equiv 1-\ell_2 \pmod{2}$.
From (6.15), $i_2\equiv k_1+\frac{i_1}{2}+\frac{i-1}{2}\pmod{2}$. Hence
\[(k_1,i_2)=\begin{cases}
(0,0)\ \text{or}\ (1,1), & \text{if}~\dfrac{i_1}{2}+\dfrac{i-1}{2}\text{ is even},\\
(1,0)\ \text{or}\ (0,1), & \text{otherwise}.
\end{cases}\]
Thus $i_2\in\{0,1\}$ with $k_1$ determined accordingly, while $k$ is freely chosen from $\{0,1\}$.

In summary, in all cases, $k$ has two possible choices. Since $(k_1,i_2)$ also has two possible choices, it follows that $(k,k_1,i_2)$ has $2\cdot 2=4$ possible choices.

\vskip0.1in
{\bf Case 2.2.} Suppose now that $j=0$. Then from (6.20) and (6.21) we obtain
$$u^{\tau}=uv^{r(1+2\ell_2)(r^{i-1}-1)}=uv^{(k+2\ell)(r^i+1)(r^{2i}+1)}.$$
As $(u^2)^\tau=(u^\tau)^2=1$ and $r(1+2\ell_2)$ is odd, we have
$$r^{i-1}-1\equiv(k+2\ell)(r^i+1)(r^{2i}+1)\equiv 0 \pmod {2^{n-1}}.\eqno(6.23)$$
Consequently, $u^\tau=u$ or $uz$. Since $u,z\in \Z(G)$, it follows that $[u,x]^\tau=[u,v]^\tau=1$. Also,\[(a^4)^\tau=(a^\tau)^4=(a^iv^{k+2\ell})^4=a^4v^{(k+2\ell)(r^i+1)(r^{2i}+1)}=a^4u^\tau u^{-1}=u^\tau z^\eta=(uz^\eta)^\tau,\]
hence $|a^\tau|=|a|$. Therefore, it remains only to consider the relation $[a,x]^\tau=v^\tau$.

Since $a^\tau=a^iv^{k+2\ell}$, a direct computation gives
$$[a,x]^\tau=[a^iv^{k+2\ell},\,a^{i_1}xv^{k_1+2\ell_1}]=u^{k_1+\frac{i-1}{2}}\,v^{(1-r^i)(k_1+2\ell_1)-(1+r^{i_1})(k+2\ell)+\frac{r^i-1}{r-1}},$$ and
$$v^\tau=a^{4i_2}v^{1+2\ell_2}=u^{i_2}z^{\eta i_2}v^{1+2\ell_2}=u^{i_2}v^{1+2\ell_2+2^{n-1}\eta i_2}.$$
Since $i_2\equiv k_1+\frac{i-1}{2}\pmod 2$ from (6.15), comparing the two sides of $[a,x]^\tau=v^\tau$ yields
$$(1-r^i)(k_1+2\ell_1)-(1+r^{i_1})(k+2\ell)+\frac{r^i-1}{r-1}
\equiv 1+2\ell_2+2^{n-1}\eta i_2 \pmod {2^n}. \eqno(6.24)$$

We now distinguish the cases \(\lambda=n-2\) and \(\lambda\le n-3\).

{\bf Case 2.2.1.} If $\lambda=n-2$, then $r^{i-1}-1\equiv r^i+1\equiv 0 \pmod{2^n}$, and thus congruence (6.23) holds identically.
In other words, no additional restriction is imposed on the odd integer $i$ or on $k$.
Furthermore, since $$1-r^i\equiv 1+r^{i_1}\equiv 2 \pmod{2^n}~\mbox{and}~\frac{r^i-1}{r-1}\equiv 1 \pmod{2^n},$$
congruence (6.24) reduces to
$$2(k_1+2\ell_1)-2(k+2\ell)+1 \equiv 1+2\ell_2+2^{n-1}\eta i_2 \pmod {2^n},$$
that is,
$$k_1-k-2^{n-2}\eta i_2 \equiv \ell_2-2\ell_1+2\ell \pmod {2^{n-1}}.\eqno(6.25)$$

We now determine the number of possible choices for $(k,k_1,i_2)$.
From (6.15), $(k_1,i_2)$ has two possible choices. For any given $(k_1,i_2)$, congruence (6.25) imposes no restriction on $k$,
since its right-hand side $\ell_2-2\ell_1+2\ell$ can represent any residue class modulo $2^{n-1}$ as $\ell,\ell_1,\ell_2$ vary freely in $[0,2^{n-1}-1]$.
Thus, for each fixed $(k_1,i_2)$, the value of $k$ can be chosen freely from $\{0,1\}$.
Therefore, the total number of choices for $(k,k_1,i_2)$ is
\[2 \text{ (for }(k_1,i_2)\text{)} \times 2 \text{ (for }k\text{)} = 4.\]

{\bf Case 2.2.2.} If $\lambda\le n-3$. Together with Lemma~\ref{bound-n},
this yields $\lambda+3\le n\le m+\lambda+1=\lambda+3$. Let $i-1=2^{\mu}i_0$ with $i_0$ odd. Then $\mu\ge 1$ because $i-1$ is even.
The left-hand side of (6.23) has \(2\)-adic valuation
\[
\nu_2(r^{i-1}-1)=2+\lambda+\mu,
\]
while the right-hand side has \(2\)-adic valuation
\[
\nu_2(k+2\ell)+\nu_2(r^i+1)+\nu_2(r^{2i}+1)
=\nu_2(k+2\ell)+\lambda+3.
\]
Thus (6.23) can be written as
\[
2^{2+\lambda+\mu}v_1
\equiv2^{\lambda+3+\nu_2(k+2\ell)}v_2
\equiv0\pmod {2^{n-1}},
\]
where $v_1,v_2$ are some odd integers.
Since $\lambda+2\le n-1\le \lambda+3$ and $\mu\ge 1$, congruence (6.23) imposes no additional restriction on the odd integer $i$ or on $k$.

Now consider congruence (6.24). Since
\[\nu_2(1-r^i)=\nu_2(1+r^{i_1})=1\]
and $\frac{r^i-1}{r-1}$ is odd, congruence (6.24) can be written as
\[2\mu_1(k_1+2\ell_1)-2\mu_2(k+2\ell)+\mu_3
\equiv 1+2\ell_2+2^{n-1}\eta i_2 \pmod {2^n},\]
where \(\mu_1,\mu_2,\mu_3\) are all odd. Rearranging, we obtain
\[\mu_1k_1-\mu_2k
\equiv \ell_2-2\mu_1\ell_1+2\mu_2\ell-\frac{\mu_3-1}{2}
+2^{n-2}\eta i_2 \pmod {2^{n-1}}.\]
 Since $\ell,\ell_1,\ell_2$ range freely over $[0,2^{n-1}-1]$, the right-hand side can represent any residue class modulo $2^{n-1}$.
Hence this congruence imposes no restriction on $k$ or $k_1$. Therefore, $k$ and $k_1$ each have 2 independent choices from $\{0,1\}$.
Together with (6.15), which determines $i_2$ uniquely from $k_1$, the triple $(k,k_1,i_2)$ has $4$ possible choices.

\vskip0.1in
We now collect the parameter counts to compute $|\Aut(G)^\rho|$.
As argued at the outset, this order is precisely the total number of admissible parameter tuples $(i,j,k,i_1,k_1,i_2)$ that admit a lift to some $\tau\in\Aut(G)$.
From the preceding discussion, the odd integer $i$ always has $2^2$ choices (namely, $i\in\{1,3,5,7\}$), and the triple $(k,k_1,i_2)$ also has $2^2$ choices.
Only the choices of $i_1$ and $j$ depend on the values of $r, n$ and $\eta$.

Let \(N_i,N_j,N_{i_1}\), and \(N_{k,k_1,i_2}\) denote the numbers of
admissible choices of \(i\), \(j\), \(i_1\), and \((k,k_1,i_2)\),
respectively. We distinguish two cases according to the 2-adic behaviour of $r$.

If $\lambda=n-2$, then
\[j=\begin{cases}
0 \text{ or } 1, & \text{if } n=2,\\[2mm]
0, & \text{if } n\ge 3,
\end{cases}
\qquad\text{and}\qquad
i_1=\begin{cases}
0,2,4 \text{ or } 6, & \text{if } \eta=0,\\[2mm]
0 \text{ or } 4, & \text{if } \eta=1.
\end{cases}\]

Thus,
\[
|\Aut(G)^\rho|=N_iN_jN_{i_1}N_{k,k_1,i_2}
=\begin{cases}
2^7, & \text{if } n=2,\ \eta=0,\\[2mm]
2^6, & \text{if } n=2,\ \eta=1,\\[2mm]
2^6, & \text{if } n\ge 3,\ \eta=0,\\[2mm]
2^5, & \text{if } n\ge 3,\ \eta=1.
\end{cases}\]

If $\lambda\le n-3$, then by Lemma~\ref{bound-n}, we have $n=\lambda+3$.
In this case, $j=0$ and \[i_1=\begin{cases}
0 \text{ or } 4, & \text{if } n=\lambda+3 \text{ and } \eta=0,\\[2mm]
0,2,4 \text{ or } 6, & \text{if } n=\lambda+3 \text{ and } \eta=1.\\
\end{cases}\]
Thus,
\[
|\Aut(G)^\rho|=N_iN_jN_{i_1}N_{k,k_1,i_2}
=\begin{cases}
2^5, & \text{if } n=\lambda+3 \text{ and } \eta=0,\\[2mm]
2^6, & \text{if } n=\lambda+3 \text{ and } \eta=1.\\\end{cases}\]

Since $|\Ker\rho|=2^{2n-2}$, it follows from $|\Aut(G)|=|\ker\rho|\cdot|\Aut(G)^\rho|$ that $|\Aut(G)|$ satisfies the following conditions.
\begin{itemize}
\item[(i)] If $\lambda=n-2$, then\[|\Aut(G)|=|\Ker\rho|\cdot|\Aut(G)^\rho|=\begin{cases}
2^{2n+5}, & \text{if } n=2,\ \eta=0,\\
2^{2n+4}, & \text{if } n=2,\ \eta=1,\\
2^{2n+4}, & \text{if } n\ge 3,\ \eta=0,\\
2^{2n+3}, & \text{if } n\ge 3,\ \eta=1.
\end{cases}\]

\item[(ii)] If $\lambda\le n-3$, then\[|\Aut(G)|=|\Ker\rho|\cdot|\Aut(G)^\rho|=\begin{cases}
2^{2n+3}, & \text{if } n=\lambda+3 \text{ and } \eta=0,\\
2^{2n+4}, & \text{if } n=\lambda+3 \text{ and } \eta=1.\\
\end{cases}\]
\end{itemize}

This completes the proof. \qed

\subsection{Counting regular dessins}

By Lemma~\ref{G(2^{m+n+2};2,2^n)-generating pair},
\(H_{\epsilon}(\eta,t+1,\delta)\) occurs as the automorphism group of
a regular dessin on \(\K_{2^e,2^f}\) if and only if
\[\epsilon=1\quad\text{and}\quad(e,f)=(n+1,m+1),\quad\text{where}\quad m\le n\le m+\lambda+1.
\]
For \(G=H_1(\eta,t+1,\delta)\),
Lemma~\ref{G(2^{m+n+2};2,2^n)-generating pair} and
Theorem~\ref{G(2^{m+n+2};2,2^n)-automorphisms} give \(|\Omega|\) and
\(|\Aut(G)|\), respectively. Hence, by semiregularity, the number of
dessins associated with \(G\) is
\[
\frac{|\Omega|}{|\Aut(G)|}.
\]
Summing this number over all isomorphism classes of
\(H_1(\eta,t+1,\delta)\), the following lemma gives the total number
of dessins arising from this family.

\begin{lemma}\label{enumeration-$G(2^{m+n+2};2,2^n)$}
Let $n(\mathcal{K}_{2^e, 2^f})$ denote the number of non-isomorphic regular dessins of $\K_{2^e,2^f}$ associated with $H_1(\eta,t+1,\delta)$. Then
\[n(\mathcal{K}_{2^e, 2^f})=\begin{cases}
2^{2f-3} & \text{ if $e\ge f\ge 4$, }\\
2^{2f-4} & \text{ if $e\ge f=3$. }
\end{cases}
\]
\end{lemma}

\proof
Let \(\lambda\) be the normalized exponent of \(t+1\). By
Lemma~\ref{lem:exponent-lambda},
\[
H_1(\eta,t+1,\delta)\cong H_1(\eta,2^\lambda,\delta),
\qquad
\text{where }
\max\{0,n-m-1\}\le\lambda\le n-2.
\]
It therefore suffices to treat the normalized representative
\(H_1(\eta,2^\lambda,\delta)\). By
Lemma~\ref{G(2^{m+n+2};2,2^n)-generating pair},
\(H_1(\eta,2^\lambda,\delta)\) occurs as the automorphism group of a
regular dessin of \(\K_{2^e,2^f}\) exactly when its exact generating
pair has type
\[
(e,f)=(n+1,m+1),
\qquad
\text{where }
m\le n\le m+\lambda+1.
\]
Moreover, the set \(\Omega\) of exact generating pairs has cardinality
\[
|\Omega|=
\begin{cases}
2^{4m+1}, & n=m,\\
2^{2n+2m}, & m<n\le m+\lambda+1.
\end{cases}
\]

To count non-isomorphic dessins, for fixed \((m,n,\eta,\delta)\), let
\[
N_{m,n}(\eta,\delta)
=\sum_{\lambda}\frac{|\Omega|}
{|\Aut(H_1(\eta,2^\lambda,\delta))|},
\]
where the sum runs over the normalized isomorphism classes supplied by
Theorem~\ref{complete-classical-m+n+2-1}. Then
\[
n(\mathcal K_{2^e,2^f})
=\sum_{(\eta,\delta)}N_{m,n}(\eta,\delta),
\]
the sum being taken over the relevant isomorphism classes. By
Theorems~\ref{complete-classical-m+n+2-1}
and~\ref{G(2^{m+n+2};2,2^n)-automorphisms}, we next count the two cases
$n\ge m\ge3$ and $n\ge m=2$ separately.

\vskip0.1in
{\bf Case 1: \(n\ge m\ge3\) (i.e., \(e\ge f\ge4\)).}
\vskip0.1in

By Theorem~\ref{complete-classical-m+n+2-1}, the relevant groups are
represented by
\[H_1(0,2^\lambda,\delta),
\qquad\text{where}~~
\delta\in\{0,1\}~
\ \text{and}\
\max\{0,n-m-1\}\le\lambda\le n-2.
\]
By Theorem~\ref{G(2^{m+n+2};2,2^n)-automorphisms}, these groups have
automorphism groups of order
\[|\Aut(H_1(\eta,2^\lambda,\delta))|=\begin{cases}
2^{n+m+\lambda+4},
& \text{if } \max\{0,n-m-1\}\le\lambda\le n-3,\\[1mm]
2^{2n+m+1}, & \text{if } \lambda=n-2.
\end{cases}\]
Thus both branches must be included in the count below.

If \(n=m\), then \(0\le\lambda\le n-2=m-2\).
Lemma~\ref{G(2^{m+n+2};2,2^n)-generating pair} gives
\(|\Omega|=2^{4m+1}\). Hence
\begin{align*}
    N_{m,m}(0,\delta)
&=\sum_{\lambda=0}^{m-3}
  \frac{2^{4m+1}}{2^{2m+\lambda+4}}
  +\frac{2^{4m+1}}{2^{3m+1}}
=\sum_{\lambda=0}^{m-3}2^{2m-\lambda-3}+2^{m}\\
&=2^{m}(2^{m-2}-1)+2^{m}=2^{2m-2}.
\end{align*}
Since \(f=m+1\), summing over \(\delta\in\{0,1\}\) gives
\[
n(\mathcal{K}_{2^e,2^f})
=N_{m,m}(0,0)+N_{m,m}(0,1)
=2^{2m-1}=2^{2f-3}.
\]

If \(n>m\), then
\(n-m-1\le\lambda\le n-2\). By
Lemma~\ref{G(2^{m+n+2};2,2^n)-generating pair},
\(|\Omega|=2^{2n+2m}\). It follows that
\begin{align*}
    N_{m,n}(0,\delta)
&=\sum_{\lambda=n-m-1}^{n-3}
  \frac{2^{2n+2m}}{2^{n+m+\lambda+4}}
  +\frac{2^{2n+2m}}{2^{2n+m+1}}
=\sum_{\lambda=n-m-1}^{n-3}2^{n+m-\lambda-4}+2^{m-1}\\
&=2^{m-1}(2^{m-1}-1)+2^{m-1}=2^{2m-2}.
\end{align*}
Since \(f=m+1\), summing over \(\delta\in\{0,1\}\) likewise gives
\[
n(\mathcal{K}_{2^e,2^f})
=N_{m,n}(0,0)+N_{m,n}(0,1)
=2^{2m-1}=2^{2f-3}.
\]
Thus, whether \(n=m\) or \(n>m\), Case 1 gives the first line in the
stated formula.

\vskip0.1in
{\bf Case 2: \(n\ge m=2\) (i.e., \(e\ge f=3\)).}
\vskip0.1in

When \(m=2\), the admissible range for \(\lambda\) is
$\max\{0,n-3\}\le\lambda\le n-2.$
Thus, for \(n\ge3\), we have
\(n-3\le\lambda\le n-2\). By
Theorem~\ref{complete-classical-m+n+2-1}, the classes with
\(\lambda=n-3\), after exchanging \(\eta\), coincide with those having
\(\lambda=n-2\); the same theorem also identifies
\(H_1(1,2^{n-2},0)\) with \(H_1(1,2^{n-2},1)\). Hence every admissible
class has one of the following three pairwise non-isomorphic
representatives, all with \(\lambda=n-2\):
\[
H_1(0,2^{n-2},0),\quad
H_1(0,2^{n-2},1),\quad
H_1(1,2^{n-2},0).
\]
We therefore take \(\lambda=n-2\) throughout this case.

If \(n=m=2\), then
Lemma~\ref{G(2^{m+n+2};2,2^n)-generating pair} gives
\(|\Omega|=2^9\), while
Theorem~\ref{G(2^{m+n+2};2,2^n)-automorphisms} gives
\[
|\Aut(H_1(\eta,1,\delta))|=2^{9-\eta}.
\]
Thus \(N_{2,2}(0,\delta)=1\) for \(\delta=0,1\), and
\(N_{2,2}(1,0)=2\). Hence
\[
n(\mathcal{K}_{2^e,2^f})
=N_{2,2}(0,0)+N_{2,2}(0,1)+N_{2,2}(1,0)
=1+1+2=4=2^{2f-4}.
\]

If \(n>m=2\), then
Lemma~\ref{G(2^{m+n+2};2,2^n)-generating pair} gives
\(|\Omega|=2^{2n+4}\), while
Theorem~\ref{G(2^{m+n+2};2,2^n)-automorphisms} gives
\[
|\Aut(H_1(\eta,2^{n-2},\delta))|=2^{2n+4-\eta}.
\]
Thus \(N_{2,n}(0,\delta)=1\) for \(\delta=0,1\), and
\(N_{2,n}(1,0)=2\). Hence
\[
n(\mathcal{K}_{2^e,2^f})
=N_{2,n}(0,0)+N_{2,n}(0,1)+N_{2,n}(1,0)
=1+1+2=4=2^{2f-4}.
\]
In either situation with \(m=2\), the second line in the formula follows,
and the proof is complete.
\qed

\vskip0.2in

\noindent{\bf Data availability}
\vskip0.1in
No data was used for the research described in the article.

\vskip0.2in

\noindent{\bf Declaration of competing interest}
\vskip0.1in
We have no conflict of interest.

\end{document}